\documentclass[11pt]{amsart}
\usepackage[T1]{fontenc}
\usepackage{lmodern,microtype,amsmath,amssymb,mathtools,booktabs,array}
\usepackage[margin=1in]{geometry}
\usepackage{xcolor,tikz,placeins}
\usetikzlibrary{arrows.meta,decorations.pathmorphing,backgrounds}
\usepackage{longtable}
\definecolor{Rb}{RGB}{0,45,215}
\definecolor{Rr}{RGB}{215,20,20}
\definecolor{BandG}{RGB}{0,135,70}
\definecolor{BandO}{RGB}{235,125,0}
\definecolor{BandM}{RGB}{200,0,135}
\newcommand{\cb}[1]{{\color{Rb}#1}}
\newcommand{\cred}[1]{{\color{Rr}#1}}
\newcommand{\FigScale}{1}
\tikzset{fig/.style={scale=\FigScale*#1}}
\tikzset{
  vB/.style  = {circle, fill=black, draw=black, inner sep=1.3pt},
  vD/.style  = {circle, fill=white, draw=black, line width=0.6pt, inner sep=1.3pt},
  arr/.style  = {-{Latex[length=2.0mm,width=1.7mm]}, line width=0.8pt},
  tilebg/.style = {fill=gray!15, draw=none},
  hl/.style = {line width=7pt, orange!40, line cap=round, line join=round}
}
\usepackage[hidelinks]{hyperref}
\hypersetup{pdftitle={Boundary invariant for two-parameter persistence and the kissing phenomenon}}
\definecolor{RevCyan}{RGB}{0,125,155}
\definecolor{ObsPurple}{RGB}{125,30,140}
\newif\ifreview\reviewtrue

\newcommand{\cy}[1]{{\ifreview\color{RevCyan}\fi #1}}

\definecolor{ReviewRed}{RGB}{190,20,20}
\definecolor{ReviewOrange}{RGB}{215,115,0}
\definecolor{ReviewGreen}{RGB}{79,148,65}
\newif\ifshowchanges\showchangestrue

\newtheorem{theorem}{Theorem}[section]
\newtheorem{theoremintro}{Theorem}

\newtheorem{corollaryintro}[theoremintro]{Corollary}
\newtheorem{proposition}[theorem]{Proposition}
\newtheorem{lemma}[theorem]{Lemma}
\newtheorem{corollary}[theorem]{Corollary}

\theoremstyle{definition}
\newtheorem{definition}[theorem]{Definition}
\newtheorem{example}[theorem]{Example}
\newtheorem{question}[theorem]{Question}
\theoremstyle{remark}
\newtheorem{remark}[theorem]{Remark}
\newtheorem{remark-example}[theorem]{Remark-Example}
\DeclareMathOperator{\Hom}{Hom}
\DeclareMathOperator{\Ext}{Ext}
\DeclareMathOperator{\End}{End}
\DeclareMathOperator{\Aut}{Aut}
\DeclareMathOperator{\im}{im}
\DeclareMathOperator{\coker}{coker}
\DeclareMathOperator{\tl}{tl}
\DeclareMathOperator{\br}{br}
\DeclareMathOperator{\cohook}{cohook}
\DeclareMathOperator{\GL}{GL}
\DeclareMathOperator{\sgn}{sgn}
\DeclareMathOperator{\rad}{rad}
\newcommand{\Z}{\mathbb Z}
\newcommand{\ex}{\mathbf{e}_x}
\newcommand{\ey}{\mathbf{e}_y}
\newcommand{\Bup}{\mathsf B}
\newcommand{\Dup}{\mathsf D}
\newcommand{\dual}{\operatorname D}
\newcommand{\eps}{\varepsilon}
\newcommand{\dI}{d_{\mathrm I}}
\newcommand{\gd}{\mathbf g}
\newcommand{\rd}{\mathbf r}
\title[Boundary invariant and kissing phenomenon]{Boundary invariant for two-parameter persistence \\ and the kissing phenomenon}

\author[Thomas Br\"ustle, Kaveh Mousavand]{Thomas Br\"ustle, Kaveh Mousavand} 

\address{Thomas Br\"ustle: Bishop's University and Université de Sherbrooke, Canada}
\email{tbruestl@ubishops.ca  and thomas.brustle@usherbrooke.ca}

\address{Kaveh Mousavand: Representation Theory and Algebraic Combinatorics Unit, Okinawa Institute of Science and Technology (OIST), Japan}
\email{mousavand.kaveh@gmail.com}


\newif\ifshortAIversion\shortAIversionfalse

\makeatletter
\newcommand{\UnnumberedLabel}[2]{\phantomsection\begingroup\def\@currentlabel{#2}\def\@currentlabelname{#2}\label{#1}\endgroup}
\makeatother
\begin{document}
\raggedbottom\setlength{\emergencystretch}{2em}
\begin{abstract}
In the setting of two-parameter persistence modules, we give an algebraic realization of the newly introduced boundary invariant and describe the gluing of birth curves and death curves through the extensions of string modules over a locally gentle algebra. The space of extensions of the lift of an ephemeral module $D$ by the lift of an ephemeral module $B$ is computed via intrinsic corner spaces. For one death curve and one birth curve, it admits an explicit basis indexed by their common corners, and the graph maps of the corresponding kisses are precisely those surviving in the Auslander--Reiten duality quotient, which is dual to this extension space.

The boundary maps of a persistence module induce isomorphisms of corner spaces, and such isomorphisms characterize the gluing representations with only band summands. We compute these bands and their matrices in two cases: when distinct curve types have distinct corners, by transport around cycles; and when the curves are pairwise distinct but share corners arbitrarily, by the relative position of two flags at each corner. 
Notably, after refinement and a perturbation of the presentation, every finite persistence module admits approximations, arbitrarily close in the original units, by modules whose corner spaces are at most one-dimensional. Each approximating boundary is a multiplicity-free direct sum of rank-one bands, whose scalars are read off from the corners. 

Finally, we show that the holonomy determinant of each actual boundary is one, without any restrictions on the corners or multiplicities. 
For arbitrary multiplicities, we give a finite procedure to recover the band words and Jordan blocks from the original gluing data. In fact, refining the two flags at corners gives a simultaneous reduction of the corner maps without enumerating the words.
\end{abstract}
\maketitle

\tableofcontents

\section{Introduction}\label{sec:intro}
The boundary of a finite-dimensional two-parameter persistence module, introduced by Br\"ustle, Oudot, Scoccola and Thomas, records how its birth and death curves fit together, giving a new invariant in this setting. Their decomposition theorem describes this invariant by discrete closed curves carrying invertible matrices \cite[Theorem F]{BO}. Our purpose is to describe the gluing through the representation theory of gentle algebras, in particular via extensions and the combinatorial description of the kissing phenomenon developed in \cite{BD}.

Notably, two distinctions are essential. A kiss of completed strings gives a basis vector of a Hom space involving the Auslander--Reiten translate. Its image in the quotient dual to the extension space may vanish. Moreover, a basis of extensions does not classify the middle terms of arbitrary linear combinations; both distinctions admit explicit descriptions, given in Corollary~\ref{cor:B}, Example~\ref{ex:compat}(2) and Subsection~\ref{ssec: change of end-curve coordinates}. Our main result is the corner description of this gluing: Theorems~\ref{thm:A} and~\ref{thm:C} identify the extension space and its band locus. Theorems~\ref{thm:D} and~\ref{thm:E} recover the words and monodromies in two cases. 
Theorem~\ref{thm:G} characterizes the brick bands in the multiplicity-one setting, whereas Theorem~\ref{thm:H} and Corollary~\ref{cor:I} give approximations with simple corners. Furthermore, Theorem~\ref{thm:detintro} gives a necessary condition for realizability without restrictions on the multiplicities. Finally, Proposition~\ref{prop:recovery} gives a finite procedure for recovering the complete band decomposition, including the Jordan blocks, also in the cases not covered by Theorems~\ref{thm:D} and~\ref{thm:E}.

\subsection{Main results}\label{ssec:main}
Let $k$ be an algebraically closed field. An \textbf{\emph{ephemeral module}} is a persistence module over $\Z^2$ whose structure maps $x,y$ satisfy $xy=0$. As shown in \cite[Theorem 3.4]{BO}, a finite ephemeral module is a direct sum of modules $k_I$ of staircase curves $I$, with top-left and bottom-right corners $\tl(I)$ and $\br(I)$. Henceforth, $M$ denotes a finite persistence module; for details, see Subsection~\ref{ssec:staircase}. We work over the locally gentle bound quiver $R$ of Subsection~\ref{ssec:arrows} whose vertices split into a birth part $V_B$ and a death part $V_D$, joined only by the \textbf{\emph{auxiliary arrows}} $f_i:u_i\to\ell_i$ and $g_i:r_i\to d_i$. For finite ephemeral modules $B$ and $D$, we consider a \textbf{\emph{birth lift}} $\Bup(B)$ supported on $V_B$, and a \textbf{\emph{death lift}} $\Dup(D)$ supported on $V_D$ (Definition~\ref{def:lifts}); for a staircase curve $I$, these are the string modules of the words $w_B(I)$ and $w_D(I)$ in \eqref{eq:words}. The \textbf{\emph{corner spaces}} at $p,q\in\Z^2$ are
\begin{align*}
 T_p(D)&=(K_yD)_p/xD_{p-\ex},&
 S_p(B)&=\ker\big(y:(C_xB)_p\to B_{p+\ey}\big),\\
 T'_q(D)&=(K_xD)_q/yD_{q-\ey},&
 S'_q(B)&=\ker\big(x:(C_yB)_q\to B_{q+\ex}\big),
\end{align*}
where $K_x$ and $K_y$ denote kernels, and $C_x$ and $C_y$ cokernels of $x,y$; for details, see Subsection~\ref{ssec:corners}.

\medskip

Now we summarize some of our main results. The undefined terminology is recalled in the text.

\begin{theoremintro}[\texorpdfstring{{corner extensions}}{corner extensions}]\label{thm:A}
Let $B$ and $D$ be finite ephemeral modules. Then,
\begin{enumerate}
    \item $\Hom(\Bup(B),\Dup(D))=\Hom(\Dup(D),\Bup(B))=0$, and also $\Ext^1(\Bup(B),\Dup(D))=0$.

    \item There is an isomorphism of vector spaces, natural in $B$ and $D$,
\[
 \Ext^1\big(\Dup(D),\Bup(B)\big)\cong
 \bigoplus_p\Hom_k\big(T_p(D),S_p(B)\big)
 \oplus\bigoplus_q\Hom_k\big(T'_q(D),S'_q(B)\big).
\]
\end{enumerate}
\end{theoremintro}

The first part of the preceding theorem asserts that $\Bup(B)$ and $\Dup(D)$ are always Hom-orthogonal. For staircase modules, combining this with Proposition~\ref{prop:kisses} gives the following. 
Recall that $\mathbf1_P$ is the indicator of a condition $P$, meaning that $\mathbf1_P=1$ if $P$ is true, and $\mathbf1_P=0$, otherwise; for details, see Subsection \ref{ssec:one birth-one death}.

\begin{corollaryintro}[staircases and kisses]\label{cor:B}
Let $B$ and $D$ be staircase curves, $M_B=\Bup(k_B)$, $M_D=\Dup(k_D)$, and $p=\tl(D)$ and $q=\br(D)$. Then,
\begin{enumerate}
    \item $\dim_k\Ext^1(M_D,M_B)=\mathbf 1_{\tl(D)=\tl(B)}+\mathbf 1_{\br(D)=\br(B)}$, and every non-split extension has a thin brick as middle term. 
    
    \item Let $\eps_{\tl},\eps_{\br}$ be the coordinates of a nonzero class in $\Ext^1(M_D,M_B)$, induced by $f_p,g_q$. Then, its middle term is a string module if exactly one coordinate is nonzero; otherwise the middle term is the band $M\big(w_{D,B},\,\eps_{\br}/\eps_{\tl}\big)$, where $w_{D,B}=f_p^{-1}w_D(D)\,g_q\,w_B(B)^{-1}$.

    \item If $B$ and $D$ lie strictly inside a finite rectangle, there are no kisses from $\cohook(w_D(D))$ to $\cohook(w_B(B))$. Moreover, in the other direction, we have
    \[\#\operatorname{kiss}\big(\cohook(w_B(B)),\cohook(w_D(D))\big)=\dim_k(C_xk_B)_p+\dim_k(C_yk_B)_q.
    \]
The maps at common corners form a basis modulo maps factoring through injectives. The same corners index the arrow-extension basis of $\Ext^1(M_D,M_B)$. The maps of all remaining kisses factor through injectives.
    
\end{enumerate}

\end{corollaryintro}

Theorem~\ref{thm:A} and Corollary~\ref{cor:B} collect Theorem~\ref{thm:Ext}, Corollary~\ref{cor:pair} and Proposition~\ref{prop:kisses}.

\medskip

{The next theorem characterizes band gluing. 
For the \textbf{\emph{corner maps}} $F_p:T_p(D)\to S_p(B)$ and $G_q:T'_q(D)\to S'_q(B)$ of Definition~\ref{Def:corner maps}, let $E(B,D;F,G)$ be the middle term of the corresponding extension. For a finite persistence module $M$, the boundary $\partial_RM$ is the representation of $R$ fixed in Subsection~\ref{ssec:boundary}.
}

\begin{theoremintro}[band gluing and realization]\label{thm:C}
Let $B$ and $D$ be finite ephemeral modules. Then,
\begin{enumerate}
    \item The representation $E(B,D;F,G)$ is a direct sum of band representations if and only if every $F_p$ and every $G_q$ is an isomorphism.
    \item If $M$ is a finite persistence module, take its own end-modules $B$ and $D$ in \eqref{eq:BD}, and the maps induced by \eqref{eq:boundarymaps}. Then, $\partial_RM=E(B,D;F,G)$ and all corner maps are isomorphisms.
\end{enumerate}
\end{theoremintro}

The above results are shown in Theorem~\ref{thm:bandcriterion} and Proposition~\ref{prop:actual}. 

\begin{remark}
The isomorphism condition in Theorem~\ref{thm:C}(1) does not suffice for realizability as a boundary. In Proposition~\ref{prop:nonreal}, we show that for $B=D=k_{\{p\}}$, the band given by $F_p=1$ and $G_p=\mu\in k^*$ is isomorphic to a boundary $\partial_RM$ of a finite persistence module $M$ if and only if $\mu=1$.
\end{remark}

For \textbf{\emph{cyclically ordered}} death curves $D_1,\ldots,D_t$ and birth curves $B_1,\ldots,B_t$ with $\br(D_s)=\br(B_s)$ and $\tl(B_s)=\tl(D_{s+1})$, following Lemma \ref{lem:bandwords}, put
\[
 w_O=\prod_{s=1}^t f_{\tl(D_s)}^{-1}\,w_D(D_s)\,g_{\br(D_s)}\,w_B(B_s)^{-1},
\]
with indices taken cyclically. Observe that every band word of $R$ has this form up to rotation and inversion, with a primitive list of pairs, and the summands in Theorem~\ref{thm:C} are band representations $M(w_O,T)$, in which exactly one direct letter carries the invertible matrix $T$ and all other letters the identity (Subsection~\ref{ssec:strings} and Lemma \ref{lem:bandwords}).

\medskip

In the next theorem, we treat separated corners leading to a result on the monodromy. As we will see later, Theorem~\ref{thm:H} constructs nearby modules with this property after some grid refinement. 

\medskip

To set up some useful notation and observations before the next result, let $\mathcal B$ and $\mathcal D$, respectively, denote a finite set of distinct birth curves and a finite set of distinct death curves. Then, we set $B=\bigoplus_{I\in\mathcal B}k_I\otimes V_I$ and $D=\bigoplus_{J\in\mathcal D}k_J\otimes W_J$, where the multiplicity spaces $V_I$ and $W_J$ are nonzero and finite-dimensional. Moreover, assume that within each set $\mathcal{B}$ and $\mathcal{D}$, distinct curves have distinct top-left corners and distinct bottom-right corners. 
From $k_I\otimes_k V_I\cong k_I^{\oplus\dim_k V_I}$ and $k_J\otimes_k W_J\cong k_J^{\oplus\dim_k W_J}$, we have
\[B\cong\bigoplus_{I\in\mathcal B}k_I^{\oplus\dim_k V_I} \qquad \text{and} \qquad D\cong\bigoplus_{J\in\mathcal{D}}k_J^{\oplus\dim_k W_J}.\]

Under the above assumptions on $\mathcal{B}$ and $\mathcal{D}$, in Theorem \ref{thm:matrix} we show that if all corner maps $F_p$ and $G_q$ are isomorphisms, then there exist corner matching bijections $a,b:\mathcal D\to\mathcal B$; they send a death curve to the birth curve with the same top-left, respectively bottom-right, corner. In Theorem \ref{thm:matrix}, we study each cycle $O=(D_1,\ldots,D_t)$ of $a^{-1}b$ and the representation $E(B,D;F,G)$. 

\begin{theoremintro}[separated corners $\&$ monodromy up to similarity]\label{thm:D} 
Assume the separation hypotheses above, and let all $F_p,G_q$ be isomorphisms. Let $a$ and $b$ be the resulting corner matchings. 
With the same notation as above, for a cycle $O=(D_1,\ldots,D_t)$ of $a^{-1}b$, let $B_s=b(D_s)=a(D_{s+1})$, and let
\[
 G_s:W_{D_s}\to V_{B_s},\qquad F_{s+1}:W_{D_{s+1}}\to V_{B_s}
\] 
be the corresponding corner maps. Then,
\begin{enumerate}
    \item All multiplicity spaces $W_{D_s}$ and $V_{B_s}$ in $O$ have the same dimension, and
\[ E(B,D;F,G)\cong\bigoplus_O M(w_O,T_O),\quad \text{ where } \quad
 T_O=H_t\cdots H_1\in\GL(W_{D_1}).
\]
Here $H_s=F_{s+1}^{-1}G_s$ with cyclic indices; in particular $T_O=F_1^{-1}G_1$ when $t=1$.

    \item The similarity class of $T_O$ does not depend on the starting curve, the decompositions, or the adapted bases.
\end{enumerate}
\end{theoremintro}

This is Theorem~\ref{thm:matrix}; see Corollary~\ref{cor:simple} for simple corners. 
To clarify the first assertion of this theorem, note that the multiplicity spaces in $O$ are $W_{D_1},\ldots,W_{D_t}$ and $V_{B_1},\ldots,V_{B_t}$; these are exactly the multiplicity spaces from the original decompositions of \(D\) and \(B\), restricted to the curves belonging to the cycle $O$. 
More precisely, the corner isomorphisms
\[
W_{D_s}\xrightarrow{\,G_s\,}V_{B_s}
\xleftarrow{\,F_{s+1}\,}W_{D_{s+1}}
\]
show that all these spaces have a common dimension \(m\). Thus each corresponding curve module occurs with multiplicity \(m\) in \(B\) or \(D\), and \(T_O\) is an invertible \(m\times m\) matrix after choosing a basis. 
Here \(t\) counts the death-curve types in the cycle $O$; and \(m\) is their common multiplicity.

\medskip

Before we state the next result, let us introduce some notation. In particular, at a common top-left corner $p$, we order curves lexicographically by east $>$ end $>$ south. Moreover, at a common bottom-right corner $q$, we read backwards and use north $>$ beginning $>$ west. These total orders, denoted by $>_p $ and $>_q$, are explicitly defined in Definition \ref{def:total orders}, and the paragraph following it introduces the endpoint basis vectors $\mathbf{s}_I,\mathbf{s}'_I$ of $\Bup(k_I)$ and $\mathbf{t}_J,\mathbf{t}'_J$ of $\Dup(k_J)$. For an illustration of the orders $>_p $ and $>_q$, see Example \ref{example:corner-order}.

\medskip

In the next theorem, as before, $\mathcal B$ and $\mathcal D$ denote finite sets of distinct birth curves and death curves. 
For details on the following result, we refer to Section~\ref{sec:monodromy}, in particular Theorem~\ref{thm:bruhat}. As explained in Remark \ref{rem:corner-flags}, below we use flags to record the ordered contributions of the curves sharing a corner. In particular, Lemma~\ref{lem:order} shows that allowed changes of curve coordinates preserve the flags. Hence, their relative position gives a well-defined matching independent of the coordinate choices. This matching supplies the combinatorial part of the band decomposition.

\begin{theoremintro}[shared corners]\label{thm:E}
Let $B=\bigoplus_{I\in\mathcal B}k_I$ and $D=\bigoplus_{J\in\mathcal D}k_J$, with pairwise distinct curves in each family, and assume that all corner maps $F_p$ and $G_q$ are isomorphisms. Then,

\begin{enumerate}
    \item There are unique bijections $a,b:\mathcal D\to\mathcal B$, preserving top-left and bottom-right corners respectively, such that, at every $p$ and for all $J$ and $I$ with corner $p$, we have
\[\operatorname{rank}\Big(\langle \mathbf{t}_{J'}\mid J'\le_pJ\rangle\xrightarrow{\ F_p\ }S_p(B)\big/\langle \mathbf{s}_{I'}\mid I'<_pI\rangle\Big)=\#\{J'\le_pJ\mid a(J')\ge_pI\},
\]
and similarly for $b$ with $G_q$.

    \item After changing $(F,G)$ by automorphisms of $B$ and $D$, one has
\[F_{\tl(J)}(\mathbf{t}_J)=\varphi_J\,\mathbf{s}_{a(J)},\qquad G_{\br(J)}(\mathbf{t}'_J)=\gamma_J\,\mathbf{s}'_{b(J)}\qquad(\varphi_J,\gamma_J\in k^*).
\]
For each cycle $O$ of $a^{-1}b$ put $\mu_O=\prod_{J\in O}(\gamma_J/\varphi_J)$. Then $E(B,D;F,G)\cong\bigoplus_O M(w_O,\mu_O)$.
\end{enumerate}
The matchings and scalars $\mu_O$ do not depend on the choices, and each band summand has rank one.
\end{theoremintro}

For distinct curves $I$ and $I'$ of the same kind (i.e., both being birth curves, or death curves), let 
\[ h(I,I'):= \dim_k\Hom(k_I,k_{I'}) - \# \text{ \{common corners $c$ with } I>_cI'\}.\] 
For \(O\) as in Lemma~\ref{lem:bandwords}, with pairwise distinct curves on each side, let $c(O)=c(O,O)$ be the number of triples $(c,J,J')$ such that $J\neq J'$ are death curves of $O$ with common corner $c$, $J>_cJ'$, and $I>_cI'$ for the birth curves $I,I'$ glued to $J,J'$ at $c$.

\begin{theoremintro}[brick bands]\label{thm:G}
Let $O$ consist of pairwise distinct birth curves and pairwise distinct death curves, and let $\mu\in k^*$. Then
\begin{enumerate}
    \item The band $M(w_O,\mu)$ is a brick if and only if $c(O)=0$ and $h$ vanishes on \emph{all} ordered pairs of distinct birth curves of $O$ and on all ordered pairs of distinct death curves of $O$, whether or not they share a corner.

    \item If distinct curves of \(O\) of the same kind share no corner, the band is a brick if and only if the birth curves of $O$ are pairwise Hom-orthogonal, and so are its death curves.
\end{enumerate}
\end{theoremintro}

We note that if $M(w_O,\mu)$ is a brick, then $\{M(w_O,\nu)\}_{\nu\in k^*}$ is a family of pairwise Hom-orthogonal bricks, none of which is $\tau$-rigid. 
Moreover, we refer to Corollary~\ref{cor:bricks}, which follows from the formula for the morphisms between such bands in Proposition~\ref{prop:hom}. 
Proposition~\ref{prop:hom-general} gives the corresponding formula for arbitrary ranks and partially overlapping lists, including repeated curves, and extends the brick criterion to all primitive lists.

\medskip

It is also notable that Corollaries~\ref{cor:actualbands} and~\ref{cor:simple}, together with Remark~\ref{rem:simple}, recover \cite[Proposition~6.15 and Corollary~G]{BO}. Meanwhile, some obstructions to recovering the band data from corners are discussed in Subsection~\ref{ssec:obstructions}. 
The first of these obstructions concerns a curve of multiplicity at least two which shares a corner with another curve; then neither Theorem~\ref{thm:D} nor Theorem~\ref{thm:E} applies. It disappears on a suitably perturbed module. Let $M^{(N)}$ be the refinement of $M$ to a grid of mesh $1/N$, and let $\dI$ be the interleaving distance \cite{Le}; see Subsection~\ref{ssec:generic}.

\begin{theoremintro}[generic position]\label{thm:H}
Let $M$ be a finite persistence module. Fix an ordered homogeneous presentation as in Subsection~\ref{ssec:generic}. Let $m$ be the largest number of generators sharing a first or second degree coordinate; if $M=0$, take $m=1$ and $\widetilde M_N=0$. For every $N\ge m$, there is a finite persistence module $\widetilde M_N$ generated in general position with
\[
 \dI\big(\widetilde M_N,M^{(N)}\big)\le m-1,
\]
that is, at most $(m-1)/N$ in the original units. Each corner space of $\widetilde M_N$ has dimension $\leq 1$.
\end{theoremintro} 

We note that, for minimal generators, Theorem~\ref{thm:sharp} sharpens the bound in Theorem~\ref{thm:H}: the least possible distance in refined steps is $\lfloor m/2\rfloor$, attained by translating the companion.

\medskip

In the following result, we use the result and notation $\mu_O$ of Corollary \ref{cor:simple}, where curves with simple corners are treated, and the scalar $\mu_O$ is given explicitly.

\begin{corollaryintro}[boundaries in generic position]\label{cor:I}
The end-curves of $\widetilde M_N$ are multiplicity-free, no two birth curves and no two death curves share a corner, and
\[
 \partial_R\widetilde M_N\cong\bigoplus_OM(w_O,\mu_O).
\]
In particular, every band summand has rank one and occurs once, and the finite persistence modules whose boundary is computed by Corollary~\ref{cor:simple} are dense in the sense of Theorem~\ref{thm:H}.
\end{corollaryintro}

For the proof of the above results, we refer to Theorem~\ref{thm:generic}, but let us remark on some of the ingredients of the arguments. 
In particular, we note that the perturbation moves the generators that share a coordinate by distinct offsets inside the blocks of the refinement; notably, refinement alone preserves every band summand on its stretched word, including its monodromy matrix and multiplicity (Lemma~\ref{lem:refined staircases} and Proposition~\ref{prop:refined boundary}). 
These statements concern the boundary of the companion. They do not give a comparison theorem for the original boundary; see \cite[Sections~1.4.3 and 7.3]{BO} for the stability problem. 
More precisely, as shown in Examples~\ref{ex:glued} and~\ref{ex:reconnect}, different generator choices satisfying the same distance bound can give different boundary data. 
Moreover, Proposition~\ref{prop:refined boundary} shows that refinement preserves the complete Jordan type of the boundary, even when repeated curves share corners. In contrast, Proposition~\ref{prop:rank} shows that no boundary containing an indecomposable band summand of rank greater than one can be preserved, on the corresponding refined grid, by a perturbation generated in general position. 

There is, however, a common constraint on all actual boundaries. In particular, although the perturbations of Section~\ref{sec:perturb} can change the cyclic words, the number of band summands, their scalars and their Jordan types, the following signed product of the monodromy determinants is always preserved.

\begin{theoremintro}[holonomy determinant]\label{thm:detintro}
Let \(M\) be a finite persistence module and write
\[
\partial_RM\cong\bigoplus_O M(w_O,T_O)
\]
with the words in the orientation \eqref{eq:cycleword}. If \(t_O\) counts the death-curve occurrences in \(w_O\) and \(m_O\) is the size of the corresponding monodromy matrix \(T_O\), then
\[
\Delta(\partial_RM)=\prod_O(-1)^{(t_O-1)m_O}\det T_O=1.
\]
This equality holds without any restriction on the multiplicities of the curves or on their shared corners.
\end{theoremintro}

Lemma~\ref{lem:delta} identifies this product with the intrinsic holonomy determinant of Definition~\ref{def:holdet}, and Theorem~\ref{thm:delta} proves the equality. The example following that theorem shows that the condition is not sufficient for realizability, even for simple corners. Moreover, as explained in Remark~\ref{rem:hol-not-intrinsic}, it is the determinant which is intrinsic; the holonomy operator itself need not be independent of the choices up to similarity.

\medskip

We conclude Section~\ref{sec:obs} by distinguishing two problems concerning the gluing of curves with arbitrary multiplicities. The first is to recover the complete band decomposition from the original corner maps. Proposition~\ref{prop:recovery} gives a finite procedure for doing so, using the description of morphisms between band modules in \cite{Kr}. More specifically, the changes in the dimensions of the morphism spaces from bands with varying eigenvalues and Jordan block sizes determine the multiplicities of all the indecomposable band summands. The second problem is to obtain the cyclic words and their monodromies by a direct simultaneous reduction of the corner maps, without first enumerating the possible words. Theorem~\ref{thm:direct} solves this second problem for arbitrary multiplicities. Refining the two corner flags determines the cyclic lists, and transport on their successive quotients gives the monodromy matrices. The remaining questions are discussed in Subsection~\ref{ssec:obstructions}.

\subsection{Conventions and notations}\label{ssec:conventions}
Unless otherwise specified, representations and persistence modules have finite total dimension over $k$. Put $\mathbf{e}_x:=(1,0)$ and $\mathbf{e}_y:=(0,1)$. Paths are composed from left to right, and modules over path algebras are right modules. Thus an arrow $a:v\to w$ induces a map $X_v\to X_w$. Products of linear maps and matrices use ordinary composition, with the rightmost factor applied first. We use bold letters for named vectors, including the steps $\ex,\ey$, the degree and offset vectors and the chosen basis vectors. Running indices of grades, such as $i,p,q,a,t$, and the entries of coordinate pairs are in ordinary type.

All infinite bound quivers used throughout are locally finite, and we work with their finite-support representations. In fact, we equivalently treat our problems in a finite rectangular full subquiver containing the support. Since finite-support representations are closed under subobjects, quotients and extensions, this does not affect $\Hom$ and $\Ext^1$. More specifically, throughout, every invocation of the tools and results from the theory of finite-dimensional gentle algebras takes place in a finite rectangle. Hence, the language and methodology from \cite{BD} and the references therein apply, and when the cohook completion is required, a larger rectangle is chosen.

\vskip0.5cm

\noindent
\UnnumberedLabel{ssec:notation-guide}{Guide to the notation}\textbf{Guide to the notation.}
To facilitate reading, we collect the principal symbols introduced in the paper,
with pointers to their definitions and to some illustrative examples.
The meaning of a symbol is occasionally context-dependent (notably $B$ and $D$);
we indicate this where relevant. Standard notation such as $\Hom$, $\Ext$ and
$\GL$ is omitted.

\begingroup
\footnotesize
\setlength{\tabcolsep}{3pt}
\renewcommand{\arraystretch}{1.14}
\begin{longtable}{@{}>{\raggedright\arraybackslash}p{.20\linewidth}>{\raggedright\arraybackslash}p{.48\linewidth}>{\raggedright\arraybackslash}p{.245\linewidth}@{}}
\toprule
\textbf{Notation} & \textbf{Meaning} & \textbf{Definition / example}\\
\midrule
\endfirsthead
\multicolumn{3}{@{}l}{\emph{Guide to the notation (continued)}}\\[2pt]
\toprule
\textbf{Notation} & \textbf{Meaning} & \textbf{Definition / example}\\
\midrule
\endhead
\bottomrule
\endfoot
\addlinespace[.7ex]\multicolumn{3}{@{}l}{\textbf{Basic objects and conventions}}\\[1pt]
$M$; $B,D$ & A finite $\Z^2$-persistence module; its birth and (closed) death end-modules. In some statements $B,D$ also denote individual staircase curves. & \eqref{eq:BD}; \S\ref{ssec:staircase}\\
$\ex,\ey$; $x,y$ & Coordinate steps $(1,0),(0,1)$ and the corresponding structure maps. & \S\ref{ssec:conventions}; \S\ref{ssec:staircase}\\
$I,\ k_I$ & A staircase curve (east and south steps), and its indicator module. & \S\ref{ssec:staircase}; Fig.~\ref{fig:grid}\\
$\tl(I),\br(I)$ & Top-left and bottom-right endpoints of a staircase. & \S\ref{ssec:staircase}; Fig.~\ref{fig:grid}\\
$\mathcal B,\mathcal D$; $V_I,W_J$ & Sets of distinct birth and death curve types; their multiplicity spaces in $B,D$. & Thm.~\ref{thm:matrix}\\
\addlinespace[.7ex]\multicolumn{3}{@{}l}{\textbf{The gentle quiver and the extensions}}\\[1pt]
$R$; $A_\Omega$ & The locally gentle quiver $R$ and its finite-rectangle algebra. The polynomial ring is written $k[x,y]$. & \S\ref{ssec:arrows}; \S\ref{ssec:generic}\\
$V_B,V_D$ & Birth and death vertex sets of $R$. & \S\ref{ssec:arrows}; Fig.~\ref{fig:tile}\\
$\lambda,\delta,\upsilon,\rho$  & Named tile and inter-tile arrows, with the prescribed colors and shifts. & Arrow table in \S\ref{ssec:arrows}; Fig.~\ref{fig:tile}\\
$f_i,g_i$ & Auxiliary arrows connecting the death side to the birth side; on $\partial_RM$ induced by inclusion followed by quotient. & \S\ref{ssec:arrows}; \eqref{eq:boundarymaps}\\
$C_x,C_y$; $K_x,K_y$ & Pointwise cokernels and kernels of the horizontal/vertical structure maps. & \S\ref{ssec:lifts}\\
$\Bup(B),\Dup(D)$ & Birth and death lifts to representations of $R$. & Def.~\ref{def:lifts}; Lem.~\ref{lem:lifts}\\
$w_B(I),w_D(I)$ & String words of the lifts of a staircase $I$. & \eqref{eq:words}; Lem.~\ref{lem:lifts}\\
$T_p(D),S_p(B)$ & Intrinsic top-left corner spaces: death-side quotient and birth-side kernel. & \eqref{eq:corners}; Thm.~\ref{thm:Ext}\\
$T'_q(D),S'_q(B)$ & Analogous intrinsic bottom-right corner spaces. & \eqref{eq:corners}; Thm.~\ref{thm:Ext}\\
$F_p,G_q$ & Induced top-left/bottom-right corner maps between these spaces. & Def.~\ref{Def:corner maps}; \eqref{eq:Ext}\\
$E(B,D;F,G)$ & Middle representation obtained by gluing the two lifts with corner data $(F,G)$. & Def.~\ref{Def:corner maps}; Ex.~\ref{ex:compat}\\
$\eps_{\tl},\eps_{\br}$ & Scalar extension coordinates for a single birth and death staircase. & Def.~\ref{Def:corner maps}; Ex.~\ref{ex:compat}\\
$c(D,B)$; $\mathbf 1_P$ & Number of matching corners of two staircases; indicator of a condition. & \S\ref{ssec:one birth-one death}; Cor.~\ref{cor:pair}\\
$\partial_RM$ & The boundary representation of $M$ over the quiver $R$. & Def.~\ref{Boundary map}; Prop.~\ref{prop:actual}\\
\addlinespace[.7ex]\multicolumn{3}{@{}l}{\textbf{Bands, matchings, and corner orders}}\\[1pt]
$M(w,T)$ & Band representation with cyclic word $w$ and invertible monodromy matrix $T$. & \S\ref{ssec:strings}; Ex.~\ref{ex:holonomy}\\
$w_{D,B}$ & Band word for one birth and one death curve sharing both corners. & \eqref{eq:pairband}; Fig.~\ref{fig:pair}\\
$O,w_O$ & Primitive cyclic list of alternating death and birth curve occurrences, and the resulting band word. & Lemma~\ref{lem:bandwords}; \eqref{eq:cycleword}\\
$a,b:\mathcal D\to\mathcal B$ & Top-left and bottom-right matching bijections; the cycles of $a^{-1}b$ organize the band summands. & Thm.~\ref{thm:matrix}; Thm.~\ref{thm:bruhat}\\
$H_s,T_O$ & Transport from one death multiplicity space to the next, and its return map around $O$. & \eqref{eq:matrix}; Ex.~\ref{ex:holonomy}\\
$\mu_O$ & Scalar monodromy on a rank-one band supported on the cycle $O$. & \eqref{eq:scalar}; Ex.~\ref{ex:holonomy}\\
$>_p,>_q$ & Total orders of curves sharing a top-left, respectively bottom-right, corner. & Def.~\ref{def:total orders}; Ex.~\ref{example:corner-order}\\
$\mathbf s_I,\mathbf s'_I$; $\mathbf t_J,\mathbf t'_J$ & Adapted endpoint basis vectors on the birth and death sides. & \S\ref{ssec:shared}; Fig.~\ref{fig:corner-order-demo}{Thm.~\ref{thm:bruhat}(2)}\\
$\pi_p,\pi'_q$; $\varphi_J$,$\gamma_J$ & Corner bijections (relative positions of flags), and monomial corner-map coefficients. & Thm.~\ref{thm:bruhat}; Rem.~\ref{rem:generic}\\
\addlinespace[.7ex]\multicolumn{3}{@{}l}{\textbf{Morphisms and bricks}}\\[1pt]
$h(I,I')$ & Dimension of $\Hom(k_I,k_{I'})$ after removing contributions detectable at common ordered corners. & \S\ref{sec:bricks}; Prop.~\ref{prop:hom}\\
$h_0(O,O')$ & Sum of the off-diagonal $h$-terms over birth and death curve occurrences. & \S\ref{sec:bricks}; Prop.~\ref{prop:hom}\\
$\mathcal G(O,O')$ & Corner graph comparing two cyclic lists, with gluing and equality edges. & Def.~\ref{def:corner map}; Ex.~\ref{ex:corner-graph}\\
$p(O,O')$ & Number of eligible path components of $\mathcal G(O,O')$ contributing to the band Hom formula. & Prop.~\ref{prop:hom}; Ex.~\ref{ex:corner-graph}\\
$O\sim O'$ & Agreement of two primitive cyclic lists up to cyclic rotation. & \S\ref{sec:bricks}; Prop.~\ref{prop:hom}\\
$c(O,O')$ & Ordered-corner count for the distinct-curve brick criterion (not the path count $p$). & \S\ref{sec:bricks}; Cor.~\ref{cor:bricks}\\
\addlinespace[.7ex]\multicolumn{3}{@{}l}{\textbf{Refinement and perturbation}}\\[1pt]
$\gd_j,\rd_l$; $c_{lj}$ & Grades of homogeneous generators and relations in a chosen presentation, and its coefficients. & \S\ref{ssec:generic}\\
$M[\gd',\rd']$ & Change of generator/relation grades while retaining the presentation coefficients. & \S\ref{ssec:generic}; Lem.~\ref{lem:move}\\
$M\langle\eps\rangle$; $\dI$ & Diagonal shift by $\eps$ grid steps, and interleaving distance. & \S\ref{ssec:generic}\\
$M^{(N)}$ & $N$-fold grid refinement, with $N\times N$ blocks. & \S\ref{ssec:generic}; Ex.~\ref{ex:sum}\\
$I_B^{(N)},I_D^{(N)}$ & Refined birth and closed-death staircases associated with a staircase $I$. & Rem.-Ex.~\ref{rem-ex: birth and death staircases}\\
$\mathbf o_j,\ m$ & Coordinate offsets resolving ties among generators; maximum number sharing a coordinate. & \S\ref{ssec:generic}; Thm.~\ref{thm:generic}\\
$M_{\le\mathbf b}$ & Coordinatewise truncation at the upper bound $\mathbf b$. & \S\ref{ssec:generic}; Lem.~\ref{lem:trunc}\\
$\widetilde M_N$ & Perturbed, truncated $N$-generic companion of $M$. & Thm.~\ref{thm:generic}; Ex.~\ref{ex:sum}\\
\addlinespace[.7ex]\multicolumn{3}{@{}l}{\textbf{Holonomy and recovery}}\\[1pt]
$\iota_B,\iota_D$ & Identifications of the endpoint direct sums along birth/death curves. & Def.~\ref{def:holdet}\\
$\operatorname{Hol},\Delta(E)$ & Holonomy operator of gluing data and its intrinsic determinant. & Def.~\ref{def:holdet}; Lem.~\ref{lem:delta}\\
$t_O,m_O$ & Number of death-curve occurrences in a band cycle, and size of its monodromy matrix. & Lemma~\ref{lem:delta}; Thm.~\ref{thm:delta}\\
$J_r(\lambda)$; $h_r,d_r,n_r$ & Jordan block and the Hom dimension, its jump above the minimum, and the block multiplicity, respectively. & Prop.~\ref{prop:recovery}; Ex.~\ref{ex:recover-jordan}\\
$A_{c,I}^{-}\subseteq A_{c,I}$ & Steps of the initial corner flags used for direct simultaneous reduction. & Thm.~\ref{thm:direct}\\
$H_c,K_c$; $U_I$ & Common corner space, its gluing map, and the multiplicity space of a curve type in the direct reduction. & Thm.~\ref{thm:direct}\\
\end{longtable}
\endgroup

\vskip 1cm

\section{Strings, curves, and kisses}\label{sec:strings}
\subsection{String conventions}\label{ssec:strings}
For all the notation and terminology that are not explicitly defined here, we refer to \cite{BD} and the references therein. 
Let us recall that a \emph{string} is a reduced walk in arrows and formal inverses which contains neither a relation nor the inverse of a relation. We include the length-zero string at each vertex. Moreover, a \emph{band} is a nonempty primitive cyclic word all of whose powers are strings.

String modules are indexed by strings modulo inversion. Bands are considered modulo cyclic rotation and inversion; inversion also inverts the monodromy matrix. We write $M(w,T)$ for a band representation with monodromy $T$ along the indicated orientation of $w$: one direct letter of $w$ acts by $T$ and all other occurrence maps are identities. Here $T$ is invertible. If the distinguished letter is inverse, the corresponding arrow acts by $T^{-1}$. 
Note that this notation permits a decomposable monodromy matrix $T$. In fact, the band representation is indecomposable exactly when $T$ is similar to a Jordan block with nonzero eigenvalue. The string and band classification is treated in \cite{BR}.

For a string $w=a_1^{\eps_1}\cdots a_m^{\eps_m}$ visiting $v_0,\ldots,v_m$, the string module has a basis vector $\mathbf{z}_j$ for each \emph{occurrence} $v_j$. The occurrence of $a_j$ in position $j$ sends $\mathbf{z}_{j-1}$ to $\mathbf{z}_j$ if $\eps_j=1$, and sends $\mathbf{z}_j$ to $\mathbf{z}_{j-1}$ if $\eps_j=-1$; the arrow matrix is the sum of these entries over all its occurrences, with zeros elsewhere. Distinct occurrences of a vertex remain distinct basis vectors.

A chosen substring occurrence spans a coordinate submodule precisely when its existing boundary arrows point into the occurrence. It defines a coordinate quotient precisely when they point out. 
A \emph{graph map} is the composite of a coordinate quotient, an identification of two occurrences of the same substring (up to inversion), and a coordinate submodule. Graph maps form a basis of the Hom space between two string modules \cite{CB}. For two bands with scalar monodromy one uses finite admissible overlaps of the periodic words, modulo the two periods, with coefficients propagated by the arrow maps. In the isomorphic case one adds a fixed isomorphism; see \cite{Kr}.

\begin{example}\label{ex:gentle}
Figure~\ref{fig:gentle} shows a gentle bound quiver, in which the dashed red arcs depict the two relations $\alpha\beta$ and $\delta\gamma$. 
Here $\beta\delta^{-1}\epsilon\theta\alpha^{-1}$ is a string and $\beta\delta^{-1}\epsilon\theta$ is a band word. The relation forbids the consecutive subword $\alpha\beta$, not separate occurrences of these arrows.
\end{example}
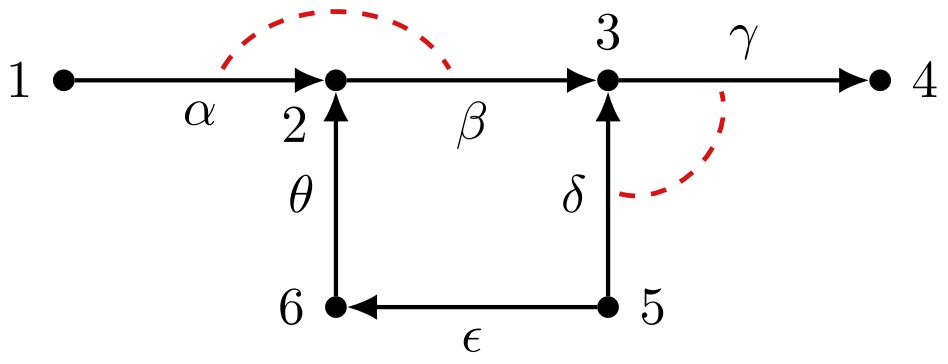
\begin{figure}[ht]
\centering
\begin{tikzpicture}[fig=1, scale=0.75, every node/.style={font=\small}]
\node[vB,label=left:{$1$}] (1) at (-2.4,0) {};
\node[vB,label=below left:{$2$}] (2) at (0,0) {};
\node[vB,label=above:{$3$}] (3) at (2.4,0) {};
\node[vB,label=right:{$4$}] (4) at (4.8,0) {};
\node[vB,label=right:{$5$}] (5) at (2.4,-2.0) {};
\node[vB,label=left:{$6$}] (6) at (0,-2.0) {};
\draw[arr] (1)--node[below]{$\alpha$}(2);
\draw[arr] (2)--node[below]{$\beta$}(3);
\draw[arr] (3)--node[above]{$\gamma$}(4);
\draw[arr] (5)--node[left]{$\delta$}(3);
\draw[arr] (5)--node[below]{$\epsilon$}(6);
\draw[arr] (6)--node[left]{$\theta$}(2);
\draw[line width=0.9pt,dashed,Rr] (-1.0,0.1) to[bend left=60] (1.0,0.1);
\draw[line width=0.9pt,dashed,Rr] (2.5,-1.0) to[bend right=60] (3.4,-0.1);
\end{tikzpicture}
\caption{A gentle bound quiver. The dashed red arcs indicate $\alpha\beta=0$ and $\delta\gamma=0$.}
\label{fig:gentle}
\end{figure}

\subsection{Ephemeral modules and staircase curves}\label{ssec:staircase}
Henceforth, by a \emph{persistence module} $M$ we mean a representation of $\Z^2$ with its product order. We write $x$ and $y$ for the commuting structure maps of $M$ in directions $\mathbf{e}_x$ and $\mathbf{e}_y$. The module $M$ is called \emph{ephemeral} if $xy=0$.

A finite \emph{staircase curve} is a sequence of distinct grades of the form 
\[
 I=(\mathbf{c}_0,\ldots,\mathbf{c}_m),\qquad \text{with} \qquad \mathbf{c}_s-\mathbf{c}_{s-1}\in\{\mathbf{e}_x,-\mathbf{e}_y\}.
\]
We also write $I$ for the support of the staircase curve, and by $k_I$ denote the representation with a copy of $k$ at each of its grades, identity maps along the staircase and zero spaces elsewhere. Put $\tl(I)=\mathbf{c}_0$ and $\br(I)=\mathbf{c}_m$. Evidently, $k_I$ is ephemeral. Moreover, finite ephemeral modules decompose uniquely, up to permutation, into such staircase curve modules \cite[Theorem 3.4]{BO}. 

On a finite grid, the staircase curves parametrize the string modules of the gentle algebra obtained by setting every mixed horizontal--vertical path of length two equal to zero. A string runs east and south, or in the reverse direction; hence the corresponding module is thin (of dimension at most one at each vertex) and is determined by its support. Moreover, this grid algebra has no bands, and the nonzero maps of each such thin module connect its support, so its endomorphisms are scalars and it is a \emph{brick} (namely, every nonzero endomorphism of such a module is invertible).
In particular, the $n\times n$ grid has $\sum_{a,b=0}^{n-1}(n-a)(n-b)\binom{a+b}{a}$ indecomposables, because $a$ east steps and $b$ south steps admit $\binom{a+b}{a}$ orders and $(n-a)(n-b)$ placements. We use \textbf{\emph{spread}} for a nonempty, order-convex subset connected in the Hasse diagram; its indicator module is called a \emph{spread module}. A staircase is a spread. We remark that in the literature, what we call spread and spread modules are also known as ``interval'' and ``interval modules''. However, to be consistent with \cite{BO}, and to avoid confusion with the notion of interval in poset theory, we adopt the terminology of \cite{BO}.

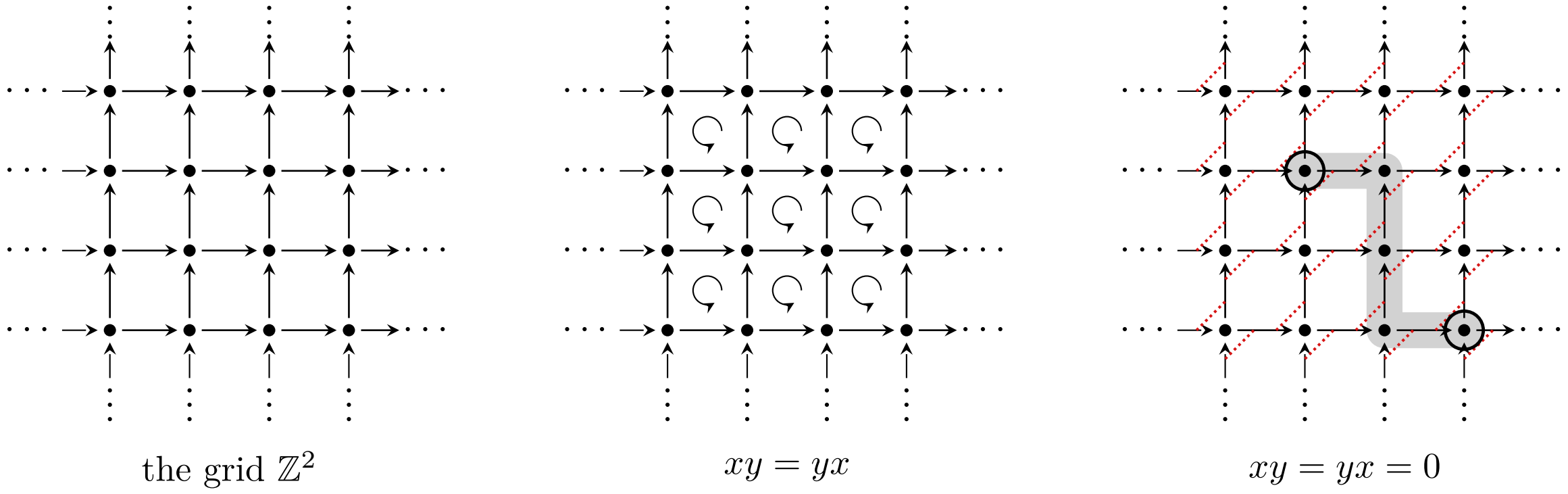
\begin{figure}[ht]
\centering
\begin{tikzpicture}[fig=1, >=stealth, x=0.78cm, y=0.78cm,
  every node/.style={inner sep=0pt},
  vert/.style={circle, fill=black, inner sep=1.2pt},
  garr/.style={->, line width=0.5pt, shorten <=1.5pt, shorten >=1.5pt},
  loopa/.style={->, line width=0.4pt},
  relg/.style={densely dotted, line width=0.75pt, Rr}
]
\foreach \xs/\nm in {0/a,7/b,14/c} {
\begin{scope}[shift={(\xs,0)}]
  \ifnum\xs=14
    \draw[line width=10pt, gray!35, line cap=round, line join=round] (2,3) -- (3,3) -- (3,1) -- (4,1);
  \fi
  \foreach \i in {1,2,3,4}
    \foreach \j in {1,2,3,4}
      \node[vert] (\nm\i\j) at (\i,\j) {};
  \foreach \j in {1,2,3,4} {
    \foreach \i in {1,2,3} {
      \pgfmathtruncatemacro{\ip}{\i+1}
      \draw[garr] (\nm\i\j) -- (\nm\ip\j);
    }
    \node at (0,\j) {$\cdots$};
    \draw[-] (0.40,\j) -- (0.70,\j);
    \draw[garr] (0.70,\j) -- (\nm1\j);
    \draw[garr] (\nm4\j) -- (4.70,\j);
    \node at (5.00,\j) {$\cdots$};
  }
  \foreach \i in {1,2,3,4} {
    \foreach \j in {1,2,3} {
      \pgfmathtruncatemacro{\jp}{\j+1}
      \draw[garr] (\nm\i\j) -- (\nm\i\jp);
    }
    \node at (\i,0.20) {$\vdots$};
    \draw[-] (\i,0.40) -- (\i,0.70);
    \draw[garr] (\i,0.70) -- (\nm\i1);
    \draw[garr] (\nm\i4) -- (\i,4.70);
    \node at (\i,5.00) {$\vdots$};
  }
\end{scope}}
\begin{scope}[shift={(7,0)}]
  \foreach \cx in {1.5,2.5,3.5} {
    \foreach \cy in {1.5,2.5,3.5} {
      \pgfmathsetmacro{\sx}{\cx+0.18}
      \draw[loopa] (\sx,\cy) arc[start angle=0, end angle=300, radius=0.18];
    }
  }
\end{scope}
\begin{scope}[shift={(14,0)}]
  \foreach \i in {1,2,3,4} {
    \foreach \j in {1,2,3,4} {
      \pgfmathsetmacro{\im}{\i-0.36}
      \pgfmathsetmacro{\imm}{\i-0.18}
      \pgfmathsetmacro{\jp}{\j+0.36}
      \pgfmathsetmacro{\jpp}{\j+0.18}
      \pgfmathsetmacro{\jm}{\j-0.36}
      \pgfmathsetmacro{\jmm}{\j-0.18}
      \pgfmathsetmacro{\ip}{\i+0.36}
      \pgfmathsetmacro{\ipp}{\i+0.18}
      \draw[relg] (\im,\j) .. controls (\imm,\jpp) .. (\i,\jp);
      \draw[relg] (\i,\jm) .. controls (\ipp,\jmm) .. (\ip,\j);
    }
  }
  \draw[line width=0.9pt] (2,3) circle (0.24);
  \draw[line width=0.9pt] (4,1) circle (0.24);
\end{scope}
\node[font=\small] at (2.5,-0.75) {the grid $\Z^2$};
\node[font=\small] at (9.5,-0.75) {$xy=yx$};
\node[font=\small] at (16.5,-0.75) {$xy=yx=0$};
\end{tikzpicture}
\caption{Grid poset, persistence, ephemeral, and staircase modules.
\newline
\textbf{Left}: a patch of the grid $\Z^2$, with $x$ pointing east and $y$ pointing north. 
\newline
\textbf{Centre}: persistence modules are its representations with commuting squares. 
\newline 
\textbf{Right}: ephemeral modules; dotted red arcs depict the zero relations $xy=yx=0$, and the grey strip is a staircase curve $I$, from $\tl(I)$ to $\br(I)$, the two circled vertices.}
\label{fig:grid}
\end{figure}

Figure~\ref{fig:grid} illustrates these notions: persistence modules are the representations of the grid with commuting squares, ephemeral modules are those in which every mixed path of length two acts by zero, and a staircase curve is the support of a string of the latter bound quiver.

\subsection{The scope of the kissing correspondence}\label{ssec: kissing correspondence}
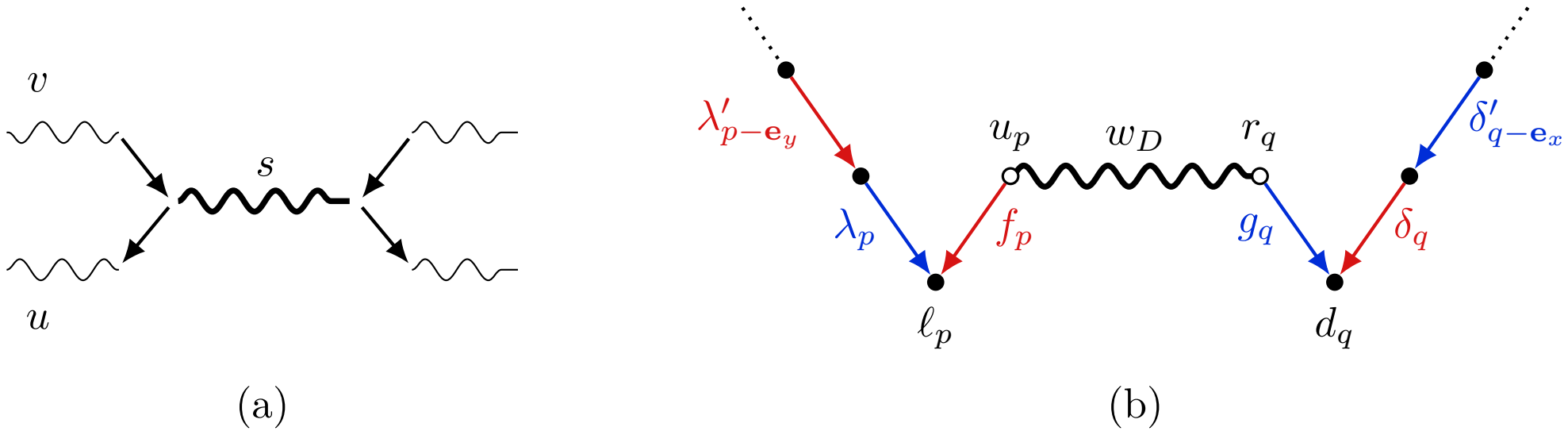
\begin{figure}[ht]
\centering
\begin{tikzpicture}[fig=1, scale=0.52, every node/.style={font=\small}]
 \draw[-,decorate,decoration=snake,line width=1.4pt] (0.15,0) --(2.9,0);
 \node at (1.55,0.55) {$s$};
 \draw[arr] (-0.75,1) -- (0,0.05);
 \draw[-,decorate,decoration=snake] (-0.8,1.1) -- (-2.6,1.1);
 \node at (-2.1,1.9) {$v$};
 \draw[arr] (3.85,1) -- (3.1,0.05);
 \draw[-,decorate,decoration=snake] (3.9,1.1) -- (5.6,1.1);
 \draw[arr] (0,-0.1) -- (-0.75,-1);
 \draw[-,decorate,decoration=snake] (-2.6,-1.1) -- (-0.8,-1.1);
 \node at (-2.1,-1.9) {$u$};
 \draw[arr] (3.1,-0.1) -- (3.85,-1);
 \draw[-,decorate,decoration=snake] (3.9,-1.1) -- (5.6,-1.1);
 \node at (1.5,-3.3) {(a)};
\begin{scope}[xshift=13.5cm,yshift=-0.2cm]
 \draw[-,decorate,decoration=snake,line width=1.4pt] (0,0.6) --(4,0.6);
 \node at (2,1.2) {$w_D$};
 \node[vD,label=above:{$u_p$}] (up) at (0,0.6) {};
 \node[vD,label=above:{$r_q$}] (rq) at (4,0.6) {};
 \node[vB,label=below:{$\ell_p$}] (lp) at (-1.2,-1.1) {};
 \node[vB,label=below:{$d_q$}] (dq) at (5.2,-1.1) {};
 \node[vB] (Lp) at (-2.4,0.6) {};
 \node[vB] (lpm) at (-3.6,2.3) {};
 \node[vB] (Lq) at (6.4,0.6) {};
 \node[vB] (dqm) at (7.6,2.3) {};
 \draw[arr,Rr] (up)--node[right=1pt]{$f_p$}(lp);
 \draw[arr,Rb] (Lp)--node[left=1pt]{$\lambda_p$}(lp);
 \draw[arr,Rr] (lpm)--node[left=1pt]{$\lambda'_{p-\ey}$}(Lp);
 \draw[dotted,line width=0.8pt] (-4.3,3.3)--(lpm);
 \draw[arr,Rb] (rq)--node[left=1pt]{$g_q$}(dq);
 \draw[arr,Rr] (Lq)--node[right=1pt]{$\delta_q$}(dq);
 \draw[arr,Rb] (dqm)--node[right=1pt]{$\delta'_{q-\ex}$}(Lq);
 \draw[dotted,line width=0.8pt] (8.3,3.3)--(dqm);
 \node at (2,-3.1) {(b)};
\end{scope}
\end{tikzpicture}
\caption{General kissing phenomenon and cohook completion in our special setting.
\newline
\textbf{(a)} A kiss from $u$ to $v$ along $s$: the two boundary arrows of $u$ point out of $s$, and those of $v$ point into $s$. All four boundary letters must exist. 
\newline
\textbf{(b)} The cohook completion of the death word $w_D$ in quiver $R$: its arms pass through $\ell_p$ and $d_q$, and continue down the column of $p$ and west along the row of $q$.}
\label{fig:kiss}
\end{figure}

A kiss from a string $u$ to a string $v$ consists of a common substring occurrence which is an internal quotient substring of $u$ and an internal submodule substring of $v$, allowing reversal when comparing the two occurrences. All four boundary letters are required. 
A kiss is illustrated in Figure~\ref{fig:kiss}, together with the cohook completion which is used in Proposition~\ref{prop:kisses}.

We use cohook completion and the fringed algebra in the sense of \cite[Sections 3--4]{BD}; see also \cite[Sections~2.1--2.2]{PPP} for similar combinatorics. For a finite-dimensional gentle algebra $A$, from \cite[Theorems~4.3 and 4.4]{BD} we have 
\begin{equation}\label{eq:kiss-standard}
 \#\operatorname{kiss}(\cohook(u),\cohook(v))
   =\dim_k\Hom_A(M(u),\tau_A M(v)).
\end{equation}

Recall that the \emph{Auslander--Reiten formula} asserts
\begin{equation}\label{eq:AR}
 \dual\Ext_A^1(Y,X)\cong\overline{\Hom}_A(X,\tau_A Y),
\end{equation}
where the bar denotes the quotient by maps factoring through injectives and $\dual=\Hom_k(-,k)$. A basis of extensions between string modules is described in \cite[Theorem~8.5]{BD} and \cite[Theorem~A]{CPS}. 
In particular, in \cite[Corollary~8.3, Lemma~8.4 and Theorem~8.5]{BD} the authors used the kissing phenomenon and cohook completion in the fringed quiver to give a combinatorial basis of $\Ext_A^1(Y,X)$, for a pair of string modules over any gentle algebra. 
We remark that an arbitrary extension class is a linear combination of the aforementioned basis, and its middle term need not have the form of a single basis extension. Hence, \eqref{eq:kiss-standard} counts a basis \emph{before} taking the quotient in \eqref{eq:AR}. The latter quotient is dual to the extension space.

\section{The superimposed gentle quiver}\label{sec:quiver}
\subsection{Arrows and relations}\label{ssec:arrows}
We encourage the reader to consult Figure~\ref{fig:tile} while reading the following notation and details. First, at each $i\in\Z^2$ we consider a rectangular tile and six vertices
\[
 u_i=u\ell_i,\qquad U_i=ur_i,\qquad \ell_i,\qquad r_i,
 \qquad L_i=d\ell_i,\qquad d_i=dr_i.
\]
Then, as in the following arrow table, we fix all orientations and grade shifts:
\begin{center}
\renewcommand{\arraystretch}{1.17}
\begin{tabular}{lll@{\qquad}lll}
\toprule
Arrow&Source $\to$ target&color&Arrow&Source $\to$ target&color\\
\midrule
$\lambda_i$&$L_i\to\ell_i$&\cb{blue}&$\lambda'_i$&$\ell_i\to L_{i+\ey}$&\cred{red}\\
$\delta_i$&$L_i\to d_i$&\cred{red}&$\delta'_i$&$d_i\to L_{i+\ex}$&\cb{blue}\\
$\upsilon_i$&$u_i\to U_i$&\cb{blue}&$\upsilon'_i$&$U_i\to u_{i+\ex}$&\cred{red}\\
$\rho_i$&$r_i\to U_i$&\cred{red}&$\rho'_i$&$U_i\to r_{i+\ey}$&\cb{blue}\\
$f_i$&$u_i\to\ell_i$&\cred{red}&$g_i$&$r_i\to d_i$&\cb{blue}\\
\bottomrule
\end{tabular}
\end{center}
Here, $\lambda'_i, \delta'_i, \upsilon'_i$, and $\rho'_i$ are inter-tile arrows, but the others are intra-tile and inside the tile at grade $i\in\Z^2$. 
Every composable pair of arrows of the same color is a quadratic relation; more specifically, \cb{blue$\cdot$blue $=0$}, and \cred{red$\cdot$red $=0$}. Thus, with the left-to-right path composition, the relations are:
\begin{equation}\label{eq:relations}
\begin{gathered}
 \cred{\upsilon'_{i-\ex}f_i=f_i\lambda'_i=0},\qquad
 \cb{\upsilon_i\rho'_i=0},\qquad \cred{\rho_i\upsilon'_i=0},\\
 \cb{\rho'_{i-\ey}g_i=g_i\delta'_i=0},\qquad
 \cb{\delta'_{i-\ex}\lambda_i=0},\qquad\cred{\lambda'_{i-\ey}\delta_i=0}.
\end{gathered}
\end{equation}

\medskip

Throughout, $R$ denotes the bound quiver described above, and by $A_\Omega$ we denote the algebra on the tiles of a finite rectangle $\Omega$; see Lemma \ref{lem:gentle}. We split the set of vertices in the tile corresponding to $i\in\Z^2$ into \textbf{\emph{birth vertices}} $\{L_i,\ell_i,d_i\}$ and \textbf{\emph{death vertices}} $\{U_i,u_i,r_i\}$; we then denote their respective unions over all grades by $V_B$ and $V_D$. Observe that only the arrows $f_i$ and $g_i$ pass between the two parts; and both go from $V_D$ to $V_B$. 

For better visualization of the preceding description, in Figures~\ref{fig:tile}, \ref{fig:RS} and~\ref{fig:pair}, the arrows are drawn in their colors (blue and red), and also the vertices of $V_B$ are shown in black (solid) $\bullet$ circles, whereas the vertices of $V_D$ appear in white (empty) $\circ$ circles. The tiles are shaded in a checker pattern.

\begin{figure}[ht]
\centering
\begin{tikzpicture}[fig=1, x=1.3cm, y=1.3cm, every node/.style={font=\small}]
  \begin{scope}[on background layer]
    \fill[tilebg] (0,0) rectangle (4,3.4);
  \end{scope}
  \node[vD,label=above:{$u_{i}$}]         (u)  at (1.4,2.5) {};
  \node[vD,label=above left:{$U_{i}$}] (ur) at (2.6,2.5) {};
  \node[vB,label=left:{$\ell_{i}$}]       (l)  at (0.4,1.7)  {};
  \node[vD,label=right:{$r_{i}$}]         (r)  at (3.6,1.7)  {};
  \node[vB,label=below:{$L_{i}$}]         (dl) at (1.4,0.9) {};
  \node[vB,label=below:{$d_{i}$}]         (d)  at (2.6,0.9) {};
  \node at (2,1.7) {\Large $i$};
  \draw[arr,Rb] (u)  -- node[below]{$\upsilon_i$}(ur);
  \draw[arr,Rr] (dl) -- node[below]{$\delta_i$}(d);
  \draw[arr,Rr] (u)  -- node[right=2pt]{$f_i$}(l);
  \draw[arr,Rb] (r)  -- node[left=2pt]{$g_i$}(d);
  \draw[arr,Rb] (dl) -- node[right=2pt]{$\lambda_i$}(l);
  \draw[arr,Rr] (r)  -- node[left=2pt]{$\rho_i$}(ur);
  \node[vD,label=right:{$u_{i+\ex}$}] (uR)  at (5.4,2.5) {};
  \node[vB,label=right:{$L_{i+\ex}$}] (dlR) at (5.4,0.9) {};
  \node[vB,label=above:{$L_{i+\ey}$}] (dlU) at (1.4,4.3) {};
  \node[vD,label=above:{$r_{i+\ey}$}] (rU)  at (3.6,5.1)  {};
  \draw[arr,Rr] (ur) -- node[above,pos=0.62]{$\upsilon'_i$}(uR);
  \draw[arr,Rb] (d)  -- node[below,pos=0.62]{$\delta'_i$}(dlR);
  \draw[arr,Rr] (l)  -- node[left=2pt,pos=0.6]{$\lambda'_i$}(dlU);
  \draw[arr,Rb] (ur) -- node[right=2pt,pos=0.6]{$\rho'_i$}(rU);
\end{tikzpicture}
\caption{The tile of $R$ at grade $i\in\Z^2$ (shaded) containing its six intra-tile arrows. The four longer arrows are inter-tile arrows to the adjacent tiles at grades $i+\ex$ and $i+\ey$. All arrows are drawn in the colors of the table. Vertices of $R$ are divided into two disjoint subsets; the black $\bullet$ vertices form $V_B$, and the white $\circ$ vertices form $V_D$.}
\label{fig:tile}
\end{figure}
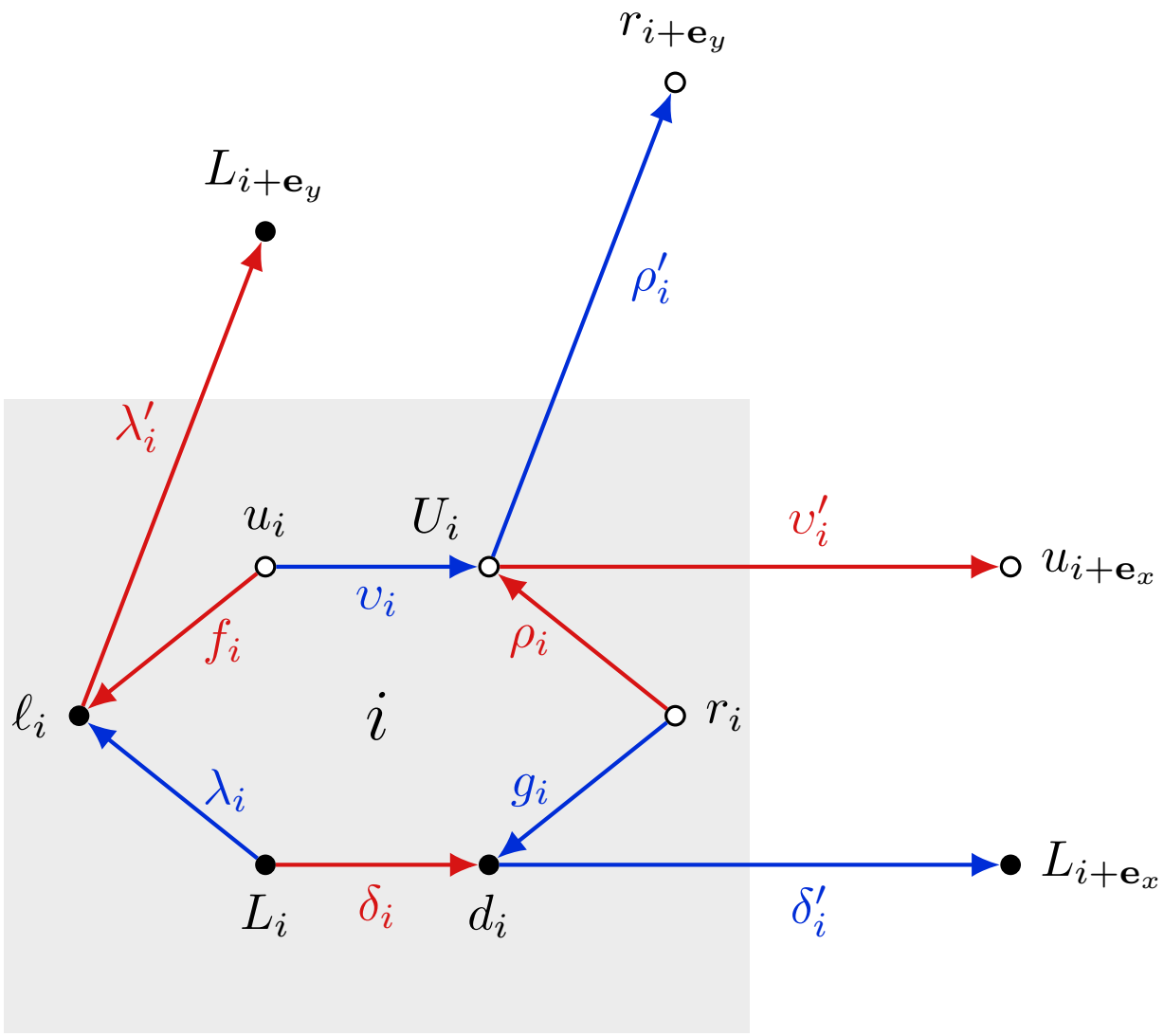

\begin{figure}[ht]
\centering
\begin{tikzpicture}[fig=1, x=0.9cm,y=0.82cm, every node/.style={font=\small}]
  \def\tile#1#2#3#4{
    \begin{scope}[shift={(#1,#2)}]
      \ifnum#3=1
        \begin{scope}[on background layer]
          \fill[tilebg] (0,0) rectangle (4,3);
        \end{scope}
      \fi
      \node[vD] (#4U#1#2)  at (1.5,2.5) {};
      \node[vD] (#4UR#1#2) at (2.5,2.5) {};
      \node[vB] (#4L#1#2)  at (1.0,1.5) {};
      \node[vD] (#4R#1#2)  at (3.0,1.5) {};
      \node[vB] (#4DL#1#2) at (1.5,0.5) {};
      \node[vB] (#4D#1#2)  at (2.5,0.5) {};
    \end{scope}
  }
  \tile{0}{0}{1}{a}\tile{4}{0}{0}{a}\tile{0}{3}{0}{a}\tile{4}{3}{1}{a}
  \foreach \p in {00,40,03,43} {
    \draw[arr,Rb] (aU\p)  -- (aUR\p);
    \draw[arr,Rb] (aDL\p) -- (aL\p);
    \draw[arr,Rb] (aR\p)  -- (aD\p);
    \draw[arr,Rr] (aR\p)  -- (aUR\p);
    \draw[arr,Rr] (aU\p)  -- (aL\p);
    \draw[arr,Rr] (aDL\p) -- (aD\p);
  }
  \draw[arr,Rr] (aUR00) -- (aU40);  \draw[arr,Rb] (aD00)  -- (aDL40);
  \draw[arr,Rr] (aUR03) -- (aU43);  \draw[arr,Rb] (aD03)  -- (aDL43);
  \draw[arr,Rr] (aL00)  -- (aDL03); \draw[arr,Rb] (aUR00) -- (aR03);
  \draw[arr,Rr] (aL40)  -- (aDL43); \draw[arr,Rb] (aUR40) -- (aR43);
  \node at (2,1.5) {$i$}; \node at (6,1.5) {$i{+}\ex$};
  \node at (2,4.5) {$i{+}\ey$}; \node at (6,4.5) {$i{+}\ex{+}\ey$};
  \node at (4,-0.6) {\large $R$};
  \begin{scope}[xshift=8.9cm]
  \tile{0}{0}{1}{b}\tile{4}{0}{0}{b}\tile{0}{3}{0}{b}\tile{4}{3}{1}{b}
  \foreach \p in {00,40,03,43} {
    \draw[arr,Rb] (bUR\p) -- (bU\p);
    \draw[arr,Rb] (bL\p)  -- (bDL\p);
    \draw[arr,Rb] (bD\p)  -- (bR\p);
    \draw[arr,Rr] (bR\p)  -- (bUR\p);
    \draw[arr,Rr] (bU\p)  -- (bL\p);
    \draw[arr,Rr] (bDL\p) -- (bD\p);
  }
  \draw[arr,Rr] (bU40)  -- (bUR00); \draw[arr,Rb] (bD00)  -- (bDL40);
  \draw[arr,Rr] (bU43)  -- (bUR03); \draw[arr,Rb] (bD03)  -- (bDL43);
  \draw[arr,Rr] (bDL03) -- (bL00);  \draw[arr,Rb] (bUR00) -- (bR03);
  \draw[arr,Rr] (bDL43) -- (bL40);  \draw[arr,Rb] (bUR40) -- (bR43);
  \node at (2,1.5) {$i$}; \node at (6,1.5) {$i{+}\ex$};
  \node at (2,4.5) {$i{+}\ey$}; \node at (6,4.5) {$i{+}\ex{+}\ey$};
  \node at (4,-0.6) {\large $S$};
  \end{scope}
\end{tikzpicture}
\caption{Four neighbouring tiles of $R$ (left), and of the graph $S$ of Lemma~\ref{lem:gentle} (right). In $R$, every composition of two arrows of the same color is zero, and the strings of the gentle algebras are the walks whose letters alternate in color. In $S$, the edges entering a vertex have one color and the edges leaving it have the other.}
\label{fig:RS}
\end{figure}
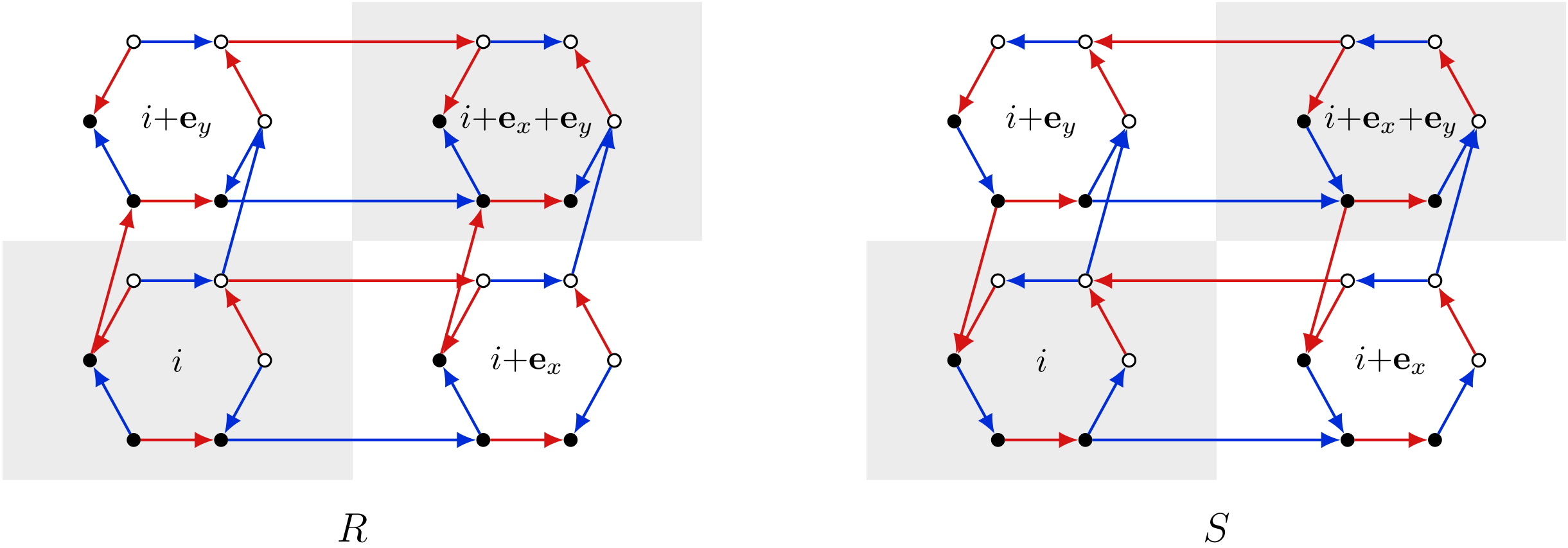

\begin{lemma}\label{lem:gentle}
For a finite rectangle $\Omega$ in the quiver $R$, let $A_\Omega$ denote the algebra on the tiles of~$\Omega$. 
\begin{enumerate}
    \item $A_\Omega$ is finite-dimensional and gentle. A reduced walk is a string if and only if its letters alternate in color. 
    \item Reverse $\lambda,\upsilon,g,\lambda',\upsilon'$ and call the resulting oriented graph $S$ (Figure~\ref{fig:RS}). Then, every string of $A_{\Omega}$ becomes a direct walk either in $S$ or $S^{\mathrm{op}}$.
\end{enumerate}
\end{lemma}
\begin{proof}
For (1), observe that there are at most two arrows entering or leaving a vertex, and arrows entering the same vertex, or leaving the same vertex, have different colors. This gives the conditions of a gentle bound quiver. Every path of length two uses an arrow between two tiles, which strictly increases a coordinate. Paths in a finite rectangle therefore have bounded length.

To finish the proof of (1), note that two successive direct letters, or two successive inverse letters, are permitted exactly when their colors differ. A reduced change of direction also uses different colors by the preceding incidence condition. This proves the string criterion. For (2), after the indicated reversals, the incoming edges at each vertex of $S$ all have one color and the outgoing edges the other. Alternation is consequently equivalent to following a single orientation of $S$.
\end{proof}

We use the arrow table and \eqref{eq:relations} throughout. Compare \cite[Construction~6.3 and Figure~4]{BO}; the directions and shifts here are fixed by the table. In particular, the lower auxiliary arrow is {\color{blue}$g_i: r_i\to d_i$} in $R$, and the vertical inter-tile arrows increase the grade by $\ey$. Compatibility with a pair of end-modules will be imposed explicitly below.

\subsection{Lifts of ephemeral modules}\label{ssec:lifts}
For $i\in\Z^2$ and an ephemeral module $B$, put
\[
 (C_xB)_i:=B_i/xB_{i-\ex},\qquad \text{and} \qquad (C_yB)_i:=B_i/yB_{i-\ey}.
\]
Roughly speaking, $(C_xB)_i$ and $(C_yB)_i$ can be viewed as local cokernels at $i\in\Z^2$, respectively, under multiplication by $x$ and $y$.

Dually, for an ephemeral module $D$, put
\[
 (K_yD)_i:=\ker(y\,|\,D_i\to D_{i+\ey}),\quad \text{and} \quad
 (K_xD)_i:=\ker(x\,|\,D_i\to D_{i+\ex}).
\]
\begin{definition}[birth lifts and death lifts]\label{def:lifts}
Let $B$ and $D$ be ephemeral modules. Then,
\begin{enumerate}
    \item The \textbf{\emph{birth lift}} $\Bup(B)$ is supported on $V_B$, with spaces $B_i$ at $L_i$, $(C_xB)_i$ at $\ell_i$, and $(C_yB)_i$ at~$d_i$. The arrows $\lambda_i,\delta_i$ are the canonical quotient maps, and $\lambda'_i,\delta'_i$ are induced by $y$ and $x$, respectively.

    \item The \textbf{\emph{death lift}} $\Dup(D)$ is supported on $V_D$, with spaces $D_i$ at $U_i$, $(K_yD)_i$ at $u_i$, and $(K_xD)_i$ at~$r_i$. The arrows $\upsilon_i,\rho_i$ are inclusions, and $\upsilon'_i,\rho'_i$ are induced by $x$ and $y$, respectively.
\end{enumerate} 
\end{definition}

\begin{remark}
We note that the constructions of the birth lifts and death lifts in Definition \ref{def:lifts} are well-defined because $xy=yx=0$. Their restrictions to $L_i$ and $U_i$, together with two-arrow composites, recover $B$ and $D$. A morphism between birth lifts is determined by its maps at the $L_i$, since the remaining maps are forced by the quotients; for death lifts use the inclusions at the $U_i$. Conversely, morphisms of the underlying modules induce these maps by functoriality. Compare \cite[Lemma~6.4]{BO} on the respective parts.
\end{remark}

For a staircase $I=(\mathbf{c}_0,\ldots,\mathbf{c}_m)$, define the following strings in $R$
\begin{align}\label{eq:words}
 w_B(I)&:=\lambda_{\mathbf{c}_0}^{-1}s_1\cdots s_m\delta_{\mathbf{c}_m}, \quad \text{where}&
 s_j&:=\begin{cases}\delta_{\mathbf{c}_{j-1}}\delta'_{\mathbf{c}_{j-1}},&\mathbf{c}_j=\mathbf{c}_{j-1}+\ex,\\
 (\lambda'_{\mathbf{c}_j})^{-1}\lambda_{\mathbf{c}_j}^{-1},&\mathbf{c}_j=\mathbf{c}_{j-1}-\ey;
 \end{cases}\\
 w_D(I)&:=\upsilon_{\mathbf{c}_0}t_1\cdots t_m\rho_{\mathbf{c}_m}^{-1}, \quad \text{where}&
 t_j&:=\begin{cases}\upsilon'_{\mathbf{c}_{j-1}}\upsilon_{\mathbf{c}_j},&\mathbf{c}_j=\mathbf{c}_{j-1}+\ex,\\
 \rho_{\mathbf{c}_{j-1}}^{-1}(\rho'_{\mathbf{c}_j})^{-1},&\mathbf{c}_j=\mathbf{c}_{j-1}-\ey.
 \end{cases}\nonumber
\end{align}

The following lemma is handy in the later parts, as it allows us to treat the birth lift and death lift of each staircase in the algebraic setting of string modules.

\begin{lemma}\label{lem:lifts}
There are natural identifications $\Bup(k_I)=M(w_B(I))$ and $\Dup(k_I)=M(w_D(I))$ in the standard curve bases. Both strings visit each vertex at most once, hence they are thin. Moreover, the endpoints of $w_B(I)$ and $w_D(I)$ are respectively $\ell_{\tl(I)},d_{\br(I)}$ and $u_{\tl(I)},r_{\br(I)}$.
\end{lemma}
\begin{proof}
The letters in each word alternate in color. At $\ell_i$ the birth lift is nonzero exactly at the first grade and at the lower end of a south step; at $d_i$ it is nonzero exactly at the last grade and at the left end of an east step. At $u_i$ the death lift is nonzero exactly at the first grade and at the right end of an east step; at $r_i$ it is nonzero exactly at the last grade and at the upper end of a south step. These are precisely the occurrences in \eqref{eq:words}; their nonzero arrow maps are identities.
\end{proof}

\section{Extensions and corner kisses}\label{sec:ext}

In this section, we prove Theorem~\ref{thm:A} and Corollary~\ref{cor:B}, and further study the behavior of kisses between the death and birth curves.

\subsection{Intrinsic corner spaces}\label{ssec:corners}
For $p, q\in\Z^2$, and arbitrary ephemeral $B$ and $D$, define
\begin{align}\label{eq:corners}
 T_p(D)&:=(K_yD)_p/xD_{p-\ex},&
 S_p(B)&:=\ker\big(y\,|\, (C_xB)_p\to B_{p+\ey}\big),\\
 T'_q(D)&:=(K_xD)_q/yD_{q-\ey},&
 S'_q(B)&:=\ker\big(x\,|\, (C_yB)_q\to B_{q+\ex}\big).\nonumber
\end{align}
For $T_p(D)$ and $T'_q(D)$, note that the denominators are contained in the numerators, because $D$ is ephemeral. Moreover, the maps used in $S_p(B)$ and $S'_q(B)$ are well-defined because $B$ is ephemeral. These spaces are functorial in $D$ and $B$; in particular, they are independent of the choice of bases. 
In analogy to our earlier remarks on $(C_xB)_i$ and $(C_yB)_i$ defined in Subsection \ref{ssec:lifts}, for $p\in\Z^2$, roughly speaking, we can view $T_p(D)$ as a local top, and $S_p(B)$ as a local socle; this justifies the choice of notation for the above-mentioned spaces.

\begin{theorem}[corner extension space]\label{thm:Ext}
Let $B$ and $D$ be finite ephemeral modules. Then,
\begin{enumerate}
    \item $\Bup(B)$ and $\Dup(D)$ are Hom-orthogonal; that is, $\Hom(\Bup(B),\Dup(D))=\Hom(\Dup(D),\Bup(B))=0$.
    \item Every extension $0 \to \Dup(D) \to M \to \Bup(B) \to 0$ splits; that is, $\Ext^1(\Bup(B),\Dup(D))=0$. 
    \item There is an isomorphism of vector spaces \begin{equation}\label{eq:Ext}
 \Ext^1(\Dup(D),\Bup(B))\cong
 \bigoplus_p\Hom_k(T_p(D),S_p(B))
 \ \oplus\ \bigoplus_q\Hom_k(T'_q(D),S'_q(B)),
\end{equation}
which is natural in $B$ and $D$.
\end{enumerate}
\end{theorem}

\begin{proof}
For (1), observe that the supports of $\Bup(B)$ and $\Dup(D)$ are disjoint, so both Hom spaces vanish. 

For (2), each auxiliary arrow starts on the death submodule and ends at a birth vertex, where this submodule is zero. It therefore acts by zero. Since there is no arrow from $V_B$ to $V_D$, restriction to the two parts gives the required splitting.

For $(3)$, in an extension with birth submodule and death quotient, the vector spaces and all non-auxiliary arrow maps are fixed by the endpoints. The only choices are
\[
 f_p:(K_yD)_p\to(C_xB)_p,\qquad \text{and} \qquad
 g_q:(K_xD)_q\to(C_yB)_q.
\]
The relations through these arrows are exactly
\begin{equation}\label{eq:compatibility}
 f_p x=0,\qquad yf_p=0,\qquad g_q y=0,\qquad xg_q=0.
\end{equation}
Consequently, $f_p$ factors uniquely through a map $F_p:T_p(D)\to S_p(B)$, and $g_q$ factors uniquely through a map $G_q:T'_q(D)\to S'_q(B)$.

An equivalence fixing the submodule and quotient is the identity at every vertex. There are therefore no further identifications between these choices. Pulling the direct sum back along the diagonal and pushing out along addition adds the auxiliary maps. Pushing out by a scalar multiplies them by that scalar. This gives the vector space isomorphism in \eqref{eq:Ext}. Finally, the pull-back along a morphism of $D$ and push-out along a morphism of $B$ compose the auxiliary maps with the induced maps, which shows that the isomorphism is natural in $B$ and $D$.
\end{proof}

Using the assertion and proof of Theorem \ref{thm:Ext}, we now introduce some useful terminology.

\begin{definition}[corner maps and coordinates]\label{Def:corner maps}
Let $p$ and $q \in \mathbb{Z}^2$.
\begin{enumerate}
    \item The two maps $F_p:T_p(D)\to S_p(B)$ and $G_q:T'_q(D)\to S'_q(B)$ in the proof of Theorem \ref{thm:Ext} are called the \textbf{\emph{corner maps}}. 
Furthermore, we write $E(B,D;F,G)$ for the resulting middle term of the extension corresponding to $(F,G)$ in \eqref{eq:Ext}.

    \item For two staircases $B$ and $D$, put $M_B=\Bup(k_B)$ and $M_D=\Dup(k_D)$. The \textbf{\emph{coordinates}} of an extension class
\[
\xi=\bigl[0\longrightarrow M_B\longrightarrow E_\xi
\longrightarrow M_D\longrightarrow0\bigr]
\in\Ext^1(M_D,M_B)
\]
are the scalar entries of the image of $\xi$ under \eqref{eq:Ext} in the standard curve bases of Lemma~\ref{lem:lifts}, one for each common corner. We write these as \((\varepsilon_{\tl},\varepsilon_{\br})\), setting a coordinate to zero when the corresponding corners do not coincide.
\end{enumerate}
\end{definition}

\begin{remark}\label{Rem:essential condition in corner maps and coordinates}
To clarify the above notions, we emphasize that
\begin{enumerate}
    \item The equations \eqref{eq:compatibility} are part of the definition of the module $E(B,D;F,G)$, introduced in Definition \ref{Def:corner maps}. In particular, for $E(B,D;F,G)$, it does not suffice to require $f:K_yD\to C_xB$ and $g:K_xD\to C_yB$ to be morphisms of modules; see Example~\ref{ex:compat}(1).
    
    \item The coordinates \((\varepsilon_{\tl},\varepsilon_{\br})\) of an extension $\xi$ distinguish extension classes with fixed end terms, but distinct pairs may give isomorphic middle terms; see Example~\ref{ex:compat}(2).
\end{enumerate}
\end{remark}

\begin{example}\label{ex:compat}
We use the same notation and assumptions as in Theorem \ref{thm:Ext} and Definition \ref{Def:corner maps}.
\begin{enumerate}
    \item Let $D$ be the thin module with one-dimensional spaces at $\mathbf{0},\mathbf{e}_x, \mathbf{e}_y$, with \(x:D_{\mathbf{0}}\to D_{\ex}\) and \(y:D_{\mathbf{0}}\to D_{\ey}\) both the identity, and zero elsewhere. Moreover, let $B=k_{\{\ex\}}$. Evidently, both $B$ and $D$ are ephemeral. 
    Take $g=0$, and note that the map $f:K_yD\to C_xB$ which is the identity at $\ex$ and zero elsewhere is a persistence morphism: {\((K_yD)_{\mathbf{0}}=0\)}, so there is no nonzero incoming map to the component at $\ex$ in $K_yD$. Observe that \(f_{\ex}x:D_{\mathbf{0}}\to(C_xB)_{\ex}\) is nonzero. 
    However, these data do not define a representation of $R$, because they fail to satisfy equations \eqref{eq:compatibility}. This particularly shows that, for the relations used here, the data of \cite[Definition 6.1]{BO} entering \cite[Construction 6.3]{BO} must be restricted to those satisfying \eqref{eq:compatibility}. The issue concerns arbitrary data in that definition. The maps of \cite[Construction~6.2]{BO} satisfy the equations; see Proposition~\ref{prop:actual}. 

    \item In Figure \ref{fig:pair}, consider the staircases
\[
B:(0,1)\to(0,0)\to(1,0),
\qquad \text{and} \qquad
D:(0,1)\to(1,1)\to(1,0).
\]
Since $B$ and $D$ share both corners, by Corollary \ref{cor:pair}, we have $\Ext^1(M_D,M_B)\cong k^2$.
Choose \(\lambda\in k\setminus\{0,1\}\), for instance \(\lambda=2\) over \(\mathbb C\), and consider the extension classes
\[
\xi\longleftrightarrow(1,1),
\qquad
\eta\longleftrightarrow(\lambda,\lambda).
\]
Note that $\xi$ and $\eta$ are distinct extension classes, because their coordinate pairs differ. Nevertheless, their middle terms satisfy
$E_\xi\cong M(w_{D,B},1)\cong E_\eta$, because both pairs have the same ratio $\mu=\frac{\varepsilon_{\br}}{\varepsilon_{\tl}}=1$. 
More explicitly, put $p=(0,1)$ and $q=(1,0)$. Both representations have the prescribed internal lift maps: in \(E_\xi\), the auxiliary maps \(f_p,g_q\) have scalar \(1\), whereas in \(E_\eta\), both have scalar \(\lambda\). An isomorphism \(h:E_\xi\to E_\eta\) is given by multiplication by \(\lambda\) at each birth vertex and by \(1\) at each death vertex.

Meanwhile, note that \(h\) acts on the birth end term \(M_B\) as \(\lambda\,\mathrm{id}_{M_B}\), rather than the identity. Although $h$ is an isomorphism of middle terms, the equivalence of extensions requires identity maps on both fixed end terms, which is not satisfied by $h$; compare with Remark \ref{Rem:essential condition in corner maps and coordinates}(2).
\end{enumerate}
\end{example}

\subsection{One birth curve and one death curve}\label{ssec:one birth-one death}
Let $B$ and $D$ be two staircase curves, and write $M_B=\Bup(k_B)$ and $M_D=\Dup(k_D)$. For brevity, we use \(\mathbf1_P\) as the indicator of a condition \(P\); namely:
\[
\mathbf1_P=
\begin{cases}
1&\text{if }P\text{ is true},\\
0&\text{if }P\text{ is false}.
\end{cases}
\]
Then, define $c(D,B):=\mathbf1_{\tl(D)=\tl(B)}+\mathbf1_{\br(D)=\br(B)}$. 
In other words, $c(D,B)$ counts the matching corners of the same type: it is $2$ if both pairs coincide, $1$ if exactly one pair coincides, and $0$ otherwise.

\medskip

\begin{figure}[ht]
\centering
\begin{tikzpicture}[fig=1, x=0.82cm,y=0.8cm, every node/.style={font=\small}]
  \begin{scope}[shift={(-4.55,2.2)},x=1.5cm,y=1.5cm]
    \foreach \x in {0,1} \foreach \y in {0,1}
      \draw[gray!55,line width=0.3pt,fill=gray!18] (\x-0.5,\y-0.5) rectangle (\x+0.5,\y+0.5);
    \draw[line width=1.6pt] (-0.12,0.88) -- (-0.12,-0.12) -- (0.88,-0.12);
    \draw[line width=1.6pt,densely dashed] (0.12,1.12) -- (1.12,1.12) -- (1.12,0.12);
    \foreach \x/\y in {0/0,1/0,0/1,1/1} \fill (\x,\y) circle (1.5pt);
    \node at (-0.3,0.4) {$B$};
    \node at (1.3,0.6) {$D$};
    \node[font=\scriptsize] at (0,1.72) {$p=(0,1)$};
    \node[font=\scriptsize] at (1,-0.72) {$q=(1,0)$};
  \end{scope}
  \node at (-3.6,-0.85) {(a)};
  \def\tile#1#2#3{%
    \begin{scope}[shift={(#1,#2)}]
      \ifnum#3=1
        \begin{scope}[on background layer]
          \fill[tilebg] (0,0) rectangle (4,3);
        \end{scope}
      \fi
      \node[vD] (U#1#2)  at (1.5,2.5) {};
      \node[vD] (UR#1#2) at (2.5,2.5) {};
      \node[vB] (L#1#2)  at (1.0,1.5) {};
      \node[vD] (R#1#2)  at (3.0,1.5) {};
      \node[vB] (DL#1#2) at (1.5,0.5) {};
      \node[vB] (D#1#2)  at (2.5,0.5) {};
    \end{scope}
  }
  \tile{0}{0}{1}\tile{4}{0}{0}\tile{0}{3}{0}\tile{4}{3}{1}
  \begin{scope}[on background layer]
    \draw[hl] (1.0,4.5)--(1.5,5.5)--(2.5,5.5)--(5.5,5.5)--(6.5,5.5)--(7.0,4.5)--(6.5,2.5)--(7.0,1.5)--(6.5,0.5)--(5.5,0.5)--(2.5,0.5)--(1.5,0.5)--(1.0,1.5)--(1.5,3.5)--cycle;
  \end{scope}
  \foreach \p in {00,40,03,43} {
    \draw[arr,Rb] (U\p)  -- (UR\p);
    \draw[arr,Rb] (DL\p) -- (L\p);
    \draw[arr,Rb] (R\p)  -- (D\p);
    \draw[arr,Rr] (R\p)  -- (UR\p);
    \draw[arr,Rr] (U\p)  -- (L\p);
    \draw[arr,Rr] (DL\p) -- (D\p);
  }
  \draw[arr,Rr] (UR00) -- (U40);  \draw[arr,Rb] (D00)  -- (DL40);
  \draw[arr,Rr] (UR03) -- (U43);  \draw[arr,Rb] (D03)  -- (DL43);
  \draw[arr,Rr] (L00)  -- (DL03); \draw[arr,Rb] (UR00) -- (R03);
  \draw[arr,Rr] (L40)  -- (DL43); \draw[arr,Rb] (UR40) -- (R43);
  \node at (2,1.5) {$(0,0)$}; \node at (5.9,1.5) {$(1,0)$};
  \node at (2.1,4.5) {$(0,1)$}; \node at (5.9,4.5) {$(1,1)$};
  \node[font=\scriptsize] at (0.75,5.2) {$f_p$};
  \node[font=\scriptsize] at (7.2,0.85) {$g_q$};
  \node[font=\scriptsize] at (4,6.0) {$w_D$};
  \node[font=\scriptsize] at (4,0.05) {$w_B$};
  \node at (4,-0.85) {(b)};
  \begin{scope}[shift={(9.3,2.0)},x=0.66cm,y=0.8cm]
    \draw[-,decorate,decoration=snake,line width=1.3pt] (0.55,2.2) -- (3.45,2.2);
    \node at (2,2.85) {$w_D$};
    \node[vD,label=above:{$u_p$}] (su) at (0,3.0) {};
    \node[vD,label=above:{$r_q$}] (sr) at (4,3.0) {};
    \draw[arr,Rb] (su) -- node[right=1pt,pos=0.3]{$\upsilon_p$} (0.5,2.25);
    \draw[arr,Rr] (sr) -- node[left=1pt,pos=0.3]{$\rho_q$} (3.5,2.25);
    \draw[-,decorate,decoration=snake,line width=1.3pt] (0.55,0.8) -- (3.45,0.8);
    \node at (2,0.2) {$w_B$};
    \node[vB,label=below:{$\ell_p$}] (sl) at (0,0) {};
    \node[vB,label=below:{$d_q$}] (sd) at (4,0) {};
    \draw[arr,Rb] (0.5,0.75) -- node[right=1pt,pos=0.7]{$\lambda_p$} (sl);
    \draw[arr,Rr] (3.5,0.75) -- node[left=1pt,pos=0.7]{$\delta_q$} (sd);
    \draw[arr,Rr] (su) to[bend right=25] node[left=1pt]{$f_p$} (sl);
    \draw[arr,Rb] (sr) to[bend left=25] node[right=1pt]{$g_q$} (sd);
    \node at (2,-2.85) {(c)};
  \end{scope}
\end{tikzpicture}
\caption{\textbf{(a)} The spread $I=\{0,1\}^2$ (shaded), its birth curve $B$ (solid) and its closed death curve $D$ (dashed); they share the corners $p=\tl(B)=\tl(D)$ and $q=\br(B)=\br(D)$. 
\textbf{(b)} The band word $w_{D,B}=f_p^{-1}w_Dg_qw_B^{-1}$ in $R$ (highlighted): $w_D$ runs through the white vertices only, whereas $w_B$ through the black vertices only. 
\textbf{(c)} The general shape of $w_{D,B}$: the death word ends with the arrows $\upsilon_p$ and $\rho_q$ leaving its endpoints, the birth word with the arrows $\lambda_p$ and $\delta_q$ entering its endpoints, and the two are glued by $f_p$ and $g_q$, labeled in the diagram.}
\label{fig:pair}
\end{figure}
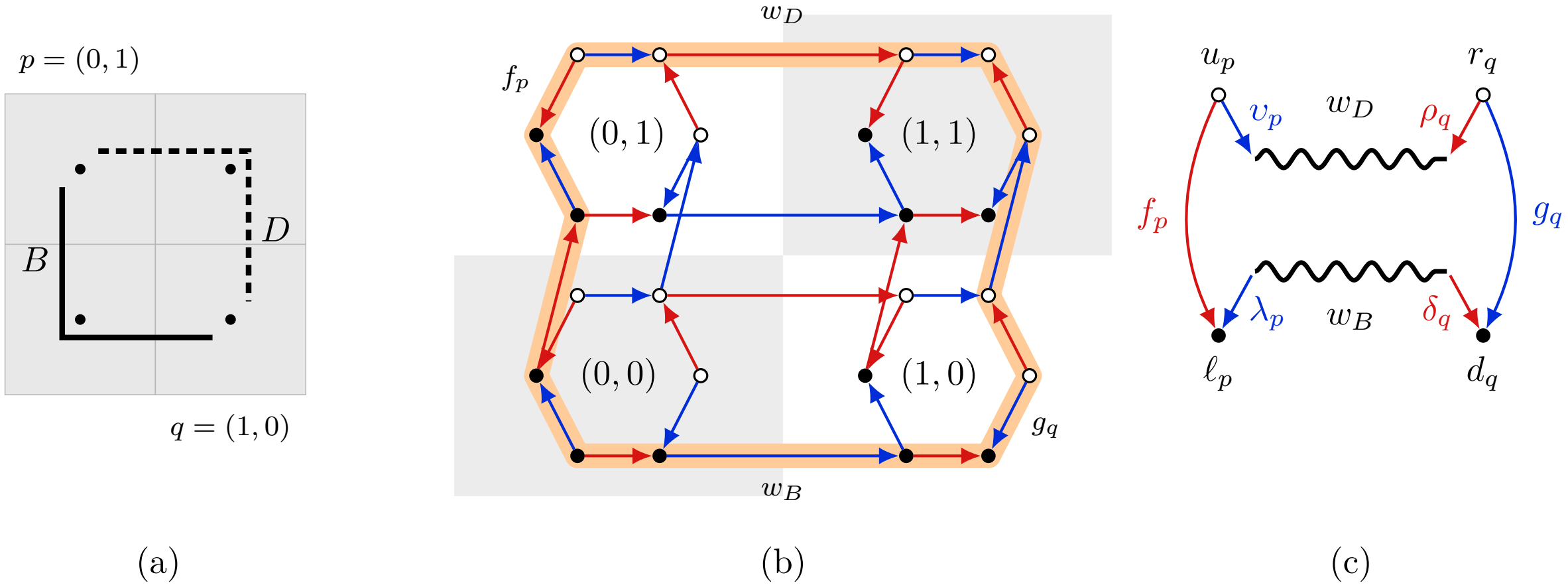

For the visualization of some phenomena discussed in the following results, we encourage the reader to consult Figure \ref{fig:pair}.

\begin{corollary}\label{cor:pair}
With the same notation as above, for two staircase curves $B$ and $D$, we have $\dim_k\Ext^1(M_D,M_B)=c(D,B)$. Here $w_B=w_B(B)$ and $w_D=w_D(D)$ as in \eqref{eq:words}.
For an extension $\xi \in \Ext^1(M_D,M_B)$, its coordinates $\eps_{\tl}$ and $\eps_{\br}$ are the scalar entries of $F_p$ and $G_q$ in the standard corner bases, where $p=\tl(D)$ and $q=\br(D)$; a coordinate is zero unless the corresponding corners coincide. Every nonzero class has a thin brick as middle term, as follows:
\begin{enumerate}
\item If only $\eps_{\tl}$ is nonzero, the middle term is the string module $M(w_D^{-1}f_p w_B)$.
\item If only $\eps_{\br}$ is nonzero, the middle term is the string module $M(w_Dg_qw_B^{-1})$.
\item If both $\eps_{\tl}$ and $\eps_{\br}$ are nonzero, the middle term is the band module $M(w_{D,B},\mu)$, where
\begin{equation}\label{eq:pairband}
 w_{D,B}=f_p^{-1}w_Dg_qw_B^{-1},\qquad \text{and} \qquad
 \mu=\eps_{\br}/\eps_{\tl}.
\end{equation}
\end{enumerate}
\end{corollary}

\begin{remark}\label{rem:pair}
Using the same notation and convention as in Corollary \ref{cor:pair}, the following are equivalent:
\begin{enumerate}
    \item[(i)] $\dim_k\Ext^1(M_D,M_B)=2$;
    \item[(ii)] the staircase curves $B$ and $D$ share both corners;
    \item[(iii)] $w_{D,B}$ is a band word.
\end{enumerate}
In that case, up to isomorphism of the middle term, with regard to Corollary \ref{cor:pair}, the nonzero classes give the two string modules in $(1)$ and $(2)$ and the bands in $(3)$, parametrized by $\mu\in k^*$.
\end{remark}

Before we prove the above statements, let us remark that Figure~\ref{fig:pair} illustrates the preceding corollary and remark for the two curves of the spread $I=\{0,1\}^2$, which share both corners.

\begin{proof}[Proof of Corollary \ref{cor:pair} and Remark \ref{rem:pair}]
As before, $M_B=\Bup(k_B)$ and $M_D=\Dup(k_D)$. 
Let $p=\tl(D)$ and $q=\br(D)$, and put $w_B:=w_B(B)$ and $w_D:=w_D(D)$; see (\ref{eq:words}). Moreover, as in Lemma~\ref{lem:lifts}, fix the standard curve bases of $\Bup(k_B)=M(w_B)$ and $\Dup(k_D)=M(w_D)$. By the occurrence list in that lemma, $(K_y k_D)_{p'}$ contributes to $T_{p'}$ only for $p'=p$: at the right end of an east step its generator lies in the image of $x$. Dually, the only $\ell$-occurrence killed by $\lambda'$ is the first. Thus $T_{p'}(k_D)$ and $S_{p'}(k_B)$ are copies of $k$ precisely at the respective top-left corners and vanish elsewhere. Interchanging the axes gives the primed assertion.

Under the isomorphism \eqref{eq:Ext} from Theorem \ref{thm:Ext}, an extension class
\[
\xi=
\bigl[0\longrightarrow M_B\longrightarrow E_\xi
\longrightarrow M_D\longrightarrow0\bigr]
\]
has corner components $F_p:T_p(k_D)\longrightarrow S_p(k_B)$ and $G_q:T'_q(k_D)\longrightarrow S'_q(k_B)$. 
Moreover, let $\eps_{\tl}$ and $\eps_{\br}$ be their scalar coefficients in the standard corner bases, setting the coefficient to zero when its source or target is zero. Equivalently, these $\eps_{\tl}$ and $\eps_{\br}$ are the scalars on the auxiliary arrows $f_p $ and $g_q$ in the corresponding representative.

The map $\xi\mapsto(\eps_{\tl},\eps_{\br})$ identifies
$\Ext^1(M_D,M_B)$ with the coordinate subspace of $k^2$ specified by
\[
\eps_{\tl}=0\quad\text{if }\tl(D)\ne\tl(B),
\qquad \text{and} \qquad
\eps_{\br}=0\quad\text{if }\br(D)\ne\br(B).
\]
Consequently, $\dim_k\Ext^1(M_D,M_B)=c(D,B)$. This proves the main assertion of the corollary.

\medskip

Now we prove the statements (1)-(3). Observe that the zero class is the split extension, with middle term $M_B\oplus M_D$. 
By Lemma~\ref{lem:lifts}, the birth and death lifts are paths with disjoint vertex supports, and neither path repeats a vertex. A single nonzero auxiliary map joins these paths into the string in (1) or (2). Rescaling the birth curve basis makes that map the identity. Then, in these two cases, we have that for a nonzero class:
\begin{enumerate}
\item If $\eps_{\tl}\ne0$ and $\eps_{\br}=0$, then
$E_\xi\cong M(w_D^{-1}f_p w_B)$.
\item If $\eps_{\tl}=0$ and $\eps_{\br}\ne0$, then 
$E_\xi\cong M(w_Dg_qw_B^{-1})$.
\end{enumerate}

For (3), when both auxiliary maps are nonzero, they join the paths into the cyclic word $w_{D,B}$. This word is primitive because $f_p$ occurs exactly once. Rescaling the birth curve basis by $\eps_{\tl}$ normalizes $f_p$ to $1$ and changes the scalar on $g_q$ to
$\eps_{\br}/\eps_{\tl}$, giving \eqref{eq:pairband}, more specifically
\[E_\xi\cong M(w_{D,B},\mu),\qquad \text{for} \qquad w_{D,B}:=f_p^{-1}w_Dg_qw_B^{-1},\qquad \text{and} \qquad
\mu:=\frac{\eps_{\br}}{\eps_{\tl}},\]
where $g_q$ acts by $\mu$ and every other arrow occurrence in the word acts by the identity.

Finally, in (1)--(3) the middle term is thin and its nonzero arrows connect its support. Every endomorphism is therefore a single scalar. For Remark~\ref{rem:pair}, the word closes exactly when both pairs of corners match, and we have just proved its primitivity in that case. An isomorphism restricts to a scalar on each of $M_B$ and $M_D$, so the two entries are multiplied by the same nonzero factor. This preserves the zero pattern and, when both entries are nonzero, their ratio. Conversely these data suffice by the normalizations above.
\end{proof}

\subsection{Which kisses survive?}
\begin{proposition}\label{prop:kisses}
Let $B$ and $D$ lie strictly inside a finite rectangle $\Omega$, and put $p=\tl(D)$, $q=\br(D)$. 
\begin{enumerate}
    \item The number of kisses from $\cohook(w_B)$ to $\cohook(w_D)$ is given by 
    \begin{equation}\label{eq:kisscount}
 \#\operatorname{kiss}(\cohook(w_B),\cohook(w_D))
 =\dim_k(C_xk_B)_p+\dim_k(C_yk_B)_q.\end{equation}
 Moreover, $\dim_k(C_xk_B)_p=1$ exactly when $p=\tl(B)$ or $p,p+\ey\in B$; and $\dim_k(C_yk_B)_q=1$ exactly when $q=\br(B)$ or $q,q+\ex\in B$. 

    \item In $\overline{\Hom}_{A_\Omega}(M_B,\tau M_D)$ the maps of the common-corner kisses give a basis. The corresponding connecting arrows give the arrow-extension basis of $\Ext^1(M_D,M_B)$. The maps of all other kisses factor through injectives.

     \item There are no kisses from $\cohook(w_D)$ to $\cohook(w_B)$. Hence, $\Ext^1(M_B,M_D)=0$.
\end{enumerate}

\end{proposition}
\begin{proof}
To verify the assertions, we use the combinatorics of the kissing phenomenon recalled in Subsection \ref{ssec: kissing correspondence}; more specifically equation \eqref{eq:kiss-standard}. 
In particular, at the left endpoint of $w_D$, cohook completion uses $f_p$ and the maximal permitted path ending at $\ell_p$, read backwards away from $\ell_p$. This arm runs down its column. The right cohook uses $g_q$ and the maximal permitted path ending at $d_q$, running west along its row. The cohooks of $w_B$ use $\lambda'_{\tl(B)}$ and $\delta'_{\br(B)}$ and remain in $V_B$. Note that the hypothesis that $B$ and $D$ lie strictly inside the rectangle $\Omega$ ensures that all these shoulders exist; see \cite[Theorem~2.4, Proposition~3.8 and Theorem~4.3]{BD}. In particular the ordinary translate is obtained by adjoining the two available cohooks inside $\Omega$; and the fringed completion in \eqref{eq:kiss-standard} is used for counting.

(1) Let $C$ be the full birth subalgebra of $A_\Omega$, and let $I_C(v)$ denote its indecomposable injective at $v$. The arm description gives
\[
 (\tau_{A_\Omega}M_D)|_{V_B}\cong I_C(\ell_p)\oplus I_C(d_q).
\]
If the arms meet at a vertex, their occurrences are still distinct. Since no arrow leaves $V_B$, the restriction to $V_B$ is a subrepresentation which contains the image of every map from $M_B$. Thus
\[
 \Hom_{A_\Omega}(M_B,\tau M_D)
 \cong\Hom_C(M_B,I_C(\ell_p)\oplus I_C(d_q)),
\]
whose dimension is $\dim_k(M_B)_{\ell_p}+\dim_k(M_B)_{d_q}$, since evaluation gives $\Hom_C(X,I_C(v))\cong\dual X_v$. This proves \eqref{eq:kisscount}. 
The occurrence list in Lemma~\ref{lem:lifts} gives the two alternatives for each term. 
To identify the individual kisses in this computation, observe that each graph map has its target occurrence in a single arm: a substring meeting both arms would have to pass through a death vertex, whereas \(w_B\) lies entirely in \(V_B\). Moreover, each of the two evaluation summands has dimension at most one. Consequently, each nonzero summand accounts for exactly one kiss, even when the two arms visit a common vertex; see \cite[Theorem~4.3]{BD}.

(2) Let $p\neq\tl(B)$ and $p,p+\ey\in B$, and let $\phi:M_B\to I_C(\ell_p)\subseteq\tau M_D$ be the corresponding map; it is the graph map along the part of the column of $p$ from $\ell_p$ down to the grade where $B$ leaves this column. Put $J=I_{A_\Omega}(L_{p+\ey})$. It is supported on $V_B$: any path from the death part to an $L$-vertex would contain $f_i\lambda'_i$ or $g_i\delta'_i$. The path basis of $J$ consists of the two arms ending at $L_{p+\ey}$, with a common terminal vertex. Projection to the column below $\lambda'_p$ gives $J\twoheadrightarrow I_C(\ell_p)$, since $\lambda'_p$ points out of that arm. Under evaluation, the induced map on $\Hom_C(M_B,-)$ is dual to $(M_B)_{\ell_p}\xrightarrow{\lambda'_p}(M_B)_{L_{p+\ey}}$, an isomorphism in this case. Thus $\phi$ factors through $J$. At $q$ use $I_{A_\Omega}(L_{q+\ex})$ and $\delta'_q$. Thus, every kiss which does not occur at a common corner gives a basis map factoring through an injective. Moreover, when both such maps occur, they are distinct, by their respective target arms and \cite[Theorem~4.3]{BD}. By \eqref{eq:AR} and Corollary~\ref{cor:pair}, the quotient has dimension $c(D,B)$, exactly the number of remaining maps. Their classes therefore form a basis. At a common corner the connecting letter is $f_p$ or $g_q$; setting its coefficient to $1$ and the other to $0$ gives precisely the corresponding arrow extension of Corollary~\ref{cor:pair}, as in \cite[Theorem~8.5]{BD}. This labels the two bases without identifying a space with its dual.

(3) Both cohooks of \(w_B\) stay in \(V_B\). Evidently, a permitted path ending at an \(L\)-vertex cannot cross an auxiliary arrow, since it would then contain \(f_i\lambda'_i\) or \(g_i\delta'_i\), contrary to \eqref{eq:relations}. Hence \(\tau M_B\) is supported on \(V_B\), so $\Hom(M_D,\tau M_B)=0$, which implies there are no kisses from $\cohook(w_D)$ to $\cohook(w_B)$. Therefore, by Auslander--Reiten duality \eqref{eq:AR}, we get $\Ext^1(M_B,M_D)=0$.
\end{proof}

To clarify some statements of Proposition \ref{prop:kisses}, we present the following example.

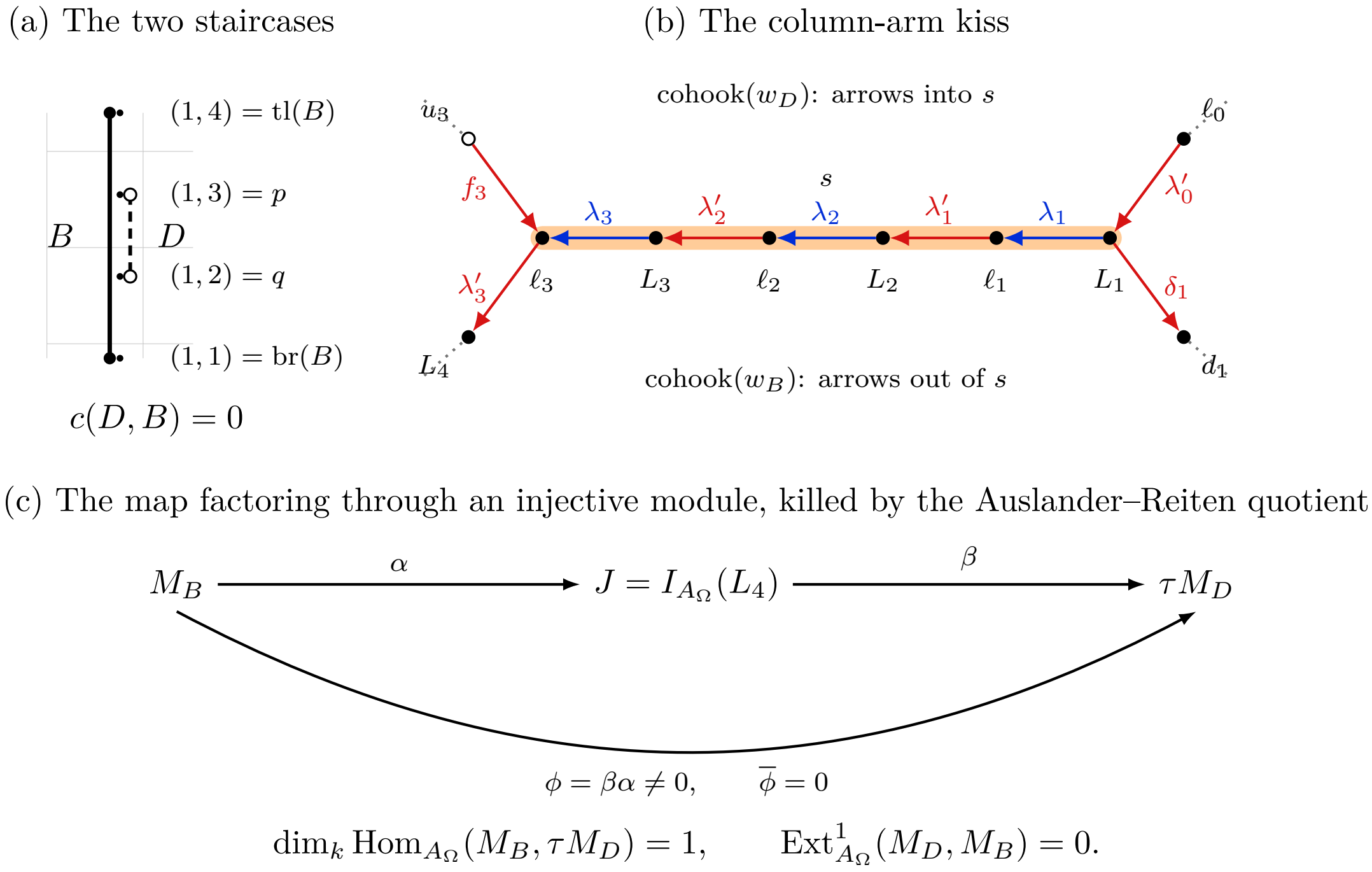
\begin{figure}[htbp]
\centering
\begin{tikzpicture}[fig=1,every node/.style={font=\scriptsize},
  kzmap/.style={-{Latex[length=1.8mm,width=1.3mm]},line width=.8pt,black},
  kzshoulder/.style={dotted,black!55,line width=.8pt}]
  \begin{scope}[x=.76cm,y=.85cm]
    \node[font=\small] at (1.7,5.1) {(a) The two staircases};
    \draw[gray!35,line width=.25pt] (0,1) grid (2,4);
    \foreach \j in {1,2,3,4} \fill[black] (1,\j) circle (1pt);
    \draw[black,line width=1.3pt] (.86,4)--(.86,1);
    \fill[black] (.86,4) circle (1.8pt);
    \fill[black] (.86,1) circle (1.8pt);
    \draw[black,densely dashed,line width=1.1pt] (1.14,3)--(1.14,2);
    \filldraw[black,fill=white,line width=.6pt] (1.14,3) circle (1.8pt);
    \filldraw[black,fill=white,line width=.6pt] (1.14,2) circle (1.8pt);
    \node[anchor=east,font=\small] at (.55,2.5) {$B$};
    \node[anchor=west,font=\small] at (1.33,2.5) {$D$};
    \node[anchor=west] at (1.5,4) {$(1,4)=\tl(B)$};
    \node[anchor=west] at (1.5,3) {$(1,3)=p$};
    \node[anchor=west] at (1.5,2) {$(1,2)=q$};
    \node[anchor=west] at (1.5,1) {$(1,1)=\br(B)$};
    \node[font=\small] at (1.5,.25) {$c(D,B)=0$};
  \end{scope}

  \begin{scope}[shift={(5.15cm,2.1cm)},x=1.18cm,y=1cm]
    \node[font=\small] at (2.5,2.23) {(b) The column-arm kiss};
    \node at (2.5,1.48) {$\cohook(w_D)$: arrows into $s$};
    \node at (2.5,-1.48) {$\cohook(w_B)$: arrows out of $s$};
    \draw[hl] (0,0)--(5,0);
    \node at (2.5,.6) {$s$};
    \foreach \j/\lab in {0/{\ell_3},1/{L_3},2/{\ell_2},3/{L_2},4/{\ell_1},5/{L_1}} {
      \node[vB] (kzs\j) at (\j,0) {};
      \node[anchor=north] at (\j,-.19) {$\lab$};
    }
    \draw[arr,Rb] (kzs1)--node[above]{$\lambda_3$}(kzs0);
    \draw[arr,Rr] (kzs2)--node[above]{$\lambda'_2$}(kzs1);
    \draw[arr,Rb] (kzs3)--node[above]{$\lambda_2$}(kzs2);
    \draw[arr,Rr] (kzs4)--node[above]{$\lambda'_1$}(kzs3);
    \draw[arr,Rb] (kzs5)--node[above]{$\lambda_1$}(kzs4);
    \node[vD] (kzu3) at (-.65,1.03) {};
    \node[anchor=south east] at (-.69,1.08) {$u_3$};
    \node[vB] (kzell0) at (5.65,1.03) {};
    \node[anchor=south west] at (5.69,1.08) {$\ell_0$};
    \node[vB] (kzL4) at (-.65,-1.03) {};
    \node[anchor=north east] at (-.69,-1.08) {$L_4$};
    \node[vB] (kzd1) at (5.65,-1.03) {};
    \node[anchor=north west] at (5.69,-1.08) {$d_1$};
    \draw[arr,Rr] (kzu3)--node[left=1pt]{$f_3$}(kzs0);
    \draw[arr,Rr] (kzell0)--node[right=1pt]{$\lambda'_0$}(kzs5);
    \draw[arr,Rr] (kzs0)--node[left=1pt]{$\lambda'_3$}(kzL4);
    \draw[arr,Rr] (kzs5)--node[right=1pt]{$\delta_1$}(kzd1);
    \draw[kzshoulder] (-1.04,1.43)--(kzu3);
    \draw[kzshoulder] (kzell0)--(6.04,1.43);
    \draw[kzshoulder] (-1.04,-1.43)--(kzL4);
    \draw[kzshoulder] (kzd1)--(6.04,-1.43);
  \end{scope}

  \node[font=\small] at (6.65,-.65) {(c) The map factoring through an injective module, killed by the Auslander--Reiten quotient};
  \node[font=\small] (kzMB) at (1.35,-1.5) {$M_B$};
  \node[font=\small] (kzJ) at (6.65,-1.5) {$J=I_{A_\Omega}(L_4)$};
  \node[font=\small] (kztau) at (11.95,-1.5) {$\tau M_D$};
  \draw[kzmap] (kzMB)--node[above]{$\alpha$}(kzJ);
  \draw[kzmap] (kzJ)--node[above]{$\beta$}(kztau);
  \draw[kzmap] (kzMB.south) to[out=-28,in=-152]
    node[below]{$\phi=\beta\alpha\ne0,\qquad\overline\phi=0$} (kztau.south);
  \node[font=\small] at (6.65,-4.2)
    {$\dim_k\Hom_{A_\Omega}(M_B,\tau M_D)=1,\qquad\Ext^1_{A_\Omega}(M_D,M_B)=0.$};
\end{tikzpicture}
\caption{A completed-string kiss which does not give a nonzero extension.
\newline
\textbf{(a)} The endpoints of $B$ and $D$ do not coincide. Solid birth and dashed death curves, with black and white endpoints, follow the running convention for our visualizations.
\newline
\textbf{(b)} The common substring is highlighted in orange, as in Figure~\ref{fig:pair}. This is an unfolded occurrence diagram: all arrows have their actual orientations and the red/blue colors of $R$; dotted lines indicate omitted continuations. 
\newline
\textbf{(c)} The associated map factors through an injective. The graph map $\alpha$ is the identity on $L_4$ and the vertices of $s$, and zero at the other vertices of $M_B$.  The map $\beta$ projects $J$ onto its column arm ending at $\ell_3$ and includes that arm into $\tau M_D$.}
\label{fig:kiss-zero-extension}
\end{figure}

\begin{example}
Take $B=\{(1,4),(1,3),(1,2),(1,1)\}$ and $D=\{(1,3),(1,2)\}$, translated into the interior of $\Omega$. Then $c(D,B)=0$, but $\#\operatorname{kiss}(\cohook(w_B),\cohook(w_D))=1$. Thus, observe that a completed-string kiss alone does not imply a nonzero extension, since its graph map can factor through an injective module. 

Figure~\ref{fig:kiss-zero-extension} visualizes this example explicitly, specializing the kiss and cohook arms in Figure~\ref{fig:kiss}.
For readability, write $L_j=L_{(1,j)}$, $\ell_j=\ell_{(1,j)}$, and similarly for the other vertices and arrows. The common substring is
\[
s=\lambda_3^{-1}(\lambda'_2)^{-1}\lambda_2^{-1}
  (\lambda'_1)^{-1}\lambda_1^{-1},
\]
running from $\ell_3$ to $L_1$; reversal is allowed when comparing its two occurrences. Its boundary arrows point outwards in $\cohook(w_B)$ and inwards in $\cohook(w_D)$, so it is a kiss.
Proposition~\ref{prop:kisses} gives exactly one kiss, since $(C_xk_B)_{(1,3)}\cong k$ and $(C_yk_B)_{(1,2)}=0$. The corresponding nonzero map $\phi:M_B\to\tau M_D$ factors through $J=I_{A_\Omega}(L_4)$ as in the proof of that proposition. Hence, its class in $\overline{\Hom}_{A_\Omega}(M_B,\tau M_D)$ vanishes, in agreement with \eqref{eq:AR} and Corollary~\ref{cor:pair}.
\end{example}
\par\smallskip

\section{The boundary class and the band criterion}\label{sec:band}
In this section, we prove both parts of Theorem~\ref{thm:C}, in Theorem~\ref{thm:bandcriterion} and Proposition~\ref{prop:actual}, respectively. In Section~\ref{sec:obs}, Proposition~\ref{prop:nonreal} shows that invertibility of the corner maps does not imply realizability. 
We begin by introducing some useful notation.

\subsection{The boundary maps}\label{ssec:boundary}
For clearer arguments below, we fix grades rather than leave the death shift implicit. For a finite persistence module $M$, set
\begin{equation}\label{eq:BD}
 B_i:=M_i/xyM_{i-\ex-\ey},\qquad \text{and} \qquad
 D_i:=\ker(xy:M_i\to M_{i+\ex+\ey}).
\end{equation}
Therefore, $D$ uses the \textbf{\emph{closed death} convention}: an element killed by the next diagonal map is recorded at its current grade \(i\), where it is still present, rather than at the shifted grade \(i+(1,1)\).

Both $B$ and $D$ are ephemeral. Furthermore, there are canonical identifications
\[
 K_yD=K_yM,\quad \text{and} \quad K_xD=K_xM,\quad \text{and} \quad
 C_xB=C_xM,\quad \text{and} \quad C_yB=C_yM.
\]

Here and below $K_yM_i$ means $\ker(y:M_i\to M_{i+\ey})$, and $K_xM_i$ means $\ker(x:M_i\to M_{i+\ex})$. We define the \textbf{\emph{auxiliary maps}} as $f_i:K_yM_i\longrightarrow M_i/xM_{i-\ex}$ and $g_i:K_xM_i\longrightarrow M_i/yM_{i-\ey}$, by inclusion followed by the quotient map; explicitly,
\begin{equation}\label{eq:boundarymaps}
f_i:{K_yM_i}
\ \hookrightarrow\ M_i
\ \twoheadrightarrow\ M_i/xM_{i-\ex},
\quad \text{ and } \quad
g_i:{K_xM_i}
\ \hookrightarrow\ M_i
\ \twoheadrightarrow\ M_i/yM_{i-\ey}.
\end{equation}
The first map in each composition given in (\ref{eq:boundarymaps}) is the inclusion of a kernel into \(M_i\); and the second one is the canonical quotient map. Hence, the auxiliary maps are given by
\[
f_i(\mathbf{v})=\mathbf{v}+xM_{i-\ex},
\qquad \text{and} \qquad
g_i(\mathbf{w})=\mathbf{w}+yM_{i-\ey}.
\]
Evidently, $f_i$ kills $xD_{i-\ex}$ and its image is killed by the induced $y$; similarly $g_i$ kills $yD_{i-\ey}$ and its image is killed by $x$. This proves \eqref{eq:compatibility}.

We now introduce the boundary representation associated with each finite persistence module. For an analogous description, see \cite[Definition~4 and Construction~6.2]{BO}.

\begin{definition}\label{Boundary map}
Let $M$ be a finite persistence module. With the same notation as above, the \textbf{\emph{boundary representation}} of $M$, denoted by $\partial_RM$, is a representation of $R$ consisting of the birth lift \(\mathsf B(B)\) on the birth vertices $V_B$; the death lift \(\mathsf D(D)\) on the death vertices $V_D$; and the auxiliary maps $f_i $ and $g_i$ joining these two parts.  The maps within each part are induced by the structure maps of \(M\).
\end{definition}

We remark that for each persistence module $M$, the above spaces and maps, together, form the representation denoted \(\partial_RM\). In particular, the subscript \(R\) specifies the quiver in which we realize the boundary invariant. 
We remark that this is the explicit bound-quiver realization of the boundary of \cite[Section 6]{BO}, with the conventions fixed by \eqref{eq:BD} and the arrow table.

\begin{proposition}\label{prop:actual}
For a finite persistence module $M$, there is a canonical exact sequence
\[
 0\longrightarrow\Bup(B)\longrightarrow\partial_RM
 \longrightarrow\Dup(D)\longrightarrow0.
\]
Under \eqref{eq:Ext}, its class is the family $(F_p,G_q)$ induced by \eqref{eq:boundarymaps}, and every $F_p,G_q$ is an isomorphism.
\end{proposition}
\begin{proof}
The spaces at $V_B$ form the stated subrepresentation. To identify $F_p$, put $K=K_yM_p$ and $X=xM_{p-\ex}$. Then
\[
 xD_{p-\ex}=K\cap X,
 \qquad \text{and} \qquad S_p(B)=(K+X)/X.
\]
For the first equality, $x\mathbf{m}\in K$ means $yx\mathbf{m}=0$, which is exactly $\mathbf{m}\in D_{p-\ex}$. For the second, the class of $\mathbf{z}\in M_p$ belongs to $S_p(B)$ precisely when $y\mathbf{z}=xy\mathbf{w}$ for some $\mathbf{w}\in M_{p-\ex}$; equivalently, $\mathbf{z}-x\mathbf{w}\in K$. Therefore, $F_p$ is the canonical isomorphism
\[
 K/(K\cap X)\ \xrightarrow{\sim}\ (K+X)/X.
\]
Interchanging the roles of $x$ and $y$ gives the assertion for $G_q$.
\end{proof}

\begin{remark}[Equality of the number of birth curves and death curves]
From the preceding proposition and its proof, it immediately follows that the numbers of birth and closed death curves with a given top-left corner agree, and similarly for the bottom-right corners, counting multiplicities by Corollary~\ref{cor:pair} and its proof; hence the total numbers agree. Compare \cite[Theorem~A]{BO} for the total counts.
\end{remark}

\subsection{An intrinsic criterion for band gluing}
The preceding isomorphisms characterize a larger class of gluing representations, without assuming the existence of an underlying persistence module. In the following theorem, we formally state this result.

\begin{theorem}\label{thm:bandcriterion}
For finite ephemeral modules $B$ and $D$, the following are equivalent:
\begin{enumerate}
    \item the representation $E(B,D;F,G)$ is a direct sum of band representations;
    \item all maps $F_p$ and $G_q$ in \eqref{eq:Ext} are isomorphisms (the zero representation is allowed).
\end{enumerate}
\end{theorem}
\begin{proof}
For each of the two arrow colors, the relations make the corresponding arrows a complex, as follows: there is at most one incoming and one outgoing arrow of that color at each vertex, and their composite is zero. Missing arrows are interpreted as zero maps. Call the representation color-exact if both complexes are exact at every vertex.

Every band representation is color-exact. This is because at each occurrence of a vertex the band has exactly one incident edge of each color, and on the occurrence spaces, a fixed-color complex is a direct sum of two-term complexes with invertible differential. In contrast, a finite string has an endpoint occurrence with a missing color edge, giving a nonzero homology class for that color. These statements also hold when a word repeats vertices: the occurrence spaces, not the vertex labels, determine the complexes. Exactness passes to direct sums and summands. By the string and band classification \cite{BR}, a finite-support representation is therefore color-exact if and only if it has only band summands.

For $E(B,D;F,G)$, exactness at $U_i$ and $L_i$ follows from the kernel and quotient definitions of the lifts. At $u_i$ the blue map is an inclusion, and at $\ell_i$ the blue map is a quotient. Red exactness at these two vertices says
\[
 \ker f_i=xD_{i-\ex},\qquad \text{and} \qquad \im f_i=\ker\lambda'_i,
\]
which is equivalent to $F_i$ being an isomorphism. At $r_i$ and $d_i$ the same argument with colors interchanged is equivalent to $G_i$ being an isomorphism. These are all vertices.
\end{proof}

Using the language and methodology employed in this work, we obtain the following corollary. 
This result recovers \cite[Proposition 6.15]{BO}, using only the algebraic framework of \cite{BR} in a finite rectangle and the color complexes above.  Theorem~\ref{thm:bandcriterion} identifies exactly which elements of the corner extension space enjoy the same property.

\begin{corollary}\label{cor:actualbands}
For every finite persistence module $M$, the representation $\partial_RM$ is a direct sum of band representations.
\end{corollary}
\begin{proof}
This immediately follows from Proposition~\ref{prop:actual} and Theorem~\ref{thm:bandcriterion}.
\end{proof}

\medskip

In the next lemma, we treat a sequence of staircase curves with compatibility at their ends, and analyze under which conditions they give rise to a band. Furthermore, we fully classify the band words of $R$, up to rotation and inversion. We use $w_B(I)$ and $w_D(I)$ as defined in (\ref{eq:words}).

\begin{lemma}\label{lem:bandwords}
Let $O=(D_1,B_1,\ldots,D_t,B_t)$ be staircase curves such that $\br(D_s)=\br(B_s)$ and $\tl(B_s)=\tl(D_{s+1})$, where indices are taken cyclically. Then
\begin{equation}\label{eq:cycleword}
 w_O=\prod_{s=1}^t
 f_{\tl(D_s)}^{-1}w_D(D_s)g_{\br(D_s)}w_B(B_s)^{-1}
\end{equation}
is a band word if and only if $O$ is not a repetition of a shorter sequence. 

Moreover, we have the following:
\begin{enumerate}
    \item Every band word of $R$ is of the form $ w_O$, up to rotation and inversion.
    \item The restrictions of $M(w_O,T)$ to $V_B$ and $V_D$ are, respectively, $\bigoplus_s M_{B_s}^{n}$ and $\bigoplus_sM_{D_s}^{n}$, where $n$ is the size of the matrix $T$.
\end{enumerate}
\end{lemma}
\begin{proof}
The letters of \eqref{eq:cycleword} alternate in color, and the auxiliary letters cut it into the curve words, which determine the curves. Any period must carry an $f^{-1}$-occurrence to another such occurrence and must preserve the intervening words. Hence a proper power is equivalent to repetition of the cyclic list of pairs. Conversely, within either part the nonconstant spatial steps in a fixed orientation are monotone, and a single tile in that part is a tree, so neither part carries a band. Hence a band word is cut by its auxiliary letters into strings supported alternately on $V_D$ and $V_B$. 

As for (1), note that by the arrow table, the letter next to $f_i^{\pm1}$ is $\upsilon_i^{\pm1}$ or $\lambda_i^{\pm1}$, and the letter next to $g_i^{\pm1}$ is $\rho_i^{\pm1}$ or $\delta_i^{\pm1}$. Read the cycle in $S^{\mathrm{op}}$. It crosses to $V_D$ by $f_i^{-1}$, follows $\upsilon_i$ and a sequence of east and south steps, and leaves by $\rho_j^{-1}g_j$. The next part is a reversed birth word, travelling west and north to the next $f^{-1}$. This also covers zero spatial steps. The two pieces are precisely those of \eqref{eq:words}. 
For (2), place $T$ on a $g$-letter. Restriction deletes the auxiliary letters and leaves one copy of each indicated occurrence word tensored with $k^n$, even if its vertices also occur in another piece.
\end{proof}

\begin{remark}
Thanks to Lemma \ref{lem:bandwords}, we conclude that  all indecomposable summands of $E(B,D;F,G)$ satisfying Theorem~\ref{thm:bandcriterion}(2) are of the form $M(w_O,T)$, and the curves of $B$ and $D$ are distributed among the sequences $O$ according to their multiplicities. That being the case, the remaining problem is to compute the sequences and the matrices from $(F,G)$.
\end{remark}

\subsection{Change of end-curve coordinates}\label{ssec: change of end-curve coordinates}
Let us begin by considering short exact sequences $0\longrightarrow \mathsf B(B)\longrightarrow E \longrightarrow \mathsf D(D)\longrightarrow0$
with the two end modules fixed. Two such sequences represent the same extension class when they are related by a commutative diagram that is the identity on both end modules. These classes are elements of $\Ext^1_R\!\bigl(\mathsf D(D),\mathsf B(B)\bigr)$, which \eqref{eq:Ext} identifies with families of corner maps \((F_p,G_q)\).

Isomorphism classes of their middle representations are the orbits of
$\Aut(B)\times\Aut(D)$
acting by
\begin{equation}\label{eq:action}
 F_p\longmapsto S_p(h)F_pT_p(a)^{-1},\qquad \text{and} \qquad
 G_q\longmapsto S'_q(h)G_qT'_q(a)^{-1}
 \qquad(h\in\Aut(B),\ a\in\Aut(D)).
\end{equation}
Note that the birth subrepresentation and death quotient are recovered by restriction to the two vertex parts; an isomorphism must preserve them. Conversely, \eqref{eq:action} is precisely the condition for such an isomorphism, by the naturality in Theorem~\ref{thm:Ext}.

We emphasize that one cannot replace the group $\Aut(B)\times\Aut(D)$ by independent general linear groups at all corners. The transformations at the two ends of a curve arise from the same automorphism of the ephemeral module. This restriction is essential for the monodromy, which we study more closely in the following section.

\section{Closed curves and monodromy}\label{sec:monodromy}

In this section, our main goal is to prove Theorems~\ref{thm:D} and~\ref{thm:E}. 
We start with the study of closed curves in the quiver $S$ of Figure \ref{fig:RS}. Then, we turn our attention to families of staircase curves, and in Subsections \ref{ssec:separate corners} and \ref{ssec:shared} we treat them with respect to their top-left and bottom-right corners.

\subsection{A closed-curve encoding which retains repetitions}
Following \cite[Construction~6.11]{BO}, we use the shortest paths between successive distinct grades. For a nonconstant discrete closed curve, we additionally specify the insertion of one full turn for each additional occurrence of a grade in a cyclic run, as recorded by the inverse construction in \cite[Construction~6.12]{BO}. We make this convention more explicit, particularly to fix both the count of the turns and the orientation of the matrices.

Observe that in the quiver $S$ (see Figure \ref{fig:RS}), the diagonal states are $U_i$ and $L_i$. We now introduce some terminology.

\begin{definition}
 In the quiver $S$,
 \begin{enumerate}
     \item the two \emph{half-turns} at grade $i$ are
\[
 H_U:U_i\to u_i\to\ell_i\to L_i,
 \qquad \text{and} \qquad H_L:L_i\to d_i\to r_i\to U_i,
\]
and a \textbf{\emph{full turn}} at $i$ is their concatenation, starting at either state.

    \item a \textbf{\emph{spatial move}} is a transition from the tile indexed by a grade $i$ to a neighbouring tile, changing the grade by $\pm \ex$ or $\pm \ey$. 
    In particular, spatial moves between diagonal states are
\begin{equation}\label{eq:spatial}
\begin{array}{ll}
 W:U_i\to u_i\to U_{i-\ex},& \quad
 N:U_i\to r_{i+\ey}\to U_{i+\ey},\\
 E:L_i\to d_i\to L_{i+\ex},& \quad
 S_0:L_i\to\ell_{i-\ey}\to L_{i-\ey},
\end{array}
\end{equation}
where the notation $S_0$ denotes the \emph{south move} (as distinct from the graph $S$).

    \item A \textbf{\emph{discrete closed curve}} is a nonempty cyclic sequence of grades whose successive differences have $\ell^1$-norm at most one, including the closing step.
 \end{enumerate}
\end{definition}

In the above definition, the \(\ell^1\)-norm measures the length of each step in the lattice \(\mathbb Z^2\), meaning that $\|(a,b)\|_1=|a|+|b|$. 
Thus, consecutive grades \(i_s,i_{s+1}\) must satisfy $\|i_{s+1}-i_s\|_1\le1$; therefore, they may be equal or horizontal/vertical neighbors, and all diagonal steps are excluded.

\medskip

\noindent
\textbf{Construction of closed curves}: 
For a nonconstant discrete closed curve, write its cyclic runs as
\[
 i_1^{\,t_1+1}i_2^{\,t_2+1}\cdots i_j^{\,t_j+1},
 \qquad \emph{with} \qquad i_s\ne i_{s+1}, \text{ and } t_s\ge0.
\]
Each outgoing spatial move determines its departure state: $U$ for west or north, $L$ for east or south. Starting at the state reached by the preceding spatial move, make $t_s$ full turns, then the unique half-turn if needed to reach the departure state, and then take the spatial move in \eqref{eq:spatial}. A constant curve $i^t$ gives $t$ full turns at $i$. 

As a consequence of the above algorithm, we obtain the following result, which relates to the earlier studies in \cite[Lemmas 6.8 and 6.13]{BO}.

\begin{proposition}\label{prop:encoding}
The above construction induces a bijection between cyclic discrete closed curves and oriented cycles in $S$, both modulo rotation. Moreover, this preserves powers and primitivity.
\end{proposition}
\begin{proof}
An oriented cycle in $S$ visits diagonal states. Between consecutive spatial moves, its transitions between diagonal states are half-turns in the same tile. If their number is $h$, the arrival state and the required departure state force the parity of $h$. Write $h=2t+\epsilon$, where $\epsilon\in\{0,1\}$ is that forced parity. This recovers the run of length $t+1$. If there is no change of grade, the cycle consists of full turns, whose number is the length of the constant run. These procedures are inverse and commute with cyclic repetition, so they also preserve primitivity.
\end{proof}

We note that, together with Lemma~\ref{lem:gentle} and the band classification, Proposition \ref{prop:encoding} gives an explicit run-length convention for the correspondence of \cite[Proposition~6.14]{BO}. A primitive cycle in $S$ and an indecomposable invertible matrix specify a band. A band word following $S^{\mathrm{op}}$ must first be inverted; its matrix must be inverted at the same time. The words $w_O$ in \eqref{eq:cycleword} follow each death curve from its top-left to its bottom-right corner, hence they follow $S^{\mathrm{op}}$. Consequently, the geometric label of $M(w_O,T)$ is $\big(\Gamma(w_O^{-1}),T^{-1}\big)$, where $\Gamma$ is the inverse encoding from oriented $S$-cycles to grade sequences.

\begin{remark}[Complexity of gentle algebras]
Regarding the complexity of the gentle algebras under consideration, note that for each single tile (see Figure \ref{fig:tile}), there is one band word up to rotation and inversion; this is exactly the affine quiver $\widetilde{A}_5$ with alternating arrows. Moreover, one can easily check that two horizontally adjacent tiles $p$ and $q$ give infinitely many distinct bands: use the primitive cyclic grade sequences $p^a q$, $a\ge1$, in Proposition~\ref{prop:encoding}. In more precise terms, a single tile gives a domestic gentle algebra, whereas already two adjacent tiles (with inter-tile arrows) give a gentle algebra which is of non-polynomial growth. 
Evidently, the $2^n$ words of length $n$ on $\{p,q\}$ include at most $\sum_{d\le n/2}2^d$ proper powers, and each rotation class has at most $n$ elements. Their cycles have length at most $6n$, by the construction above. Thus even after grouping by dimension, the number of distinct one-parameter band families cannot be polynomially bounded. 

To justify the last assertion, observe that, for a fixed dimension, the union of the isomorphism classes in each rank-one band family is constructible, being the image of the parameter and change-of-basis map. These sets are disjoint for inequivalent primitive words. The preimage of any one of them in a polynomial one-parameter family is constructible in the parameter line, hence finite or cofinite. Consequently, one such family can cover infinitely many isomorphism classes for at most one of the words. Together with the preceding exponential lower bound and the linear upper bound on the dimensions, this excludes polynomial growth.
\end{remark}

In the following, for given staircase curves, we consider two distinct cases: Subsection \ref{ssec:separate corners} treats curves with separated corners, whereas in Subsection \ref{ssec:shared} we allow distinct curves to share corners.

\subsection{Separated corners}\label{ssec:separate corners}
Throughout this subsection, each pair of distinct curves in a family of staircase curves is assumed to have distinct top-left corners and distinct bottom-right corners; and under this assumption, we explain the bijections in Theorem \ref{thm:D} via matching. 

\medskip

Let $\mathcal B$ denote a finite set of distinct birth curves and $\mathcal D$ denote a finite set of distinct death curves in $R$; see Figure \ref{fig:RS}. 
For $I\in\mathcal B$, if $\dim_k V_I=m$, then $k_I\otimes_k V_I\cong k_I^{\oplus m}$; hence, the birth curve $I$ occurs with multiplicity $m$. In the next theorem, nonzero and \emph{finite-dimensional multiplicity} means $1\leq\dim_k V_I<\infty$, and similarly for $W_J$; namely, the curve actually occurs with finitely many copies. 
Recall that, as in Definition \ref{Def:corner maps}, the corner maps $F_p:T_p(D)\longrightarrow S_p(B)$ and $G_q:T'_q(D)\longrightarrow S'_q(B)$ are induced by the auxiliary maps \(f_p\) and \(g_q\) and specify the gluing of the death-side and birth-side corner spaces at top-left corners $p$ and bottom-right corners $q$, respectively; see Subsection \ref{ssec:corners}. In particular, as in the proof of Theorem \ref{thm:Ext}, $F_p$ and $G_q$ are given by factoring $f_p$ and $g_q$, and (\ref{eq:Ext}) identifies the extension class with this family of corner maps. 
Now we show Theorem \ref{thm:D}.

\begin{theorem}\label{thm:matrix}
Let $B=\bigoplus_{I\in\mathcal B}k_I\otimes V_I$ and $D=\bigoplus_{J\in\mathcal D}k_J\otimes W_J$,
where the multiplicity spaces are nonzero and finite-dimensional. Assume that, within each set, distinct curves have distinct top-left corners and distinct bottom-right corners. Moreover, let all corner maps $F_p$ and $G_q$ be isomorphisms. 
Then, we have

\begin{enumerate}
    \item The corner matchings $a,b:\mathcal D\to\mathcal B$, which send a death curve to the birth curve with the same top-left, respectively bottom-right, corner, are bijections. Moreover, all spaces $W_{D_s}$ and $V_{b(D_s)}$ in a cycle $O=(D_1,\ldots,D_t)$ of $a^{-1}b$ have the same dimension. 
\end{enumerate}

\medskip

\noindent Put $B_s:=b(D_s)=a(D_{s+1})$, and write
$G_s:W_{D_s}\to V_{B_s}$ and $F_{s+1}:W_{D_{s+1}}\to V_{B_s}$. Moreover, define
\begin{equation}\label{eq:matrix}
 H_s:=F_{s+1}^{-1}G_s,
 \qquad \text{and} \qquad T_O:=H_t\circ\cdots\circ H_1\in\GL(W_{D_1}).
\end{equation}
Then, we have
\begin{enumerate}
    \item[(2)] $E(B,D;F,G)\cong\bigoplus_O M(w_O,T_O)$, with $w_O$ as in \eqref{eq:cycleword}. Moreover, the similarity class of $T_O$ is independent of the starting curve, the decompositions, and the adapted bases. The Jordan blocks of $T_O$ give the indecomposable band summands on $w_O$.
\end{enumerate}

\end{theorem}
\begin{proof}
For (1), first observe that at an occupied top-left corner, there is exactly one death type and one birth type. Then, the invertibility of $F$ identifies their multiplicity dimensions. The same is true at bottom-right corners using $G$. Hence, the bipartite multigraph on curve types has degree two, and dimensions agree around each component.

For (2), start with a basis of $W_{D_1}$ and transport it successively by $H_s$ for $s<t$. Give $V_{B_s}$ the basis obtained by applying $F_{s+1}$ to that of $W_{D_{s+1}}$, with indices read cyclically. All $F$-matrices and $G_1,\ldots,G_{t-1}$ are now identities. The closing map $G_t$ has matrix $T_O$ on the direct letter $g_{\br(D_t)}$. Distinct cycles involve disjoint curve summands, and each $w_O$ is primitive by Lemma~\ref{lem:bandwords}, since its death curves are distinct.

Note that the off-diagonal homomorphisms between distinct curve types vanish on corner spaces, because $S_p(k_I)$ is supported only at $p=\tl(I)$ and $S'_q(k_I)$ only at $q=\br(I)$. We have a similar observation for $T_p$ and $T'_q$; see (\ref{eq:corners}). 
Moreover, observe that because $\End(k_I)=k$, an endomorphism on $k_I\otimes V_I$ acts through the same matrix on the multiplicity space at both corners. Therefore, the full automorphism action \eqref{eq:action} exactly changes \eqref{eq:matrix} by conjugation. Changing the starting curve also conjugates by an invertible partial transport. Finally, note that a decomposition of $T_O$ into Jordan blocks decomposes the position spaces of its band, and the band classification gives the asserted indecomposables.
\end{proof}

Before we state a consequence of the above theorem, let us remark on the notion of monodromy considered in Theorem \ref{thm:D}, and then we verify the aforementioned statement.

\begin{remark}[Monodromy]\label{rem:monodromy}
We recall that \emph{monodromy} is the linear transformation obtained by transporting a vector once around a closed cycle of glued curves. The chosen curve decompositions identify the multiplicity spaces at the two ends of each curve. For a cycle $O=(D_1,\ldots,D_t)$ in Theorem~\ref{thm:matrix}, passage
from $D_s$ to $D_{s+1}$ is therefore described by
\[
W_{D_s}\xrightarrow{\,G_s\,}V_{B_s}
\xrightarrow{\,F_{s+1}^{-1}\,}W_{D_{s+1}},
\]
with indices read cyclically. Writing
$H_s=F_{s+1}^{-1}G_s$, the resulting return map is
\[
T_O=H_t\cdots H_1\in\GL(W_{D_1}),
\]
as in \eqref{eq:matrix}. This is particularly the monodromy of the cycle
with the chosen direction of traversal.

Note that changing the adapted bases or the starting curve changes the matrix only up to similarity. Reversing the traversal replaces the return map by its inverse. Hence, the relevant datum is the similarity class of the monodromy. In the simple-corner case, which specializes Theorem~\ref{thm:matrix} to the following corollary, the multiplicity spaces are one-dimensional; consequently, $T_O$ is multiplication by the scalar $\mu_O$ of \eqref{eq:scalar}. The condition $\mu_O=1$ means that transport around that cycle returns every vector unchanged. This transport uses the corner maps and curve identifications of the boundary representation.
\end{remark}

We now conclude an important implication of Theorem \ref{thm:matrix}, completing the proof of Theorem \ref{thm:D}.

\begin{corollary}[simple corners]\label{cor:simple}
Let $M$ be a finite persistence module such that no two birth-curve occurrences, including repeated copies, share a top-left corner or a bottom-right corner. Then, the same holds for its death curves, and
\begin{equation}\label{eq:scalar}
 \partial_RM\cong\bigoplus_O M(w_O,\mu_O),\qquad \text{with} \qquad
 \mu_O=\prod_{s=1}^t\frac{G_{\br(D_s)}}{F_{\tl(D_s)}}\in k^*,
\end{equation}
where $O$ runs over the cycles of $a^{-1}b$ and the corner maps are scalars in adapted curve bases. Moreover, if $M$ is a spread module, then $\mu_O=1$.
\end{corollary}

\begin{remark}\label{rem:simple}
As noted in Corollary \ref{cor:simple}, if $M$ is a spread module, then $\mu_O=1$. In fact, more generally, by additivity, the boundary of a spread-decomposable module is the direct sum of the rank-one bands $M(w_{D,B},1)$ of its summands, and this is shown to give a complete invariant for this subfamily of persistence modules; see \cite[Corollary G]{BO}. 
On the other hand, note that $\mu_O=1$ does not necessarily imply that $M$ is a spread; see Example \ref{ex:holonomy}.
\end{remark}

\begin{proof}[Proof of Corollary \ref{cor:simple} and Remark \ref{rem:simple}]
By Proposition~\ref{prop:actual}, the hypothesis passes to the death curves and all corner maps are isomorphisms, so Theorem~\ref{thm:matrix} applies with one-dimensional multiplicity spaces. 

Let \(I\) be a spread. Its nonempty columns are intervals with consecutive abscissae, and adjacent columns overlap by connectedness. Order-convexity then forces both their lower and their upper endpoints to be weakly decreasing from left to right. If the preceding column starts at height \(l\), the birth part of the current column consists precisely of its grades of height at most \(l\); the first column is taken in full. Dually, if the next column ends at height \(u\), the closed death part of the current column consists precisely of its grades of height at least \(u\); the last column is taken in full. These are exactly the grades with no southwest predecessor and no northeast successor in \(I\), respectively. Thus each part is a single staircase, and the two staircases have the same top-left and bottom-right corners. At each corner, the birth and death classes are represented by the same basis vector of \(k_I\). Hence, both corner maps are \(1\) in the corresponding curve bases, and \(\mu_O=1\). The two staircases determine the column by its lowest and highest grades. Thus, one recovers the spread from the pair; additivity and uniqueness of the band decomposition give the assertion for direct sums.
\end{proof}

Let us emphasize that for several curves, the word $w_O$ may repeat vertices, so the thinness and brick conclusion of Corollary~\ref{cor:pair} does not extend automatically; for more details, see Section~\ref{sec:bricks}.

\medskip

\begin{figure}[ht]
\centering
\begin{tikzpicture}[fig=1, x=1.1cm,y=1.1cm, every node/.style={font=\scriptsize}]
  \foreach \i in {0,...,6} \foreach \j in {0,...,6}
    \draw[gray!45,line width=0.3pt] (\i-0.5,\j-0.5) rectangle (\i+0.5,\j+0.5);
  \foreach \i/\j in {1/5,2/4,3/3,4/2,5/1} \draw[gray!55,line width=0.3pt,fill=gray!18] (\i-0.5,\j-0.5) rectangle (\i+0.5,\j+0.5);
  \foreach \i/\j in {2/5,3/5,4/5,5/5,3/4,4/4,5/4,4/3,5/3,5/2} \draw[gray!55,line width=0.3pt,fill=gray!42] (\i-0.5,\j-0.5) rectangle (\i+0.5,\j+0.5);
  \node at (0.72,4.68) {$L_1$}; \node at (2.22,4.22) {$L_2$}; \node at (3.25,2.68) {$L_3$}; \node at (4.25,2.2) {$L_4$}; \node at (4.66,0.68) {$L_5$};
  \node at (4.25,4.4) {$k^2$};
  \begin{scope}[shift={(-0.12,-0.12)}]
    \draw[line width=1.4pt] (1,5)--(3,5)--(3,3)--(5,3)--(5,1);
    \fill (1,5) circle (2pt); \fill (5,1) circle (2pt);
  \end{scope}
  \begin{scope}[shift={(-0.30,-0.30)}]
    \draw[line width=1.4pt] (2,5)--(2,4)--(4,4)--(4,2)--(5,2);
    \fill (2,5) circle (2pt); \fill (5,2) circle (2pt);
  \end{scope}
  \begin{scope}[shift={(0.30,0.30)}]
    \draw[line width=1.4pt,densely dashed] (1,5)--(5,5)--(5,1);
    \draw[line width=0.8pt,fill=white] (1,5) circle (2pt); \draw[line width=0.8pt,fill=white] (5,1) circle (2pt);
  \end{scope}
  \begin{scope}[shift={(0.12,0.12)}]
    \draw[line width=1.4pt,densely dashed] (2,5)--(5,5)--(5,2);
    \draw[line width=0.8pt,fill=white] (2,5) circle (2pt); \draw[line width=0.8pt,fill=white] (5,2) circle (2pt);
  \end{scope}
  \node at (1,5.75) {$(1,5)$}; \node at (2,5.75) {$(2,5)$};
  \node at (6,2) {$(5,2)$}; \node at (6,1) {$(5,1)$};
  \node at (3.15,4.45) {$B_1$};
  \node at (2.1,3.3) {$B_2$};
  \node at (3.6,5.75) {$D_1$};
  \node at (4.8,3.5) {$D_2$};
\end{tikzpicture}
\caption{The module of Example~\ref{ex:holonomy}: the light cells carry the lines $L_1,\ldots,L_5$ and the dark cells carry $k^2$. The birth curves $B_1,B_2$ are solid, with black endpoints, and the closed death curves $D_1,D_2$ are dashed, with white endpoints; curves through the same cell are drawn slightly apart. Both $B_i$ and $D_i$ run from $(i,5)$ to $(5,i)$.}
\label{fig:holonomy}
\end{figure}
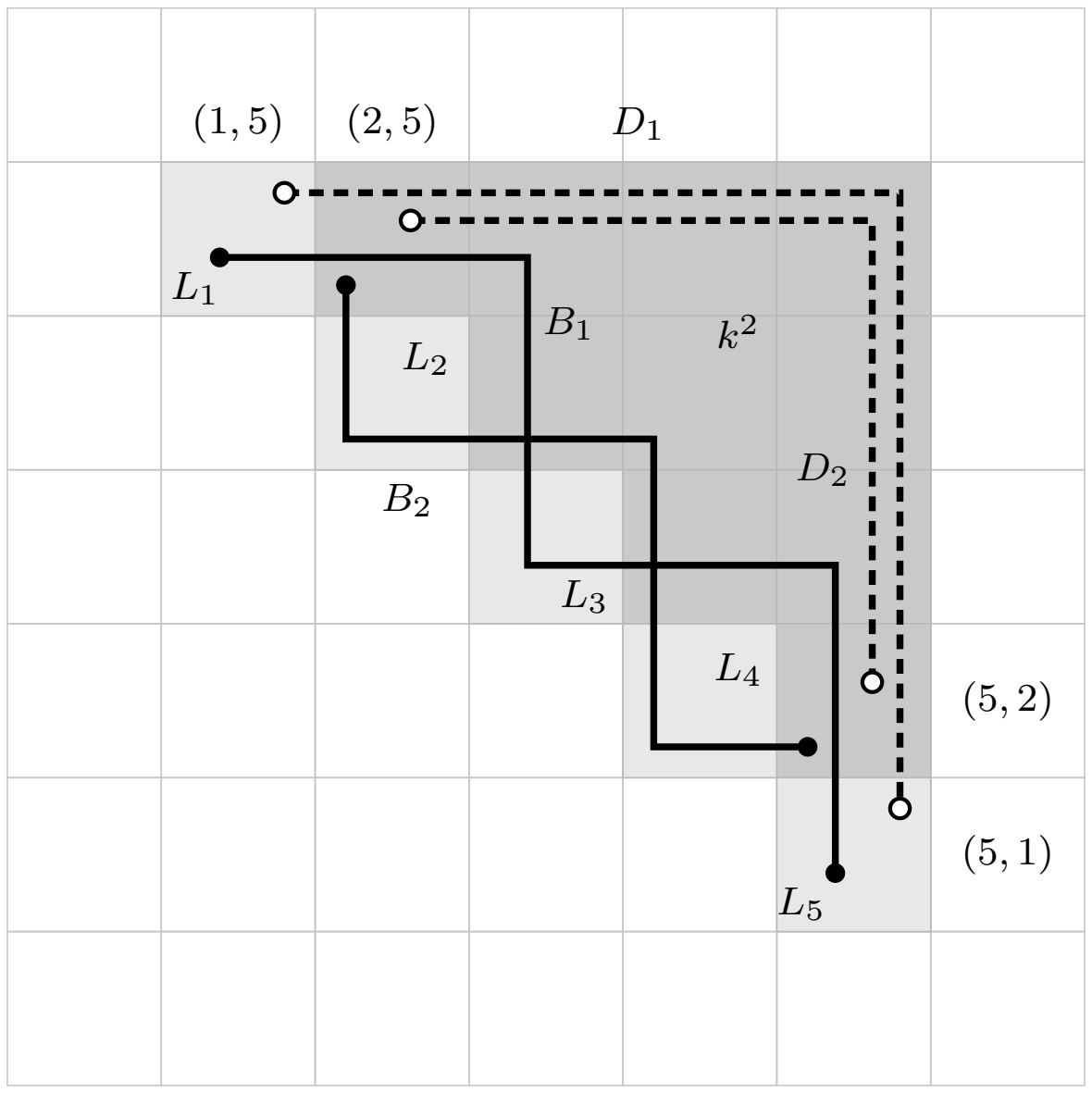

The following example is visualized in Figure~\ref{fig:holonomy} and it illustrates Corollary~\ref{cor:simple}, by recovering the band scalars of the module in \cite[Figure~7]{BO}. In particular, its staircase shapes and corner matchings are independent of $\alpha$, while its monodromy scalars vary. It therefore exhibits the additional information carried by
the scalar labels of the boundary. Furthermore, this example shows the converse of the final assertion of Corollary \ref{cor:simple} does not hold in general.

\begin{example}\label{ex:holonomy}
Let $\alpha\in k\setminus\{1\}$, and consider the lines $L_1=L_5=\langle(1,0)\rangle$, $L_2=\langle(0,1)\rangle$, $L_3=\langle(1,\alpha)\rangle$, $L_4=\langle(1,1)\rangle$ in $k^2$. Let $M_{(i,6-i)}=L_i$ for $1\le i\le5$, $M_{(i,j)}=k^2$ for $2\le i,j\le5$ with $i+j\ge7$, and $M=0$ elsewhere, with inclusions between nonzero spaces and zero maps otherwise. Up to rescaling the grid, this is the module of \cite[Figure 7]{BO}. It has birth curves $B_1,B_2$ and death curves $D_1,D_2$, where $B_i$ and $D_i$ run from $(i,5)$ to $(5,i)$, so its corners are simple. The curve basis of $D_1$ consists of copies of $(1,0)$. Along $B_1$, the vector $(1,0)$ at $(1,5)$ is transported to $(1,\alpha)$ modulo $L_2$ at the turn next to $L_3$, and then to $(1,\alpha)-\alpha(1,1)=(1-\alpha)(1,0)$ by changing representatives modulo $L_4$. Hence $F_{(1,5)}=1$ and $G_{(5,1)}=(1-\alpha)^{-1}$; on $B_2$ the representative $(0,1)$ modulo $L_3$ becomes $(1-\alpha)^{-1}(1,1)$. To compare with $D_2$ take $(0,1)$ along the top of $D_2$ and continue with that same vector down the right side, modulo the contribution of $D_1$. Thus, $F_{(2,5)}=1$ and $G_{(5,2)}=1-\alpha$. By Corollary~\ref{cor:simple},
\[
 \partial_RM\cong M\big(w_{D_1,B_1},(1-\alpha)^{-1}\big)\oplus M\big(w_{D_2,B_2},1-\alpha\big),
\]
giving the same unordered pair as \cite[Figure~7, Section~7.2]{BO}; recall the inversion for the geometric orientation in Proposition~\ref{prop:encoding} and the paragraph following it; see Figure~\ref{fig:holonomy}.

This example explicitly shows why the scalar data in Corollary~\ref{cor:simple} matter: as \(\alpha\) varies, the four staircase shapes and their corner matchings remain unchanged, while the band scalars vary. Thus the boundary contains linear-algebraic information that the drawn curves alone do not record. In particular, actual boundaries can have band summands with scalar different from \(1\).

This example supplies a counterexample to the converse of the last assertion of Corollary \ref{cor:simple}. More specifically, by taking \(\alpha=0\), we have that the boundary of $M$ is
\[
\partial_RM\cong
M(w_{D_1,B_1},1)\oplus M(w_{D_2,B_2},1),
\]
so $\mu_O=1$ for both cycles. 
However, \(M\) is not a spread module, because \(M_{(5,5)}=k^2\), contradicting the fact that a spread module is thin and must have dimension at most one at every grade. 
In fact, \(M\) is not even spread-decomposable. Note that the images in \(M_{(5,5)}\) of the spaces at \((1,5),(2,4)\) and \((4,2)\) are the three distinct lines \(L_1,L_2\) and \(L_4\), respectively. If \(M\) were spread-decomposable, precisely two spread summands would be nonzero at \((5,5)\). Since each of the three source spaces is one-dimensional and has nonzero image at \((5,5)\), each such image would have to be one of the two corresponding summand lines. This is a contradiction. Thus even when every band scalar is \(1\), the underlying persistence module need not be spread-decomposable.

\end{example}

\subsection{Shared corners}\label{ssec:shared}
To complete the analysis conducted in Subsection \ref{ssec:separate corners}, and particularly to prove Theorem \ref{thm:E}, we now allow distinct curves to share corners, and assume instead that all multiplicities are one; see Theorem \ref{thm:matrix} and the paragraph on multiplicities preceding it. 
First, we introduce new total orders on the curves with a given shared corner. For a helpful visualization of the orders considered below, we refer to Figure \ref{fig:corner-order-demo}.

\begin{definition}[total orders on staircases with shared points]\label{def:total orders}
Let $I$ and $I'$ be two staircase curves, with $I\ne I'$, and assume they share a corner. 
\begin{enumerate}
    \item If $\tl(I)=\tl(I')=p$, write $I>_pI'$ if, at the first step where they differ when read from $p$, the curve $I$ moves east and $I'$ moves south or ends, or $I$ ends and $I'$ moves south. 
    \item If $\br(I)=\br(I')=q$, write $I>_qI'$ if, at the first step where they differ when read backwards from $q$, the curve $I$ arrives from the north and $I'$ arrives from the west or begins, or $I$ begins and $I'$ arrives from the west. 
\end{enumerate}
\end{definition}
Before we present an explicit example below, let us remark that one can easily check that $>_p$ and $>_q$ are total orders on the curves with a given corner: these are the lexicographic orders east $>$ end $>$ south and, backwards, north $>$ beginning $>$ west. A corner always includes its type, even when $p=q$. For a curve $I$, let $\mathbf{s}_I,\mathbf{s}'_I$ be the endpoint basis vectors of $M(w_B(I))$, which span $S_{\tl(I)}(k_I)$ and $S'_{\br(I)}(k_I)$, and let $\mathbf{t}_I,\mathbf{t}'_I$ be those of $M(w_D(I))$, which span $T_{\tl(I)}(k_I)$ and $T'_{\br(I)}(k_I)$.

\begin{example}[Illustration of the corner orders]\label{example:corner-order}
Consider the curve shapes of Example~\ref{ex:glued} and
Figure~\ref{fig:glued}. Put $p=(0,2)$, $q=(2,0)$ and $q'=(1,0)$.
Explicitly,
\[
\begin{aligned}
D_1&:(0,2)\to(2,2)\to(2,0),&
D_2&:(0,2)\to(1,2)\to(1,0),\\
D_0=H&:(0,2)\to(0,0)\to(2,0),&
H'&:(0,2)\to(0,0)\to(1,0),
\end{aligned}
\]
where a segment includes every intervening lattice point and $D_0=H$ denotes equality of shapes. All four shapes start at $p$, and
\[
D_1>_pD_2>_pD_0=H>_pH'.
\]
Note that $D_1,D_2$ first differ at $(1,2)$ by east $>$ south; $D_2,D_0$ differ at $p$ by east $>$ south; and $H,H'$ first differ at $(1,0)$ by east $>$ end. Reading backwards from the common bottom-right corners gives
\[
D_1>_qD_0=H,\qquad D_2>_{q'}H',
\]
in both cases by north $>$ west at their first steps.
The repeated copy of $H$ in $B$ does not give a new curve shape in these orders.

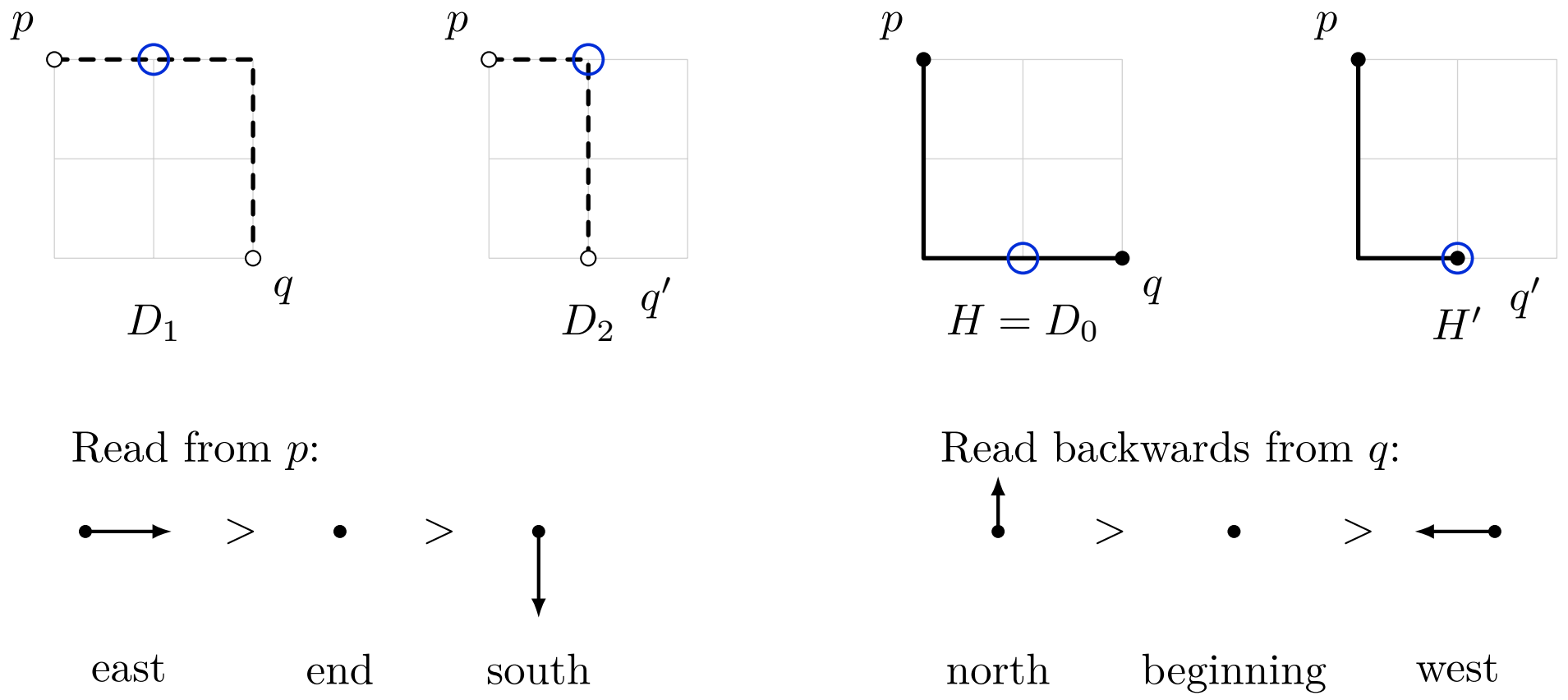
\begin{figure}[htbp]
\centering
\begin{tikzpicture}[fig=1, every node/.style={font=\small}, ordcurve/.style={black,line width=1pt,line cap=round,line join=round}, ordread/.style={black,-{Latex[length=1.6mm,width=1.2mm]},line width=.8pt}, ordmark/.style={draw=Rb,line width=.7pt,fill=none}]
  \begin{scope}[x=.8cm,y=.8cm]
    \draw[gray!35,step=1,line width=.25pt] (0,0) grid (2,2);
    \draw[ordcurve,dashed] (0,2)--(2,2)--(2,0);
    \filldraw[draw=black,fill=white] (0,2) circle (1.7pt);
    \filldraw[draw=black,fill=white] (2,0) circle (1.7pt);
    \draw[ordmark] (1,2) circle (3.4pt);
    \node[anchor=south east] at (-.04,2.03) {$p$};
    \node[anchor=north west] at (2.03,-.02) {$q$};
    \node at (1,-.65) {$D_1$};
  \end{scope}
  \begin{scope}[shift={(3.5cm,0cm)},x=.8cm,y=.8cm]
    \draw[gray!35,step=1,line width=.25pt] (0,0) grid (2,2);
    \draw[ordcurve,dashed] (0,2)--(1,2)--(1,0);
    \filldraw[draw=black,fill=white] (0,2) circle (1.7pt);
    \filldraw[draw=black,fill=white] (1,0) circle (1.7pt);
    \draw[ordmark] (1,2) circle (3.4pt);
    \node[anchor=south east] at (-.04,2.03) {$p$};
    \node[anchor=north west] at (1.35,-.02) {$q'$};
    \node at (1,-.65) {$D_2$};
  \end{scope}
  \begin{scope}[shift={(7cm,0cm)},x=.8cm,y=.8cm]
    \draw[gray!35,step=1,line width=.25pt] (0,0) grid (2,2);
    \draw[ordcurve] (0,2)--(0,0)--(2,0);
    \fill[black] (0,2) circle (1.7pt);
    \fill[black] (2,0) circle (1.7pt);
    \draw[ordmark] (1,0) circle (3.4pt);
    \node[anchor=south east] at (-.04,2.03) {$p$};
    \node[anchor=north west] at (2.03,-.02) {$q$};
    \node at (1,-.65) {$H=D_0$};
  \end{scope}
  \begin{scope}[shift={(10.5cm,0cm)},x=.8cm,y=.8cm]
    \draw[gray!35,step=1,line width=.25pt] (0,0) grid (2,2);
    \draw[ordcurve] (0,2)--(0,0)--(1,0);
    \fill[black] (0,2) circle (1.7pt);
    \fill[black] (1,0) circle (1.7pt);
    \draw[ordmark] (1,0) circle (3.4pt);
    \node[anchor=south east] at (-.04,2.03) {$p$};
    \node[anchor=north west] at (1.35,-.02) {$q'$};
    \node at (1,-.65) {$H'$};
  \end{scope}
  \begin{scope}[shift={(0cm,-2.2cm)}]
    \node[anchor=west] at (0,.65) {Read from $p$:};
    \draw[ordread] (.25,0)--(.95,0);
    \fill[black] (.25,0) circle (1.5pt);
    \node at (1.5,0) {$>$};
    \fill[black] (2.3,0) circle (1.5pt);
    \node at (3.1,0) {$>$};
    \draw[ordread] (3.9,0)--(3.9,-.7);
    \fill[black] (3.9,0) circle (1.5pt);
    \node[anchor=north] at (.6,-.85) {east};
    \node[anchor=north] at (2.3,-.85) {end};
    \node[anchor=north] at (3.9,-.85) {south};
  \end{scope}
  \begin{scope}[shift={(7cm,-2.2cm)}]
    \node[anchor=west] at (0,.65) {Read backwards from $q$:};
    \draw[ordread] (.6,0)--(.6,.45);
    \fill[black] (.6,0) circle (1.5pt);
    \node at (1.5,0) {$>$};
    \fill[black] (2.5,0) circle (1.5pt);
    \node at (3.5,0) {$>$};
    \draw[ordread] (4.6,0)--(3.95,0);
    \fill[black] (4.6,0) circle (1.5pt);
    \node[anchor=north] at (.6,-.85) {north};
    \node[anchor=north] at (2.5,-.85) {beginning};
    \node[anchor=north] at (4.3,-.85) {west};
  \end{scope}
\end{tikzpicture}
\caption{The corner orders in Definition \ref{def:total orders}, for the curves of Example~\ref{ex:glued}.
\newline
\textbf{Top:} four distinct shapes, in decreasing $>_p$ order; blue rings mark the first differences for $D_1,D_2$ and for $H,H'$. The graph labeled $H=D_0$ represents the common shape.
\newline
\textbf{Bottom:} local comparison rules at the first difference. Arrows indicate reading directions; a lone dot indicates that the curve stops there in that direction. In the backwards reading, this is the beginning of the original curve.}
\label{fig:corner-order-demo}
\end{figure}
\end{example}

The following lemma considers the behavior of the intrinsic corner spaces from Subsection \ref{ssec:corners} with respect to the above total orders on the staircases with shared points.

\begin{lemma}\label{lem:order}
Let $I\ne I'$ be staircases.
\begin{enumerate}
\item A morphism $\phi:k_I\to k_{I'}$ with $S_p(\phi)\ne0$ exists if and only if $\tl(I)=\tl(I')=p$ and $I>_pI'$. In this case there is a unique graph map $\phi^p_{I,I'}$ with this property; its birth lift sends $\mathbf{s}_I$ to $\mathbf{s}_{I'}$, and $S'_q(\phi^p_{I,I'})=0$ for all $q$.

\item The same holds for $S'_q$ and $>_q$, and, analogously, for $T_p$ and $T'_q$ with the same orders.

\item Let $B=\bigoplus_{I\in\mathcal B}k_I$ with pairwise distinct curves. Then, the image of the group $\Aut(B)$ in $\prod_p\GL(S_p(B))\times\prod_q\GL(S'_q(B))$ consists of the families of matrices which are lower triangular in the bases $(\mathbf{s}_I)$, $(\mathbf{s}'_I)$ ordered decreasingly, and whose diagonal entries at the two corners of each curve agree. The same holds for death modules.
\end{enumerate}
\end{lemma}
\begin{proof}
A graph map is nonzero on $S_p$ exactly when its quotient and submodule occurrences both start at $\ell_p$, the first vertex of both words; it is then the maximal common initial substring. By \eqref{eq:words}, if this substring ends at $L_c$, a curve which moves east or ends continues with the direct letter $\delta_c$, and a curve which moves south with the inverse letter $(\lambda'_{c-\ey})^{-1}$; if it ends at $d_c$, one curve ends and the other continues with the direct letter $\delta'_c$. The substring is a coordinate quotient of $w_B(I)$ and a coordinate submodule of $w_B(I')$ exactly when $I>_pI'$. No such graph map acts nontrivially at the other corner: that would require this initial occurrence to contain both final endpoints, forcing equality of the words. Restriction to the $L$-vertices gives the normalized graph map on the common initial segment of the staircases. Conversely, any graph map of the staircases nonzero at $p$ must contain this entire segment: it cannot stop before a common step, since the same boundary arrow cannot point both out and in. This proves (1) by full faithfulness of the lift (Subsection~\ref{ssec:lifts}) and the graph-map basis \cite{CB}. 

We conclude (2) through an argument similar to (1), with $\upsilon'_c$ direct, $\rho_c^{-1}$ inverse and $g$, $f$ pointing out of the death words. More precisely, for (2), read the death words from $u_p$. At $U_c$, east continues by $\upsilon'_c$ and both south and end use $\rho_c^{-1}$. In the latter comparison, only south continues at $r_c$, by $(\rho'_{c-\ey})^{-1}$. Thus a quotient in the source and a submodule in the target again require east $>$ end $>$ south. The common prefix contributes no terminal component, by the same endpoint argument. Finally the coordinate interchange $(i_1,i_2)\mapsto(i_2,i_1)$ exchanges $x,y$ and reverses the reading of each staircase. It carries the two top-left tests to the bottom-right tests, and east $>$ end $>$ south to north $>$ beginning $>$ west. This proves both primed assertions.

The proof of (3) follows from (1) and (2). More specifically, we have $\End(k_I)=k$ and the off-diagonal maps lie in $\rad\End(B)$: a nonzero composite returning to a summand would be a scalar isomorphism and would split that summand off a distinct indecomposable. Thus products of at least $|\mathcal B|$ off-diagonal blocks vanish. Hence, $h=\sum_Ic_I\,\mathrm{id}_{k_I}+\sum n^p_{I',I}\phi^p_{I,I'}+\sum n^q_{I',I}\phi^q_{I,I'}$ is an automorphism for all $c_I\in k^*$ and all scalars $n$; therefore, by $(1)$ and $(2)$, $h$ induces the prescribed matrices. Conversely, every automorphism induces matrices of this form.
\end{proof}

Before showing Theorem \ref{thm:E}, in the following remark we emphasize the significance of the previous lemma and the choice of flags in our main result of this subsection.

\begin{remark}[Flags and corner matchings]\label{rem:corner-flags}
Let $\mathcal B$ be a finite set of distinct birth curves and $\mathcal D$ be a finite set of distinct death curves, and put $B=\bigoplus_{I\in\mathcal B}k_I$ and $D=\bigoplus_{J\in\mathcal D}k_J$. 
At a common top-left corner $p$, suppose that the corner map $F_p$ is an isomorphism, and list the death and birth curves increasingly, as:
\[
J_1<_p\cdots<_pJ_n,\qquad \text{and} \qquad I_1<_p\cdots<_pI_n.
\]
Their corner bases define complete flags given by
\[ \mathcal F^D_r:=\langle \mathbf{t}_{J_1},\ldots,\mathbf{t}_{J_r}\rangle,
\qquad \text{and} \qquad
\mathcal F^B_r:=\langle \mathbf{s}_{I_1},\ldots,\mathbf{s}_{I_r}\rangle,
\quad \text{for}\quad 0\le r\le n,
\]
where each \emph{flag} is a nested chain of subspaces, one of each dimension. 
Via the corner map $F_p$, the flags $F_p(\mathcal F^D_\bullet)$ and $\mathcal F^B_\bullet$ lie in the same space $S_p(B)$.

Meanwhile, observe that at a shared corner, $F_p$ may mix several curve vectors, so the matrix of $F_p$ does not directly give a pairing of individual curves. Lemma \ref{lem:order} shows that allowed changes of curve coordinates preserve these flags; that is, automorphisms of the end-modules preserve the respective flags. 
Therefore, their relative position, characterized by the ranks in Theorem~\ref{thm:bruhat}, gives the matching $\pi_p$ which is coordinate-independent. 
Analogously, the bottom-right orders at a common vertex $q$ give flags and a coordinate-independent matching
$\pi'_q$ through the corner map $G_q$.

These flags are decisive in the triangular coordinate changes and the Bruhat reduction in the proof of Theorem~\ref{thm:bruhat}. Their relative positions assemble into the matchings $a$ and $b$, and the cycles of $a^{-1}b$ determine the band words. The remaining nonzero scalar data determine the
monodromy scalars.
\end{remark}

We now state the main result of this subsection. As before, $\mathcal B$ and $\mathcal D$, respectively, denote a finite set of distinct birth curves and a finite set of distinct death curves. 

\begin{theorem}[shared corners]\label{thm:bruhat}
Let $B=\bigoplus_{I\in\mathcal B}k_I$ and $D=\bigoplus_{J\in\mathcal D}k_J$, where the curves in each indexing set are pairwise distinct, and let all $F_p$ and $G_q$ be isomorphisms. Let $\mathcal D_p$ and $\mathcal B_p$ be the curves with top-left corner $p$, and $\mathcal D'_q$ and similarly $\mathcal B'_q$ those with bottom-right corner $q$.
\begin{enumerate}
\item For each $p$ there is a unique bijection $\pi_p:\mathcal D_p\to\mathcal B_p$ such that, for all $J\in\mathcal D_p$ and $I\in\mathcal B_p$,
\[ \operatorname{rank}\Big(\langle \mathbf{t}_{J'}\mid J'\le_pJ\rangle\xrightarrow{\ F_p\ }S_p(B)\big/\langle \mathbf{s}_{I'}\mid I'<_pI\rangle\Big)=\#\{J'\le_pJ\mid\pi_p(J')\ge_pI\}.
\]
Similarly, each $G_q$ determines a bijection $\pi'_q:\mathcal D'_q\to\mathcal B'_q$. The subspaces in this formula are preserved by $\Aut(D)$ and $\Aut(B)$, so $\pi_p,\pi'_q$ depend only on the class of $(F,G)$ under \eqref{eq:action}.
\item In the orbit of $(F,G)$ under the action \eqref{eq:action}, there is a point with
\[F_{\tl(J)}(\mathbf{t}_J)=\varphi_J\,\mathbf{s}_{a(J)},\qquad \text{and} \qquad G_{\br(J)}(\mathbf{t}'_J)=\gamma_J\,\mathbf{s}'_{b(J)}\qquad(J\in\mathcal D),
\]
where $a,b:\mathcal D\to\mathcal B$ are the bijections assembled from all $\pi_p$ and all $\pi'_q$, and $\varphi_J,\gamma_J\in k^*$.
\item Let $O=(D_1,\ldots,D_t)$ run over the cycles of $a^{-1}b$, and put $B_s=b(D_s)=a(D_{s+1})$. Then
\[
 E(B,D;F,G)\cong\bigoplus_OM(w_O,\mu_O),\qquad \text{where} \qquad \mu_O=\prod_{s=1}^t\frac{\gamma_{D_s}}{\varphi_{D_s}},
\]
and $\mu_O$ does not depend on the choices in $(2)$. Moreover, all band summands have rank one.
\end{enumerate}
\end{theorem}

\begin{proof}
\textit{(1) The matching.} Fix $p$ and use the increasing lists $J_1,\ldots,J_n$ and $I_1,\ldots,I_n$ of Remark~\ref{rem:corner-flags}. In this order the triangular matrices of Lemma~\ref{lem:order}(3) are \emph{upper} triangular. Let $r_{ij}$ be the rank in (1) at $(J_i,I_j)$, with $r_{0j}=r_{i,n+1}=0$, which is the rank of the submatrix in the first $i$ columns and rows $j,\ldots,n$. Right multiplication by an invertible upper triangular matrix preserves the initial column spaces; left multiplication induces an isomorphism on each quotient by the first $j-1$ basis vectors. Thus every $r_{ij}$ is invariant under \eqref{eq:action}. 

For existence, in the first column take the lowest nonzero entry as pivot. Clear its above entries by row additions, then the other entries in its row by adding multiples of the first column to columns on the right. The remaining square submatrix is invertible by expansion along the cleared column. Repeat in the inherited row and column orders, omitting each pivot row and column. These upper unitriangular operations leave earlier pivots fixed and give a monomial matrix. This is the elimination underlying the Bruhat decomposition; compare \cite[Section~28.3]{Hu}. If the pivot in column $i$ lies in row $\sigma(i)$, then $r_{ij}=\#\{h\le i:\sigma(h)\ge j\}$. Conversely, $r_{ij}-r_{i-1,j}$ is $1$ exactly for $j\le\sigma(i)$, so the ranks recover every $\sigma(i)$. This proves existence, uniqueness and invariance of $\pi_p(J_i)=I_{\sigma(i)}$. For the primed flags and $G_q$, we also get $\pi'_q$. Empty corners give the empty bijection.

\textit{(2) Simultaneous reduction.} At every corner retain the two unitriangular multipliers just constructed. All their diagonal entries are $1$, so the diagonal compatibility at the two ends of each curve in Lemma~\ref{lem:order}(3) holds automatically. That lemma realizes all left multipliers by a \emph{single} $h\in\Aut(B)$ and all inverses of the right multipliers by a \emph{single} automorphism of $D$. Thus \eqref{eq:action} realizes the reductions simultaneously. Each curve has exactly one corner of each type, so the local bijections assemble into $a,b$. The surviving pivots are the nonzero scalars $\varphi_J,\gamma_J$ of (2).

\textit{(3) The summands and their scalars.} In this representative the internal maps respect the chosen curve summands, and each end is joined to exactly one other end. So, the component of $D_1$ follows $D_s,B_s,D_{s+1}$, with $B_s=b(D_s)=a(D_{s+1})$, and closes on the orbit of $a^{-1}b$. At repeated vertices, the occurrence spaces remain distinct. Hence, these components form a direct sum. Each word $w_O$ is primitive by Lemma~\ref{lem:bandwords}, as the death curves in the orbit are distinct. Transport from $D_s$ to $D_{s+1}$ multiplies by $\gamma_{D_s}/\varphi_{D_{s+1}}$. Rescaling successive occurrence bases leaves the product on the closing direct letter $g_{\br(D_t)}$. Reindexing the denominators gives $\mu_O$ in (3), and each occurrence space is one-dimensional. 
Finally, compare two such representatives. By (1) their pivot positions coincide. Let $u_I$ and $v_J$ denote their respective diagonal entries of the birth and death automorphisms relating them. They are the same at both ends of each curve by Lemma~\ref{lem:order}(3). In $F^{\rm new}T(h_D)=S(h_B)F^{\rm old}$ at a top-left corner, the pivot position in column $J$ gives $\varphi_J^{\rm new}v_J=u_{a(J)}\varphi_J^{\rm old}$, because $F$-matrices are monomial. Also, $\gamma_J^{\rm new}v_J=u_{b(J)}\gamma_J^{\rm old}$. In the product over $O$, the $v_J$ cancel, and multisets $a(O)$ and $b(O)$ coincide. So, the scalar is independent of choices.
\end{proof}

\begin{remark}\label{rem:generic}
With the same setting and notation as in Theorem \ref{thm:bruhat}, we record the following.
\begin{enumerate}
\item If the corners are simple, Theorem~\ref{thm:bruhat} reduces to the multiplicity-one case of Theorem~\ref{thm:matrix}. For an actual boundary with pairwise distinct birth curves and pairwise distinct death curves, it computes $\partial_RM$ by an elimination at each corner.
\item The bijection $\pi_p$ is the relative position of two flags on $T_p(D)\cong S_p(B)$. 
For generic $F_p$ it is order-reversing: the southwest square minors in increasing order are simultaneously nonzero on an open set containing the reversal matrix. Every other matching lies in the proper closed complement; each individual rank stratum is locally closed. For instance, if $J_1>_pJ_2$ and $I_1>_pI_2$ are the only curves at $p$, then $\pi_p(J_2)=I_2$ if and only if $F_p(\mathbf{t}_{J_2})\in\langle \mathbf{s}_{I_2}\rangle$.
\item The number of band summands is the number of cycles of $a^{-1}b$. If two gluing data as in Theorem~\ref{thm:bruhat} have the same matching $a$ or $b$, and the other matchings differ by a transposition of two death curves, then their numbers of band summands differ by exactly one: either two summands merge, or one summand splits.
\end{enumerate}
\end{remark}

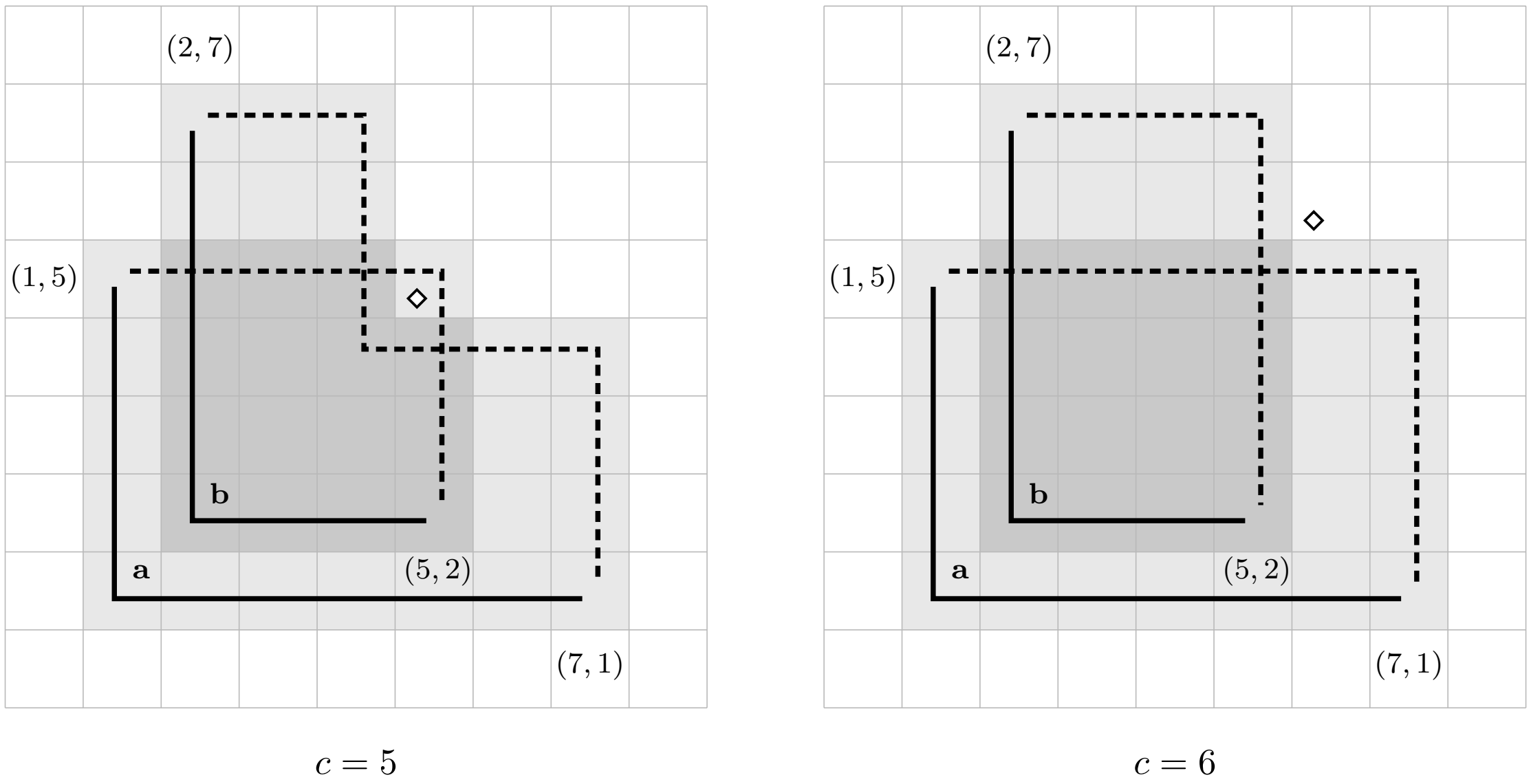
\begin{figure}[ht]
\centering
\begin{tikzpicture}[fig=1, x=0.75cm,y=0.75cm, every node/.style={font=\scriptsize}]
\foreach \xs/\cc in {0/5,10.5/6} {
\begin{scope}[shift={(\xs,0)}]
  \fill[gray!18] (0.5,0.5) rectangle (7.5,5.5);
  \fill[gray!18] (1.5,1.5) rectangle (5.5,7.5);
  \fill[gray!42] (1.5,1.5) rectangle (5.5,5.5);
  \ifnum\cc=5
    \fill[white] (5.5,4.5) rectangle (7.5,5.5);
    \fill[white] (4.5,5.5) rectangle (5.5,7.5);
    \fill[gray!18] (4.5,4.5) rectangle (5.5,5.5);
  \fi
  \foreach \k in {0,...,8} {
    \draw[gray!55,line width=0.3pt] (\k-0.5,-0.5) -- (\k-0.5,7.5+1);
    \draw[gray!55,line width=0.3pt] (-0.5,\k-0.5) -- (7.5+1,\k-0.5);
  }
  \draw[gray!55,line width=0.3pt] (8.5,-0.5) -- (8.5,8.5) (-0.5,8.5) -- (8.5,8.5);
  \draw[line width=1.4pt] (0.9,4.9)--(0.9,0.9)--(6.9,0.9);
  \draw[line width=1.4pt] (1.9,6.9)--(1.9,1.9)--(4.9,1.9);
  \ifnum\cc=5
    \draw[line width=1.4pt,densely dashed] (1.1,5.1)--(5.1,5.1)--(5.1,2.1);
    \draw[line width=1.4pt,densely dashed] (2.1,7.1)--(4.1,7.1)--(4.1,4.1)--(7.1,4.1)--(7.1,1.1);
  \else
    \draw[line width=1.4pt,densely dashed] (1.1,5.1)--(7.1,5.1)--(7.1,1.1);
    \draw[line width=1.4pt,densely dashed] (2.1,7.1)--(5.1,7.1)--(5.1,2.1);
  \fi
  \node at (1.25,1.25) {$\mathbf{a}$};
  \node at (2.25,2.25) {$\mathbf{b}$};
  \node[draw,rectangle,rotate=45,line width=0.7pt,inner sep=1.7pt,fill=white] at (\cc-0.22,\cc-0.25) {};
  \node at (0,5) {$(1,5)$}; \node at (2,7.95) {$(2,7)$};
  \node at (7,0.05) {$(7,1)$}; \node at (5.05,1.25) {$(5,2)$};
  \node[font=\small] at (4,-1.2) {$c=\cc$};
\end{scope}}
\end{tikzpicture}
\caption{The modules $M_5$ and $M_6$ of Example~\ref{ex:instability}: the light cells have dimension one and the dark cells dimension two; the diamond marks the grade $(c,c)$ of the relation between $\mathbf{a}$ and $\mathbf{b}$. The birth curves (solid) are the same, while the closed death curves (dashed) exchange their bottom-right corners.}
\label{fig:instability}
\end{figure}

\begin{example}\label{ex:instability}
As in Figure \ref{fig:instability}, let $M_c$ have generators $\mathbf{a}$ and $\mathbf{b}$ at the grades $(1,1)$ and $(2,2)$, and the relations $y^5\mathbf{a}=x^7\mathbf{a}=0$, $y^6\mathbf{b}=x^4\mathbf{b}=0$, $x^{c-1}y^{c-1}\mathbf{a}=x^{c-2}y^{c-2}\mathbf{b}$, where $c\ge3$; compare \cite[Figure~8]{BO}, with the indicated choice of grades. For each $c$, the birth curves run from $(1,5)$ to $(7,1)$, and $(2,7)$ to $(5,2)$; all corners are simple. If $c\ge6$, the last relation is trivial, $M_c$ is a sum of two spread modules, and $\partial_RM_c$ has two summands with $\mu=1$. If $3\le c\le5$, the death curves run from $(1,5)$ to $(5,2)$, and $(2,7)$ to $(7,1)$. Indexing death curves by their top-left corners, the top-left matching is unchanged and the bottom-right matching changes by a transposition, and $\partial_RM_c$ is a single band $M(w_O,\mu_O)$. Three of its corner maps are $1$ in the curve bases; the fourth is $-1$, as follows: Denote the translates of the generators by $\mathbf{a},\mathbf{b}$ at each grade. On the first death curve take $\mathbf{a}$ along row $5$ to $(5,5)$ and $\mathbf{b}$ down column $5$; these agree at the turn. The second goes through $(c-1,7),(c-1,c-1),(7,c-1)$. On the inner column and row take $\mathbf{b}-\mathbf{a}$, with the vanished summand read as zero. This difference is killed by $xy$ by the relation at $(c,c)$; it continues as $\mathbf{b}$ on the top and $-\mathbf{a}$ on the right. At shared grades these vectors are independent, and \eqref{eq:BD} gives no further kernel vectors. The relation lies in $xyM$ before quotienting, so the birth curves retain their generator bases. Hence $\mu_O=-1$. Here the corners do not move: the reconnection changes the death curves themselves and is not detected by the corner dimensions alone. Thus this is not a change of flags on fixed end-modules as in Remark~\ref{rem:generic}; see Figure~\ref{fig:instability}.
\end{example}

\section{Morphisms between bands and brick bands}\label{sec:bricks}
In this section, we prove Theorem~\ref{thm:G}, for which we introduce some notation and new tools.

Before we state the first result, let us introduce some notation. Let $O$ and $O'$ be primitive cyclic lists as in Lemma~\ref{lem:bandwords}, allowing repeated curves in either list and common curves between the lists, and put $X=M(w_O,T)$ and $X'=M(w_{O'},T')$, where $T\in\GL_r(k)$ and $T'\in\GL_s(k)$. We write $O\sim O'$ if the two lists of pairs agree up to cyclic rotation.

Throughout, a corner includes its type, so that the top-left and bottom-right corners of a one-point curve are distinct. For distinct curves $I,I'$ of the same kind, recall that
\[
 h(I,I'):=\dim_k\Hom(k_I,k_{I'})-\#\{c\mid c\text{ is a common corner of }I,I'\text{ and }I>_cI'\}.
\]
By Lemma~\ref{lem:order}, $h(I,I')$ is the dimension of the space of morphisms inducing zero on all corner spaces. Put
\[
 h_0(O,O'):=\sum_{I\ne I'}h(I,I')+\sum_{J\ne J'}h(J,J'),
\]
where the first sum runs over birth-curve occurrences $I\in O$, $I'\in O'$, and the second over death-curve occurrences $J\in O$, $J'\in O'$. Each ordered pair of occurrences is counted separately, whereas equality and the orders of Definition~\ref{def:total orders} refer to the underlying curves.

\medskip

We now define a graph that is helpful in the following. For a construction of this graph and an illustration of some of its properties, see Example~\ref{ex:corner-graph}.

\begin{definition}\label{def:corner map}
With the same notation and convention as above, the \textbf{\emph{corner graph}} $\mathcal G(O,O')$ of $O$ and $O'$ is defined as follows.
\begin{enumerate}
    \item At each common corner $c$, take a vertex $(c,I,I')$ for each ordered pair of birth-curve occurrences incident with $c$, $I$ from $O$ and $I'$ from $O'$. Similarly, take a vertex $(c,J,J')$ for each such pair of death-curve occurrences.
    \item Join $(c,J,J')$ to $(c,I,I')$ if $I$ and $I'$ are glued to $J$ and $J'$ at $c$ in $w_O$ and $w_{O'}$, respectively.
    \item If the two occurrences in a pair have the same underlying curve, join the vertices corresponding to this pair at its two ends.
\end{enumerate}
Occurrences at different positions give distinct vertices, even when the underlying curves coincide. We call the edges of the corner graph in (2) and (3) \emph{gluing edges} and \emph{equality edges}, respectively.     
\end{definition}

Now, we are ready to state the first result of this section.

\begin{proposition}[Morphisms between arbitrary bands]\label{prop:hom}\label{prop:hom-general}
Let $O,O',X$ and $X'$ be as above.
\begin{enumerate}
    \item Every connected component of $\mathcal G(O,O')$ is a path or a cycle. There is exactly one cycle if $O\sim O'$, and none otherwise.
    \item Let $p(O,O')$ count the path components for which $I>_cI'$ at \emph{each} endpoint $(c,I,I')$, whether the pair is of birth or death curves. Then
    \[
    \begin{aligned}
    \dim_k\Hom_R(X,X')={}&rs\bigl(h_0(O,O')+p(O,O')\bigr)\\
    &+\mathbf1_{O\sim O'}\dim_k\{Z\in\operatorname{Mat}_{s\times r}(k)\mid ZT=T'Z\}.
    \end{aligned}
    \]
    \item The band $M(w_O,T)$ is a brick if and only if $r=1$ and $h_0(O,O)=p(O,O)=0$.
\end{enumerate}
\end{proposition}

\begin{proof}
For (1), note that the gluing at each corner is a bijection between death and birth occurrences in each list. Thus every vertex lies on exactly one gluing edge and on at most one equality edge. Since the graph is finite, its components are paths or cycles. The endpoints of the paths are precisely the vertices with distinct underlying curves.

Write $O=(D_1,B_1,\ldots,D_t,B_t)$ and $O'=(D'_1,B'_1,\ldots,D'_{t'},B'_{t'})$, with indices taken cyclically. On a cycle the two kinds of edges alternate, and the underlying curves agree at every vertex. In particular, the cycle contains a top-left death pair $(D_i,D'_j)$. Follow its equality edge to the bottom-right end. By \eqref{eq:cycleword}, the next three edges lead successively to the bottom-right and top-left ends of $(B_i,B'_j)$ and then to the top-left end of $(D_{i+1},D'_{j+1})$. Thus
\[
 (D_{i+a},B_{i+a})=(D'_{j+a},B'_{j+a})\qquad\text{for all }a\in\Z.
\]
By primitivity, $t$ and $t'$ are both the least positive period of this common sequence. Hence $t=t'$ and $O\sim O'$. Conversely, a rotation identifying the lists gives one cycle of length $4t$, since the four steps above visit the two ends of each corresponding death and birth pair in turn. A second cycle would require a different rotation, contradicting the primitivity of $O$.

For (2), place $T$ and $T'$ on a $g$-letter of each word, choosing corresponding letters if $O\sim O'$. By Lemma~\ref{lem:bandwords}(2) and the full faithfulness of the lifts in Subsection~\ref{ssec:lifts}, a morphism $X\to X'$ amounts to a pair of morphisms between the respective birth and death modules whose lifts commute with the auxiliary arrows. By the proof of Theorem~\ref{thm:Ext}(3), the latter condition involves only the induced maps on the corner spaces.

Write the two morphisms in blocks indexed by ordered pairs of occurrences. For a pair $(I,I')$ of either kind, the corresponding block belongs to
\[
 \Hom(k_I,k_{I'})\otimes_k\operatorname{Mat}_{s\times r}(k).
\]
At each common corner $c$ denote its induced matrix by $Z_{(c,I,I')}$. If $I\ne I'$, Lemma~\ref{lem:order}(1),(2) shows that this matrix is zero unless $I>_cI'$, and that the matrices at the allowed corners may be prescribed independently. Indeed, the normalized graph map at either allowed corner induces zero at the other end. Thus the kernel of evaluation at all common corners has dimension $rs\,h(I,I')$. If $I=I'$, then $\End(k_I)=k$, so the two matrices agree and determine the block uniquely. This is precisely the condition imposed by an equality edge.

It follows that the morphisms inducing zero at all corners form a space of dimension $rs\,h_0(O,O')$. To compute the remaining contribution, consider a gluing edge from $v_D=(c,J,J')$ to $v_B=(c,I,I')$. Let $A\in\GL_r(k)$ and $A'\in\GL_s(k)$ be the matrices of the two gluings. Commutativity with the auxiliary arrow at $c$ amounts to
\[
 Z_{v_B}A=A'Z_{v_D}.
\]
Indeed, in the occurrence bases each gluing has exactly one invertible block in each block row and column, all other blocks being zero. Hence either matrix determines the other. Conversely, every assignment satisfying these equations, the equalities and the endpoint conditions lifts to a morphism by the preceding block calculation. We may therefore count the parameters on each component separately.

On a path, a matrix at one endpoint determines all the others. It is arbitrary if both endpoint inequalities hold, and zero otherwise. The paths thus contribute $rs\,p(O,O')$.

By \textup{(1)}, a cycle occurs precisely when $O\sim O'$, and is then unique. All edges on it except the one carrying $T$ and $T'$ identify the matrices at their ends. Removing this edge leaves a path on which all matrices have a common value $Z$. The remaining equation is $ZT=T'Z$, giving the last term of the formula.

To show (3), observe that since $k$ is algebraically closed, $X$ is a brick if and only if $\End_R(X)\simeq k$. Apply \textup{(2)} with $X'=X$. If $r>1$, the centralizer of $T$ has dimension at least two: it contains the linearly independent matrices $1_r,T$ if $T$ is not scalar, and is the full matrix algebra otherwise. If $r=1$, writing $T=(\mu)$ gives
\[
 \dim_k\End_R(M(w_O,\mu))=1+h_0(O,O)+p(O,O).
\]
The assertion follows since $h_0(O,O)$ and $p(O,O)$ are nonnegative by \textup{(2)}.
\end{proof}

For comparison, let $c(O,O')$ count the gluing edges joining $(c,J,J')$ to $(c,I,I')$ for which $J>_cJ'$ and $I>_cI'$. Equivalently, $c(O,O')$ counts the paths contributing to $p(O,O')$ which consist of a single edge.

\begin{figure}[htbp]
\centering
\begin{tikzpicture}[fig=1,x=.8cm,y=.8cm,every node/.style={font=\small}]
  \begin{scope}[shift={(0,0)}]
    \fill[gray!18] (-.5,-.5) rectangle (2.5,2.5);
    \foreach \j in {-.5,.5,1.5,2.5} \draw[gray!55,line width=.3pt] (\j,-.5)--(\j,2.5) (-.5,\j)--(2.5,\j);
    \draw[BandG,line width=1.3pt,line join=round] (-.13,1.87)--(-.13,-.13)--(1.87,-.13);
    \draw[BandG,line width=1.3pt,densely dashed,line join=round] (.13,2.13)--(2.13,2.13)--(2.13,.13);
    \foreach \x/\y in {-.13/1.87,1.87/-.13} \fill[BandG] (\x,\y) circle (2pt);
    \foreach \x/\y in {.13/2.13,2.13/.13} \draw[BandG,fill=white,line width=.75pt] (\x,\y) circle (2pt);
    \node at (.44,.38) {$H$}; \node at (1.56,1.56) {$D_1$};
    \node at (0,2.82) {$p$}; \node at (2.79,0) {$q$};
    \node at (1,-1.26) {\textbf{(a)} $O=(D_1,H)$};
  \end{scope}
  \begin{scope}[shift={(4.2,0)}]
    \fill[gray!18] (-.5,2.5)--(-.5,-.5)--(2.5,-.5)--(2.5,.5)--(.5,.5)--(.5,2.5)--cycle;
    \foreach \j in {-.5,.5,1.5,2.5} \draw[gray!55,line width=.3pt] (\j,-.5)--(\j,2.5) (-.5,\j)--(2.5,\j);
    \draw[black,line width=1.3pt,line join=round] (-.13,1.87)--(-.13,-.13)--(1.87,-.13);
    \draw[black,line width=1.3pt,densely dashed,line join=round] (.13,2.13)--(.13,.13)--(2.13,.13);
    \foreach \x/\y in {-.13/1.87,1.87/-.13} \fill[black] (\x,\y) circle (2pt);
    \foreach \x/\y in {.13/2.13,2.13/.13} \draw[black,fill=white,line width=.75pt] (\x,\y) circle (2pt);
    \node at (-.86,.72) {$H$}; \node at (.99,1.38) {$D_0$};
    \node at (0,2.82) {$p$}; \node at (2.79,0) {$q$};
    \node at (1,-1.26) {\textbf{(b)} $O'=(D_0,H)$};
  \end{scope}
  \foreach \offset/\idx/\panel/\target in {9.05/0/c/{O'},14.9/1/d/O}{
    \begin{scope}[shift={(\offset,0)}]
      \draw[Rr,line width=1.1pt] (0,2)--node[left=1pt]{$f_p$}(0,0);
      \draw[Rb,line width=1.1pt] (3.1,2)--node[right=1pt]{$g_q$}(3.1,0);
      \draw[black,line width=1.1pt] (0,0)--node[above=1pt]{$H$}(3.1,0);
      \ifnum\idx=1
        \draw[black,line width=1.1pt,densely dashed] (0,2)--node[below=1pt]{$D_1$}(3.1,2);
      \fi
      \foreach \x/\corner in {0/p,3.1/q}{
        \node[vD,inner sep=1.8pt,label=above:{$(\corner,D_1,D_{\idx})$}] at (\x,2) {};
        \node[vB,inner sep=1.8pt,label=below:{$(\corner,H,H)$}] at (\x,0) {};
      }
      \node at (1.55,-1.26) {\textbf{(\panel)} $\mathcal G(O,\target)$};
    \end{scope}
  }
\end{tikzpicture}
\caption{\textbf{(a), (b)} Two pairs of curves from Example~\ref{ex:glued}. Birth curves are solid and death curves dashed. In \textbf{(b)} the coincident curves are drawn slightly apart.
\newline
\textbf{(c), (d)} The corner graphs of Example~\ref{ex:corner-graph}. White vertices represent death pairs and black vertices birth pairs. The \cred{red} and \cb{blue} edges record the gluings at $p$ and $q$, respectively. Black edges identify the two end entries of a common curve. The additional edge for $D_1$ in \textbf{(d)} closes the cycle.}
\label{fig:corner-graph}
\end{figure}
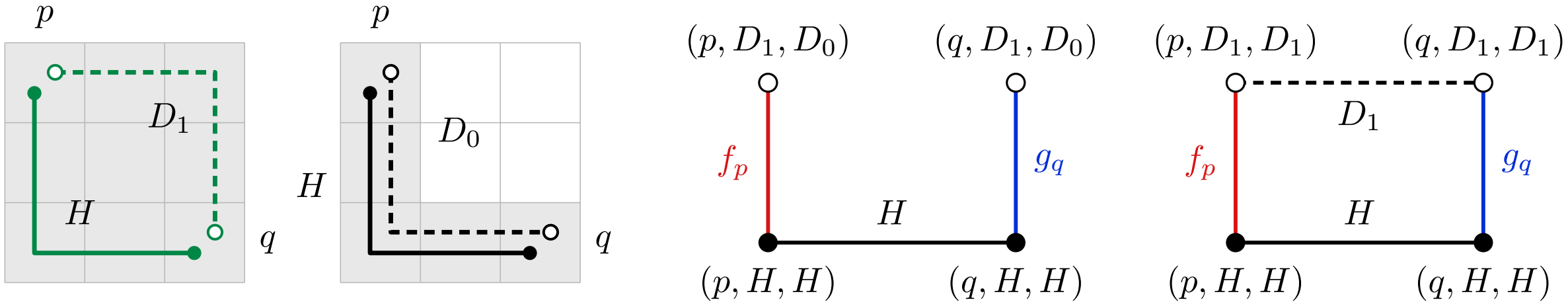

\begin{example}[Corner graphs: a path and a cycle]\label{ex:corner-graph}
Consider the two summands $X=M(w_O,1)$ and $X'=M(w_{O'},1)$ of $\partial_RM$ in Example~\ref{ex:glued}, where $O=(D_1,H)$ and $O'=(D_0,H)$. As in Example~\ref{example:corner-order}, put $p=(0,2)$ and $q=(2,0)$. The curve shapes are
\[
 D_1:p\to(2,2)\to q,\qquad D_0=H:p\to(0,0)\to q.
\]

\emph{The path.} At each of $p$ and $q$, the death pair $(D_1,D_0)$ is glued to the birth pair $(H,H)$. The two birth vertices are joined by an equality edge, whereas the two death vertices are not, since $D_1\ne D_0$. Thus $\mathcal G(O,O')$ is a single path with three edges; see Figure~\ref{fig:corner-graph}\textbf{(c)}. At $p$ we compare east with south and at $q$, reading backwards, north with west. Hence
\[
 D_1>_pD_0,\qquad D_1>_qD_0,\qquad
 p(O,O')=1,\qquad p(O',O)=0.
\]
In particular, $c(O,O')=0$ although $p(O,O')=1$. Since $D_1\cap D_0=\{p,q\}$, a morphism between their staircase modules vanishing at both corners is zero. Thus $h_0$ vanishes in both directions, and Proposition~\ref{prop:hom}(2) gives
\[
 \dim_k\Hom_R(X,X')=1,\qquad \Hom_R(X',X)=0.
\]
Explicitly, the scalar on $k_H$ determines both death entries, since all gluings are identities. The morphism with scalar $1$ is induced by the quotient $k_{[0,2]^2}\twoheadrightarrow k_H$. More generally, if we place $T$ and $T'$ on $g_q$, an arbitrary $s\times r$ matrix $Z$ on the common birth curve determines the death entries $Z$ at $p$ and $(T')^{-1}ZT$ at $q$. Thus the same path contributes $rs$ parameters.

\emph{The cycle.} Compare $O$ with itself. The two death vertices now correspond to $(D_1,D_1)$, so a second equality edge closes the path into a cycle; see Figure~\ref{fig:corner-graph}\textbf{(d)}. Thus $p(O,O)=0$, and $h_0(O,O)=0$ since $O$ contains only one curve of each kind. For $\mu,\nu\in k^*$, placing the two scalars on $g_q$ leaves the single equation $z\mu=\nu z$. Hence
\[
 \dim_k\Hom_R\bigl(M(w_O,\mu),M(w_O,\nu)\bigr)=\mathbf1_{\mu=\nu}.
\]
In particular, each $M(w_O,\mu)$ is a brick, as asserted in Proposition~\ref{prop:hom}(3).
\end{example}

For the following corollary, let $\mu\in k^*$ and assume that the birth curves in each list are pairwise distinct, and likewise the death curves. If $O\sim O'$, the pairs of corresponding occurrences form the unique cycle and no other pair has equal underlying curves. If the two lists have no birth curve and no death curve in common, there are no equality edges. In either case every path consists of a single gluing edge, so $p(O,O')=c(O,O')$.

\begin{corollary}\label{cor:bricks}
\begin{enumerate}
\item $M(w_O,\mu)$ is a brick if and only if $h$ vanishes on all ordered pairs of distinct curves on the same side of $O$ and $c(O,O)=0$. If no two curves on the same side of $O$ share a corner, this holds if and only if the birth curves of $O$ are pairwise Hom-orthogonal, and so are its death curves.
\item If $M(w_O,\mu)$ is a brick, then $\{M(w_O,\nu)\}_{\nu\in k^*}$ is a family of pairwise Hom-orthogonal bricks, none of which is $\tau$-rigid.
\item In Theorem~\ref{thm:bruhat}, if $E(B,D;F,G)$ is a direct sum of pairwise Hom-orthogonal bricks, then every $\pi_p$ and $\pi'_q$ is order-reversing.
\end{enumerate}
\end{corollary}
\begin{proof}
$(1)$ and the first part of $(2)$ follow from Proposition~\ref{prop:hom}, whose right-hand side depends on the scalars only through the isomorphism term. Band representations are isomorphic to their Auslander--Reiten translates \cite{BR}. Hence they are not $\tau$-rigid. For $(3)$, if $J>_pJ'$ and $\pi_p(J)>_p\pi_p(J')$, then $c(O,O')\ne0$ for the cycles of $J$ and $J'$. 
If the cycles coincide this contradicts the brick condition, and otherwise it contradicts Hom-orthogonality. The primed argument is identical.
\end{proof}
Since band representations are $\tau$-invariant, $\Hom(X,X')\cong\Hom(X,\tau X')$; thus Proposition~\ref{prop:hom} is the analogue for bands of the kiss count \eqref{eq:kiss-standard}.

\section{Small perturbations and generic position}\label{sec:perturb}

This section proves Theorem~\ref{thm:H} and Corollary~\ref{cor:I}. These results concern an obstruction where neither Theorem~\ref{thm:matrix} nor Theorem~\ref{thm:bruhat} computes $\partial_RM$; more explicitly, when a birth or death curve of multiplicity at least two shares a corner with another curve; see Subsection~\ref{ssec:obstructions}. As we discuss in Subsection~\ref{ssec:generic}, after a suitable refinement of the grid, every finite persistence module is arbitrarily close to what we call a generic companion, a module generated in general position for which the aforementioned obstruction does not occur. 

Proposition~\ref{prop:rank} and Subsection~\ref{ssec:perturb-examples} show that small perturbations can change the boundary and that the result can depend on the choices. A continuity assertion would require a topology on the boundary data; compare \cite[Sections~1.4.3 and 7.3]{BO}.

\subsection{Generic position}\label{ssec:generic}
Recall that by two-parameter persistence modules, we mean \(\Z^2\)-graded \(k[x,y]\)-modules. 
We use the grading $\deg x=(1,0)$ and $\deg y=(0,1)$, and for $\mathbf{v}\in\Z^2_{\ge0}$ write $\mathbf{x}^{\mathbf{v}}=x^{v_1}y^{v_2}$. 
Throughout, a finite persistence module means a graded $k[x,y]$-module $M=\bigoplus_{i\in\Z^2}M_i$ with
 $\sum_i\dim_k M_i<\infty$.
Choose a homogeneous presentation
\[
M\cong F/\langle\varrho_1,\ldots,\varrho_s\rangle_{k[x,y]}, \quad \text{ where } 
\quad  F=\bigoplus_{j=1}^r k[x,y] \mathbf{e}_j, \quad \text{ with } 
\quad  \deg \mathbf{e}_j=\gd_j.
\]
Here, $F$ is a free module presenting $M$ and the $\mathbf{e}_j$ are formal homogeneous generators of $F$, whose
images generate $M$, and $\{\varrho_1,\ldots,\varrho_s\}$ generates the kernel of the presentation map $F\twoheadrightarrow M$, where
\[
\varrho_l=
\sum_{j:\,c_{lj}\ne0}
c_{lj}\,\mathbf{x}^{\rd_l-\gd_j}\mathbf{e}_j
\]
with $c_{lj}\in k$, and $\gd_j\le\rd_l$ whenever $c_{lj}\ne0$; and all inequalities between grades are understood componentwise. Observe that $\deg \mathbf{e}_j=\gd_j$ implies that each nonzero summand of $\varrho_l$ has degree $(\rd_l-\gd_j)+\gd_j=\rd_l$, hence $\varrho_l$ is homogeneous of degree $\rd_l$. 
More explicitly, for $1\leq l \leq s$, we have 
\[\varrho_l=
\sum_{j:\,c_{lj}\ne0}
c_{lj} x^{\,r_{l,1}-g_{j,1}}y^{\,r_{l,2}-g_{j,2}}\mathbf{e}_j,\]
where $\gd_j=(g_{j,1},g_{j,2})$ and $\rd_l=(r_{l,1},r_{l,2})$.

\medskip

For the module $M$, the notation $M[\gd',\rd']$ refers to the chosen presentation of $M$; more specifically, we retain the coefficients $c_{lj}$ but replace the generator degrees $\gd_j$ and relation degrees $\rd_l$ by $\gd'_j$ and $\rd'_l$.
Thus, the new formal generators $\mathbf{e}'_j$ have degree $\gd'_j$, and the relations become $\varrho'_l=\sum_{j:\,c_{lj}\ne0} c_{lj}\mathbf{x}^{\rd'_l-\gd'_j}\mathbf{e}'_j$.
Note that the inequalities $\gd'_j\le\rd'_l$ whenever $c_{lj}\ne0$ ensure that all
exponents are nonnegative, and the original degrees recover $M$; that is, $M\cong M[\gd,\rd]$. Note that the modified cokernel need not have finite total dimension. Nevertheless, we allow such graded modules in the interleaving and truncation lemmas below.

\medskip

We now briefly recall the $\varepsilon$-interleaving distance in our context and for our purpose; for more details on this notion, we refer to \cite[Section~2]{Le} and \cite[Section~6.1]{BL}, using integer shifts here. 
For $\varepsilon\in\Z_{\ge0}$, let $M\langle\varepsilon\rangle$ denote the \textbf{\emph{diagonal shift}} of $M$, explicitly given by
\[\bigl(M\langle\varepsilon\rangle\bigr)_i
:=M_{i+\varepsilon(1,1)},\]
with the structure maps inherited from \(M\). Let $\sigma^{\varepsilon}_M:M\to M\langle\varepsilon\rangle$ be multiplication by $(xy)^{\varepsilon}$. 
In particular, here $\varepsilon$ is measured in grid steps.

\medskip

Two graded $k[x,y]$-modules $M$ and $N$ are called \textbf{\emph{$\varepsilon$-interleaved}} if there exist $\varphi:M\to N\langle\varepsilon\rangle$ and $\psi:N\to M\langle\varepsilon\rangle$ with $\psi\langle\varepsilon\rangle\varphi=\sigma^{2\varepsilon}_M$ and $\varphi\langle\varepsilon\rangle\psi=\sigma^{2\varepsilon}_N$. 
Here, $\psi\langle\varepsilon\rangle: N\langle\varepsilon\rangle\longrightarrow M\langle2\varepsilon\rangle$ and $\varphi\langle\varepsilon\rangle: M\langle\varepsilon\rangle\longrightarrow N\langle2\varepsilon\rangle$ denote the shifted morphisms, obtained by shifting both source and target and reindexing the component maps. 
More concretely, for the $\varepsilon$-interleaved modules, the maps $\varphi$ and $\psi$ compare the two modules with a diagonal shift of $\varepsilon$ and commute with their structure maps. At every grade $i$, the composition
\[M_i\xlongrightarrow{\varphi_i}N_{i+\varepsilon(1,1)}
\xrightarrow{\psi_{i+\varepsilon(1,1)}}M_{i+2\varepsilon(1,1)}
\]
must equal the structure map of $M$ given by multiplication by $(xy)^{2\varepsilon}$; furthermore, the analogous composition starting from $N_i$ must be equal to its structure map. Consequently, for $M$ and $N$, passing to the other module and back has exactly the same effect as advancing $2\varepsilon$ diagonal steps within the original module. 
For $M$ and $N$, the \emph{interleaving distance} $\dI$ is the infimum of such $\varepsilon$, where $M$ and $N$ are $\varepsilon$-interleaved.

\medskip

As shown in Example \ref{ex:sum} and illustrated in Figure \ref{fig:sum}, for each positive integer $N\ge1$, we define the \textbf{$N$-\emph{refinement}} of $M$, denoted by $M^{(N)}$, which is obtained as the pullback of $M$ along $t\mapsto\lfloor t/N\rfloor$ (componentwise); that is, $M^{(N)}_t:=M_{\lfloor t/N\rfloor}$, with identities inside the blocks $Na+[0,N-1]^2$, where $a\in\mathbb Z^2$ is an arbitrary grade in the original grid. More explicitly, the corresponding block of $a$ is
\[Na+[0,N-1]^2
:=\{Na+(s,u):s,u\in\{0,\ldots,N-1\}\}.
\]
Every grade in this block carries a copy of $M_a$, and the structure maps within the block are identities. 
Note that the refinement is global; namely, every original grade is replaced by a square $N\times N$ block. The maps between neighboring blocks come from the original structure maps of $M$. After assigning each new step length $1/N$, this gives a finer grid with $N$ subdivisions in each coordinate direction.

The refined module $M^{(N)}$ obtained from the above is indexed by $\Z^2$; assigning each step length $1/N$ divides its distance bounds by $N$. Pullback is exact and sends the free module generated in degree $\gd$ to the free module generated in degree $N\gd$, so $M^{(N)}\cong M[N\gd,N\rd]$: the maps of free summands have the same scalar entries and their exponent vectors are multiplied by $N$.

\begin{lemma}\label{lem:coord}
For $p\in \mathbb{Z}^2$, we have $\dim_k(C_xM)_p\le\#\{j:(\gd_j)_1=p_1,\ (\gd_j)_2\le p_2\}$; the analogous inequality symmetrically holds for $C_y$.
\end{lemma}
\begin{proof}
$M_p$ is spanned by the images of the $\mathbf{x}^{p-\gd_j}\mathbf{e}_j$ with $\gd_j\le p$. If $(\gd_j)_1<p_1$, this element lies in $xM_{p-\mathbf{e}_x}$.
\end{proof}

\begin{lemma}\label{lem:move}
Assume $\gd'_j\le\rd'_l$ for every nonzero coefficient. If $0\le\gd'_j-\gd_j\le\varepsilon(1,1)$ and $0\le\rd'_l-\rd_l\le\varepsilon(1,1)$ for all $j,l$, then $M[\gd,\rd]$ and $M[\gd',\rd']$ are $\varepsilon$-interleaved.
\end{lemma}
\begin{proof}
On the presenting free modules, with the targets shifted by $\varepsilon$, put $\varphi(\mathbf{e}_j)=\mathbf{x}^{\gd_j+\varepsilon(1,1)-\gd'_j}\mathbf{e}'_j$ and $\psi(\mathbf{e}'_j)= \mathbf{x}^{\gd'_j+\varepsilon(1,1)-\gd_j}\mathbf{e}_j$; the exponents are nonnegative. Substituting in each relation and adding exponents gives $\varphi(\varrho_l)=\mathbf{x}^{\rd_l+\varepsilon(1,1)-\rd'_l}\varrho'_l$ and moreover $\psi(\varrho'_l)=\mathbf{x}^{\rd'_l+\varepsilon(1,1)-\rd_l}\varrho_l$. Therefore, both maps descend to the respective quotients, and both composites multiply each generator by $\mathbf{x}^{2\varepsilon(1,1)}$.
\end{proof}

Let $M$ be a $\Z^2$-graded $k[x,y]$-module. Then, for $\mathbf{b}\in\Z^2$, the direct sum $M_{\not\le \mathbf{b}}:=\bigoplus_{t\not\le \mathbf{b}}M_{t}$ is a submodule, since its index set is upward closed. We define $M_{\le \mathbf{b}}:=M/M_{\not\le \mathbf{b}}$.

\begin{lemma}\label{lem:trunc}
If $M$ and $N$ are $\varepsilon$-interleaved, so are $M_{\le \mathbf{b}}$ and $N_{\le \mathbf{b}}$.
\end{lemma}
\begin{proof}
If $t\not\le \mathbf{b}$, then $t+\varepsilon(1,1)\not\le \mathbf{b}$. Hence $\varphi(M_{\not\le \mathbf{b}})\subseteq N_{\not\le \mathbf{b}}\langle\varepsilon\rangle$, and similarly for $\psi$. Since $(N_{\le \mathbf{b}})\langle\varepsilon\rangle=N\langle\varepsilon\rangle/N_{\not\le \mathbf{b}}\langle\varepsilon\rangle$, the interleaving maps descend.
\end{proof}

The following lemmas are needed in the study of the refinement of modules and the behavior of their corner maps and boundaries under refinement. 
First, we introduce some notation. Let $t:=Na+(s,u)$ with $0\le s,u\le N-1$, and by $B^{(N)} $ and $D^{(N)}$ we denote the end-modules of $M^{(N)}$ (not the block pullbacks of $B,D$) given in Subsection \ref{ssec:boundary}, as defined in \eqref{eq:BD}.

\begin{lemma}\label{lem:refine}
With the same notation as above, we have
\[B^{(N)}_t=\begin{cases}B_a,& s=u=0,\\ (C_xM)_a,& s=0<u,\\ (C_yM)_a,& u=0<s,\\ 0,& s,u>0,\end{cases}
 \qquad \qquad
D^{(N)}_t=\begin{cases}D_a,& s=u=N-1,\\ (K_xM)_a,& s=N-1>u,\\ (K_yM)_a,& u=N-1>s,\\ 0,& s,u<N-1.\end{cases}
\]
\end{lemma}
\begin{proof}
The incoming diagonal at $t$ crosses two block edges if $s=u=0$, just the $x$-edge if $s=0<u$, just the $y$-edge if $u=0<s$, and neither edge otherwise. Its map is respectively $xy,x,y$ or the identity on the corresponding spaces of $M$. Taking cokernels gives the first formula. For the outgoing diagonal use $s=N-1$ and $u=N-1$ as the two crossing tests and take kernels.
\end{proof}

\begin{remark-example}\label{rem-ex: birth and death staircases}
For a staircase \(I\), put $P=(k_I)^{(N)}$. Following the above notation and our conventions for birth and closed death in Subsection~\ref{ssec:boundary}, see \eqref{eq:BD}, define
\[
I_B^{(N)}:=\left\{t\,|\, \frac{P_t}{xyP_{t-\ex-\ey}}\ne0\right\},
\qquad \text{ and } \qquad
I_D^{(N)}:=\left\{t\,|\, \ker\!\left(xy:P_t\to P_{t+\ex+\ey}\right)\ne0\right\}.
\]
Hence, $I_B^{(N)}$ and $I_D^{(N)}$ are the supports of the birth and death modules of \(P\). 
Applying Lemma \ref{lem:refine} to the spread module $M=k_I$, we can compute these supports $I_B^{(N)}$ and $I_D^{(N)}$ explicitly. For example,
\[
(C_xk_I)_a\ne0
\iff a\in I,\ a-\ex\notin I,
\qquad \text{ and } \qquad
(K_xk_I)_a\ne0
\iff a\in I,\ a+\ex\notin I,
\]
and similarly for \(y\). 
Geometrically, these constructions extract two boundary staircases from the block refinement. For example, if \(I=\{(0,0)\}\) and \(N=2\), then
\[
I_B^{(2)}:(0,1)\to(0,0)\to(1,0),
\qquad \text{ and } \qquad
I_D^{(2)}:(0,1)\to(1,1)\to(1,0).
\]
They have the same endpoints but follow different paths: the lower-left and upper-right boundaries of the block, respectively.
\end{remark-example}

Let $I_B^{(N)}$ and $I_D^{(N)}$, respectively, denote the birth and death staircases as in Remark-Example \ref{rem-ex: birth and death staircases}. The next lemma shows how the corresponding spread modules behave under the refinements.

\begin{lemma}\label{lem:refined staircases}
With the same notation as above, replace $k_I$ by $k_{I_B^{(N)}}$ in a decomposition of $B$, and by $k_{I_D^{(N)}}$ in a decomposition of $D$, while preserving multiplicities. These replacements give decompositions of $B^{(N)}$ and $D^{(N)}$, respectively. Moreover,
\begin{enumerate}
    \item $k_{I_B^{(N)}}$ and $k_{I_D^{(N)}}$ have corners $N\tl(I)+(0,N-1)$ and $N\br(I)+(N-1,0)$, but their paths can differ: for a singleton and $N>1$ they are the lower-left and upper-right block boundaries. 
    \item The corner maps of $M^{(N)}$ at the stretched corners are those of $M$, and stretching preserves the total orders $>_p$ and $>_q$. 
\end{enumerate}
\end{lemma}
\begin{proof}
(1) The formulas of Lemma~\ref{lem:refine} are functorial on the end-modules. Then, on the birth side the projections $M_a\to B_a$ induce isomorphisms on each displayed cokernel, since $xyM_{a-\ex-\ey}$ is already killed there. The pullback of $M\to B$ therefore induces an isomorphism on birth modules. On the death side use $D\hookrightarrow M$: each displayed kernel lies in $D_a$. These maps commute with the structure maps, so we may work summand by summand. 

Write $w$ for the list of east and south steps of $I$, and $w[N]$ for the list obtained by replacing each step by $N$ copies. The two step lists, starting at $N\tl(I)+(0,N-1)$, are respectively $S_0^{N-1}w[N]E^{N-1}$ and $E^{N-1}w[N]S_0^{N-1}$. Note that the birth path connects the southwest corners of successive blocks, and the death path the northeast corners, with the indicated initial and terminal segments. This follows from the four membership tests of Remark-Example~\ref{rem-ex: birth and death staircases}. The maps on these paths are identities. Both end at $N\br(I)+(N-1,0)$, and the old list is recovered by deleting the end segments and contracting each group of $N$ steps.

(2) At $p'=Np+(0,N-1)$ the outgoing $y$ and incoming $x$ are exactly the original maps at $p$. Thus Proposition~\ref{prop:actual} gives the same map $K/(K\cap X)\to(K+X)/X$ in the corresponding endpoint bases. Interchange $x,y$ at $q'=Nq+(N-1,0)$. For the order, two differing steps retain their first difference. If one list ends, its terminal segment of $N-1$ equal steps is shorter than the other list's next block of $N$ steps. Comparing an end with an east or south step therefore still gives east $>$ end $>$ south. Reversing the lists gives the primed assertion.
\end{proof}

Using the preceding lemmas, we show how the boundary components of the $N$-refinement $M^{(N)}$ relate to the boundary components of $M$. The next proposition applies without the hypotheses of Theorems~\ref{thm:matrix} and~\ref{thm:bruhat}. In particular, it also applies when repeated curves share corners. The point is that, for the purpose of comparing the two boundaries, we may use the decompositions of the end-modules obtained by restricting the given band summands.

\begin{proposition}\label{prop:refined boundary}
Let \(M\) be a finite persistence module and let \(N\ge1\). For any band decomposition of \(\partial_RM\), with the words taken in the orientation \eqref{eq:cycleword}, we have
\[
\partial_RM\cong\bigoplus_O M(w_O,T_O)\qquad\Longrightarrow\qquad\partial_RM^{(N)}\cong\bigoplus_O M(w_O^{(N)},T_O).
\]
Here \(w_O^{(N)}\) is obtained from \eqref{eq:cycleword} by replacing each birth-curve occurrence \(I\) by \(I_B^{(N)}\) and each death-curve occurrence \(J\) by \(J_D^{(N)}\), with the auxiliary letters at the corresponding stretched corners. In particular, refinement preserves the primitivity of the cyclic words, the similarity classes of their monodromy matrices, and the ranks and multiplicities of the corresponding indecomposable band summands. Note that no assumption on shared corners or curve multiplicities is required.
\end{proposition}
\begin{proof}
Place each \(T_O\) on a direct \(g\)-occurrence of \(w_O\). Restrict the given band decomposition to \(V_B\) and \(V_D\), and transport the resulting curve decompositions to \(B\) and \(D\) by Lemma~\ref{lem:bandwords}(2) and the identifications of Subsection~\ref{ssec:lifts}. In doing so, keep distinct occurrences separate, including different occurrences of the same curve type in a single word. In these occurrence bases, the corner matrices join the prescribed multiplicity spaces by identities, except for the indicated closing matrices \(T_O\).
\par By Lemma~\ref{lem:refined staircases}, the stretched decompositions of \(B^{(N)}\) and \(D^{(N)}\) give exactly the same corner matrices in the corresponding occurrence bases. Thus each cyclic list is stretched occurrence by occurrence, with precisely the same auxiliary maps and the same closing matrix. This gives the asserted direct sum before imposing the primitivity condition.
\par Both stretching operations are injective on curve types: by the proof of Lemma~\ref{lem:refined staircases}, deleting the prescribed initial and terminal segments and contracting the blocks of \(N\) equal steps recovers the original staircase. Consequently, any period of a stretched cyclic list would already be a period of the original list. Similarly, two stretched lists are cyclically equivalent if and only if the original lists are cyclically equivalent. By Lemma~\ref{lem:bandwords} and the band classification, the words remain primitive and the ranks and multiplicities of their indecomposable summands are preserved.
\par In the settings of Theorems~\ref{thm:matrix} and~\ref{thm:bruhat}, the same matchings are recovered from the stretched end-modules and their corner maps, since stretching preserves the corner orders and the ranks defining the matchings.
\end{proof}

We say that $M$ is \textbf{\emph{generated in general position}} if it admits a set of homogeneous generators whose degrees have pairwise distinct first coordinates and pairwise distinct second coordinates.

We now construct the \textbf{\emph{$N$-generic companion}} $\widetilde M_N$ of $M$ with respect to a fixed ordered homogeneous presentation. If $M=0$, put $m=1$ and $\widetilde M_N=0$. Otherwise, after translating the grades, fix $n$ such that $M$ is supported in $[0,n-1]^2$. Use nonzero homogeneous generators of degrees $\gd_1,\ldots,\gd_r$ and omit zero relations. Let $m$ be the largest number of generators sharing a first or a second degree coordinate. For $1\le j\le r$, put
\[
 \mathbf{o}_j:=\Bigl(\#\{i<j\mid(\gd_i)_1=(\gd_j)_1\},\ \#\{i<j\mid(\gd_i)_2=(\gd_j)_2\}\Bigr).
\]
For $N\ge m$, set
\[
 \gd'_j:=N\gd_j+\mathbf{o}_j,\qquad
 \rd'_l:=N\rd_l+\max_{j:\,c_{lj}\ne0}\mathbf{o}_j,
\]
where the maximum is taken componentwise. With $\mathbf{d}:=(1,1)$, define
\[
 \widetilde M_N:=M[\gd',\rd']_{\le\mathbf{b}},\qquad
 \mathbf{b}:=(Nn+m-2)\mathbf{d}.
\]
The choice of $n$ fixes the truncation. Example~\ref{ex:sum} and Figure~\ref{fig:sum} illustrate this construction.

\begin{theorem}[Generic companions and the optimal distance to general position]\label{thm:generic}\label{thm:sharp}
Let $M$ be a finite persistence module and let $N\ge m$. Put $a=\lfloor(m-1)/2\rfloor$.
\begin{enumerate}
    \item The module $\widetilde M_N$ is finite and generated in general position. For each integer $0\le u\le m-1$,
    \[
     \dI\bigl(\widetilde M_N\langle u\rangle,M^{(N)}\bigr)\le\max\{u,m-1-u\}.
    \]
    If the chosen homogeneous generators of $M$ are minimal, then
    \[
     \min_P\dI\bigl(P,M^{(N)}\bigr)
     =\dI\bigl(\widetilde M_N\langle a\rangle,M^{(N)}\bigr)
     =\lfloor m/2\rfloor,
    \]
    where $P$ runs over all finite persistence modules generated in general position.
    \item Let $P$ be any finite persistence module generated in general position, with end-modules $B,D$. Then the corner spaces $S_p(B),T_p(D),S'_q(B),T'_q(D)$ have dimension at most one for all $p,q$.
    \item For $P$ as in \textup{(2)}, the end-curves are multiplicity-free, and no two birth curves and no two death curves share a corner. Moreover,
    \[
     \partial_RP\cong\bigoplus_O M(w_O,\mu_O)
    \]
    as in Corollary~\ref{cor:simple}. In particular, every band summand has rank one and occurs once.
\end{enumerate}
\end{theorem}

\begin{proof}
\emph{(1) Construction and upper bound.} The case $M=0$ is immediate. Suppose $M\ne0$. Whenever $c_{lj}\ne0$, we have $\rd_l\ge\gd_j$ and $\max_{i:\,c_{li}\ne0}\mathbf{o}_i\ge\mathbf{o}_j$, so $\rd'_l\ge\gd'_j$. The images of the $\mathbf{e}'_j$ generate $\widetilde M_N$, and any zero images may be omitted. Since $\gd'_j\ge0$, the truncation confines the support to $[0,\mathbf{b}]$, so $\widetilde M_N$ is finite. Generators sharing a first degree coordinate receive distinct first offsets. Distinct first coordinates, after multiplication by $N$, differ by at least $N$, whereas the offsets differ by at most $m-1<N$. The same argument applies to the second coordinates. Hence $\widetilde M_N$ and all its translates are generated in general position.

Put $Q=M[\gd',\rd']$ and $\delta=\max\{u,m-1-u\}$. Passing from the presentation $M^{(N)}\cong M[N\gd,N\rd]$ to that of $Q\langle u\rangle$ changes every generator and relation degree by a vector in $[-u,m-1-u]^2\subseteq[-\delta,\delta]^2$. Here the shift subtracts $u\mathbf{d}$ from each degree. The proof of Lemma~\ref{lem:move} applies also to these signed changes: for a displacement $\mathbf{v}$, the two exponent vectors in that proof are $\delta\mathbf{d}-\mathbf{v}$ and $\delta\mathbf{d}+\mathbf{v}$, both nonnegative. This holds for the generators and the relations, and the two composites still act by $(xy)^{2\delta}$. Thus $M^{(N)}$ and $Q\langle u\rangle$ are $\delta$-interleaved. Since
\[
 \widetilde M_N\langle u\rangle=(Q\langle u\rangle)_{\le\mathbf{b}-u\mathbf{d}},
 \qquad \mathbf{b}-u\mathbf{d}\ge(Nn-1)\mathbf{d},
\]
the same truncation leaves $M^{(N)}$ unchanged. Lemma~\ref{lem:trunc} gives the asserted bound. Taking $u=0$ and $u=a$ gives $m-1$ and $\lfloor m/2\rfloor$, respectively.

\emph{Optimality.} Suppose the chosen generators are minimal. For $i\in\Z^2$, put
\[
 V_i:=M_i/(xM_{i-\ex}+yM_{i-\ey}),\qquad \beta_i:=\dim_k V_i.
\]
The generators of degree $i$ give a basis of $V_i$: they span it, and a dependence would express one of them in terms of the others and generators of strictly smaller degrees. Thus $\beta_i$ counts the generators of degree $i$.

Suppose that $P$ is generated in general position and is $\delta$-interleaved with $M^{(N)}$ for some integer $0\le\delta<\lfloor m/2\rfloor$. Then $2\delta+1<m\le N$. Fix a homogeneous generating set of $P$ in general position. For each $i$, the composite
\[
 M^{(N)}_{Ni}\xrightarrow{\ \varphi_{Ni}\ }P_{Ni+\delta\mathbf{d}}
 \xrightarrow{\ \psi_{Ni+\delta\mathbf{d}}\ }M^{(N)}_{Ni+2\delta\mathbf{d}}
\]
is the identity on $M_i$, since the two outer grades belong to the same refinement block. In particular, the second map followed by the quotient onto $V_i$ is surjective.

Consider a generator of $P$ of degree $t\le Ni+\delta\mathbf{d}$. If $t_j<Ni_j-\delta$ for some $j\in\{1,2\}$, then $i':=\lfloor(t+\delta\mathbf{d})/N\rfloor$ satisfies $i'\le i$ and $i'_j<i_j$. By naturality of $\psi$, the contribution of this generator to $M_i$ lies in the image of the structure map $M_{i'}\to M_i$, hence in $xM_{i-\ex}+yM_{i-\ey}$. Only generators in the box $Ni+[-\delta,\delta]^2$ can therefore contribute to $V_i$. Each contributes at most one dimension, so the box contains at least $\beta_i$ generator degrees, counted with multiplicity.

These boxes are pairwise disjoint since $2\delta<N$. Choose a vertical or horizontal line on which the sum of the $\beta_i$ is $m$. The corresponding boxes must contain at least $m$ generators of $P$, but they allow only $2\delta+1$ values of the common coordinate. General position permits at most one generator for each value, a contradiction. This proves the lower bound, and $\widetilde M_N\langle a\rangle$ attains it.

\emph{(2) Corner spaces.} Let $P$ be any finite persistence module generated in general position. By Lemma~\ref{lem:coord}, $\dim_k(C_xP)_p\le1$ and $\dim_k(C_yP)_q\le1$. Proposition~\ref{prop:actual} and its proof give
\[
 T_p(D)\xrightarrow[\sim]{F_p}S_p(B)\subseteq(C_xP)_p,\qquad
 T'_q(D)\xrightarrow[\sim]{G_q}S'_q(B)\subseteq(C_yP)_q,
\]
which proves the assertion.

\emph{(3) Boundary bands.} By additivity and the proof of Corollary~\ref{cor:pair}, $\dim_k S_p(B)$ counts the birth-curve occurrences with top-left corner $p$, and $\dim_k S'_q(B)$ counts those with bottom-right corner $q$. The analogous counts for death curves are given by $T_p(D)$ and $T'_q(D)$. Thus \textup{(2)} excludes both repetitions and shared corners on either side. Corollary~\ref{cor:simple} gives the decomposition. Distinct cycles use disjoint sets of curves, so their bands are pairwise nonisomorphic by Lemma~\ref{lem:bandwords}(2).
\end{proof}

Both $\widetilde M_N$ and $\widetilde M_N\langle a\rangle$ satisfy Theorem~\ref{thm:generic}(2),(3), whether or not the chosen generators are minimal. In the original units, the bounds for $\widetilde M_N$ and $\widetilde M_N\langle a\rangle$ are $(m-1)/N$ and $\lfloor m/2\rfloor/N$, respectively. Thus modules with simple corners approximate every finite persistence module on successively finer grids. The next proposition explains why such an approximation need not preserve the boundary of the refinement.

\begin{proposition}[Limits of perturbation]\label{prop:rank}
Let \(M\) be a finite persistence module. If \(\partial_RM\) has an indecomposable band summand of rank \(r>1\), then, for every \(N\ge1\), the corresponding indecomposable summand of \(\partial_RM^{(N)}\) has rank \(r\), the same monodromy up to similarity, and the same multiplicity. In particular, \(\partial_RM^{(N)}\) is not isomorphic to the boundary of any finite persistence module generated in general position. Consequently, for \(N\ge m\), no \(N\)-generic companion \(\widetilde M_N\) has a boundary isomorphic to \(\partial_RM^{(N)}\).
\end{proposition}
\begin{proof} 
By Proposition~\ref{prop:refined boundary}, the same Jordan block of size \(r\) occurs with the same multiplicity on the corresponding stretched word. On the other hand, by Theorem~\ref{thm:generic}(3), every indecomposable band summand of the boundary of a finite persistence module generated in general position has rank one. The assertions therefore follow from uniqueness of the indecomposable decomposition.
\end{proof}

To put the above results (and limitations) into perspective, we finish with the following remark.

\begin{remark}[Perturbation and Dependence on the mesh]\label{rem:pert & mesh}
As shown in Example~\ref{ex:instability}, even when Theorems~\ref{thm:matrix} and~\ref{thm:bruhat} apply, a small perturbation may change the end-curves. Note that the module $\widetilde M_N$ of Theorem~\ref{thm:generic} can depend on the presentation, the order of the generators and the truncation. Hence, we emphasize that the choice and order of generators can produce different boundaries within the same distance bound; see Subsection \ref{ssec:perturb-examples}.
Notably, these examples do not supply a recovery rule for $\partial_RM$ from a generic perturbation; a comparison theorem remains necessary. For the stability problem, see \cite[Section~1.4.3]{BO}.

For a fixed presentation, order and $n$, it suffices to compute the companion at $N=m$. In particular, put $\theta(Na+s)=ma+\min(s,m-1)$ for $a\in\Z$, $0\le s<N$, and apply $\theta$ in each coordinate. Then $\widetilde M_N=\theta^*\widetilde M_m$ up to canonical isomorphism. To see this, $Na+s\ge Nd+o$ if and only if $\theta(Na+s)\ge md+o$ for $0\le o<m$. This tests all generator and relation degrees; the degreewise coefficient matrices are unchanged. The same test at the first excluded coordinate $Nn+m-1$ gives the truncation. Each fibre is an interval of length $1$ or $N-m+1$. The proof of Lemma~\ref{lem:refined staircases} applies with these rectangular blocks: the same crossing tests give southwest and northeast paths, and the incoming $x$ and outgoing $y$ at the upper left, and the two corresponding maps at the lower right, are unchanged. Distinct corners of each type stay distinct. Corollary~\ref{cor:simple} therefore gives the same cycle lengths and scalars for every $N\ge m$.
\end{remark}

\subsection{Examples and non-examples}\label{ssec:perturb-examples}
In the following, we clarify some of the abstract and technical phenomena discussed in the earlier parts. In particular, we visualize some explicit computations in Figures~\ref{fig:sum}--\ref{fig:reconnect}, where each example is drawn together with its \emph{matching graph}. 

\medskip

\noindent \textbf{Conventions:} 
To be consistent with the visualization of quiver $R$ in Figures \ref{fig:tile} and \ref{fig:RS}, in all of the matching graphs below, we adopt the following:
\begin{itemize}
    \item[(I)] the white (empty) nodes $\circ$ are the death curves, the black (solid) nodes $\bullet$ are birth curves;
    \item[(II)] a blue {\color{blue}edge}, which is the color of the arrows ${\color{blue}g_q}$ in the quiver $R$, joins a death curve and a birth curve with a common bottom-right corner;
    \item [(III)] a red {\color{red}edge}, which is the color of the arrows ${\color{red}f_p}$ in the quiver $R$, joins a death curve and a birth curve with a common top-left corner.
\end{itemize}
Note that when all corners are simple,  the alternating cycles of the graph correspond to the cycles of $a^{-1}b$ and hence to the band summands (Corollary~\ref{cor:simple}). In this case, the algebraic data are the scalars on the cycles, whereas the combinatorial data consist of the matching graph together with the staircase attached to each node. At shared corners, the solid edges in the figures below indicate a chosen matching of occurrences, rather than all the corner incidences.

\medskip

{The computations reported below are over the field $k=\overline{\mathbb F}_{65521}$; rational labels denote residues in this field. We specify the presentations and give the following check for the examples with simple corners.} In each case $\widetilde M_N$ denotes the $N$-generic companion of $M$, which is the module of Theorem~\ref{thm:generic}; its generators are listed in the order used for the offsets. Write $H=(0,2)\to(0,0)\to(2,0)$ and $H'=(0,2)\to(0,0)\to(1,0)$, and $D_1=(0,2)\to(2,2)\to(2,0)$ and $D_2=(0,2)\to(1,2)\to(1,0)$; these are the birth and death curves of the rectangles $\Omega_1=[0,2]^2$ and $\Omega_2=[0,1]\times[0,2]$.

\textit{Checking the examples.} In the coefficient space on the generators let $A_i$ be the span of the coordinate vectors present by grade $i$ and $\mathcal K_i$ the span of the coefficient vectors of the relations present by that grade; after truncation set $\mathcal K_i=A_i$ outside the upper bound. Thus $M_i=A_i/\mathcal K_i$. The birth space is $A_i/(\mathcal K_i+A_{i-\ex-\ey})$, and the death space is $(A_i\cap \mathcal K_{i+\ex+\ey})/\mathcal K_i$. For each simple top-left corner choose a representative in $\ker y$ nonzero modulo $\im x$ in $M$. Use it in both end-modules. In either end-module begin with its coset modulo $\im x$. Given the current affine set of representatives, take its full preimage under $y$ from the south if nonempty. Otherwise stop if it meets $\ker x$, and take its image under $x$ to the east if not. At a stop take a representative in $\ker x$ modulo $\im y$.

Note that in a staircase decomposition the affine set contains the pure vector on the chosen summand, and every member has that same nonzero component. A south step is possible exactly when that component comes from the south. If not, the component either ends or has nonzero image to the east. Images and preimages preserve these assertions.  At a stop, the pure vector on the chosen staircase has nonzero class modulo \(\im y\). Any two stopping representatives in \(\ker x\) differ by a vector whose component on the chosen summand is zero. Since this is the only summand ending at the given grade, every such difference belongs to \(\im y\). Thus simplicity makes the terminal class unique. Comparing the terminal classes of the death and birth curves ending at the same grade, which need not have started together, by \eqref{eq:boundarymaps} gives the scalar at that corner, with all initial scalars normalized to $1$. This gives a check by linear equations alone.

\medskip

\begin{figure}[ht]
\centering

\caption{Example~\ref{ex:sum}, and how to read Figures~\ref{fig:sum}--\ref{fig:reconnect} and~\ref{fig:delta}.
\newline
\textbf{Top}: (a) the module $M=k_{\Omega_1}^{\,2}\oplus k_{\Omega_2}$; (b) its refinement $M^{(3)}$ (Lemma~\ref{lem:refine}); (c) the perturbation $\widetilde M_3$ of Theorem~\ref{thm:generic}. Shading darkens with dimension; in (a) dimensions are printed. Letters mark the degrees of the generators, and thick lines bound the blocks $3a+[0,2]^2$. Birth curves are solid with black endpoints and death curves dashed with white endpoints, as in Figures~\ref{fig:pair}--\ref{fig:instability}; curves through the same cells are drawn slightly apart. Curves of one band summand have one color. In (a) and (b), the circled corners are shared and $H$ is repeated; refinement only stretches the curves. In (c), the offsets $(0,0),(1,1),(2,2)$ of $\mathbf{a},\mathbf{b},\mathbf{c}$ separate all six corners. 
\newline
\textbf{Bottom}: The \emph{matching graphs}. An empty (death) node $\circ$ and a solid (birth) node~$\bullet$ are joined by a {\color{blue}blue edge} when matched at the bottom-right corner, and by a {\color{red}red edge} when matched at the top-left corner, respectively as {\color{blue}$g_q$} (blue) and {\color{red}$f_p$} (red) in the quiver $R$, in Figures \ref{fig:tile} and \ref{fig:RS}. Cycles are band summands, labelled by their scalars. Moreover, the dotted red edges illustrate additional top-left incidences at shared corners; additional bottom-right incidences are not drawn: there, the corners alone do not determine the matching.}
\label{fig:sum}
\end{figure}

\begin{example}[harmless resolution]\label{ex:sum}
Let $M=k_{\Omega_1}\oplus k_{\Omega_1}\oplus k_{\Omega_2}$. Use $n=3$ and the three rectangle generators in the indicated order, with the two bounding relations of each rectangle. Then $B=k_H^{\,2}\oplus k_{H'}$: the curve $H$ is repeated and shares the corner $(0,2)$ with $H'$. 
Here $m=3$. For $N=3$, refinement replaces every grade $a\in\Z^2$
by the block $3a+\{0,1,2\}^2$, carrying copies of $M_a$
with identity maps inside the block. In this example,
\[
M^{(3)}\cong
k_{[0,8]^2}^{\oplus2}\oplus k_{[0,5]\times[0,8]}.
\]
This is the refinement drawn in Figure~\ref{fig:sum}(b),
before applying the perturbation.

For $N=3$, $\widetilde M_3$ is the sum of the rectangle modules on $[0,8]^2$, $[1,9]^2$ and $[2,7]\times[2,10]$. Its six corners $(0,8),(1,9),(2,10)$ and $(8,0),(9,1),(7,2)$ are distinct, and $\partial_R\widetilde M_3$ is a sum of three rank-one bands with $\mu=1$. After forgetting the staircase labels and retaining separate nodes for the two copies, this has the same matching graph as $\partial_RM\cong M(w_{D_1,H},1)^2\oplus M(w_{D_2,H'},1)$, known by additivity. Note that the repeated curve appearing with the multiplicity $2$ becomes two parallel curves, and the shared corner splits into three corners, as depicted in Figure~\ref{fig:sum}.
\end{example}

\begin{figure}[ht]
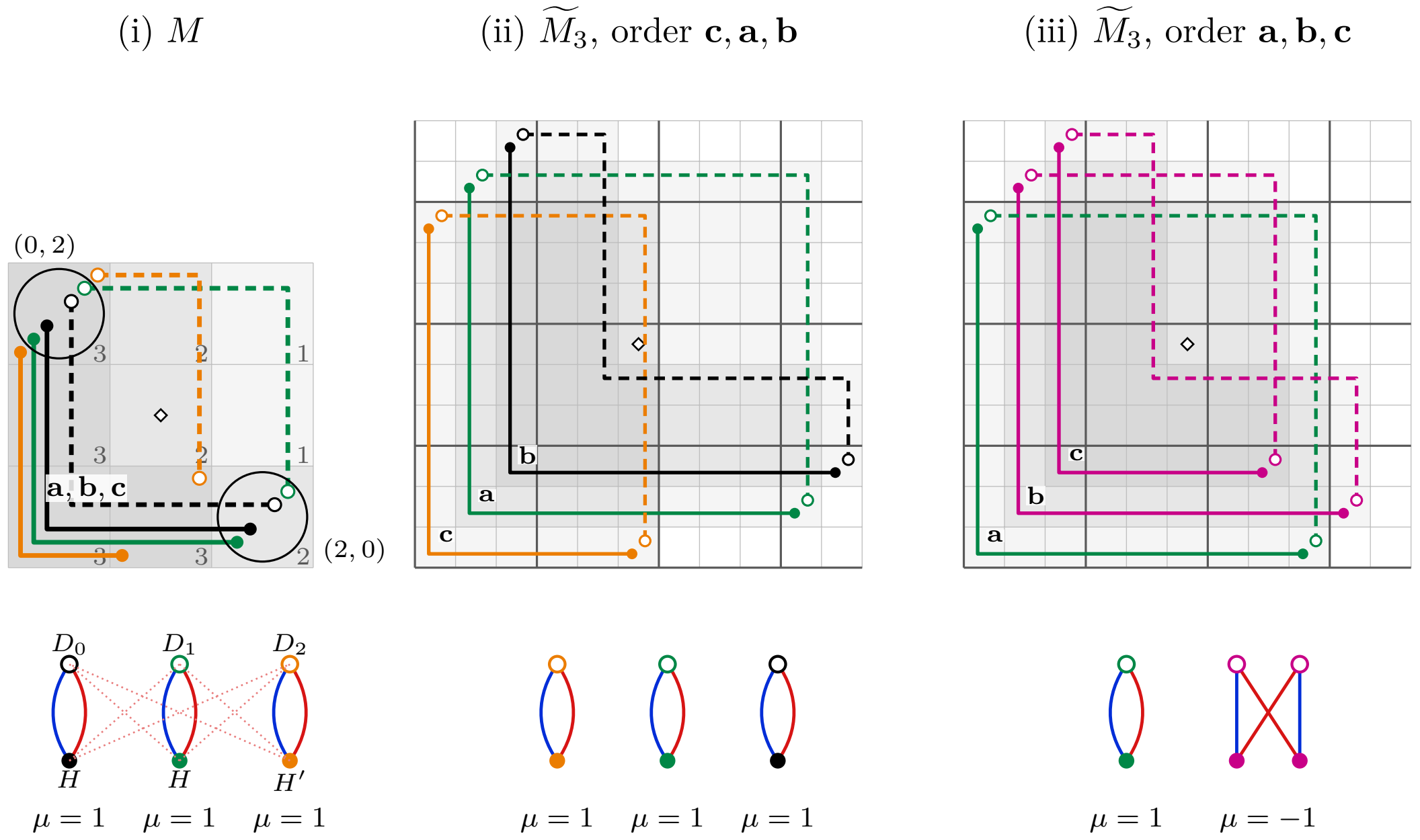

\centering

\caption{Example~\ref{ex:glued}, drawn as in Figure~\ref{fig:sum}; the diamond marks the degree of the mixed relation in each presentation, namely $(1,1)$ in \textbf{(i)} and $(5,5)$ in \textbf{(ii), (iii)}. In \textbf{(i)} it is $xy(\mathbf{a}+2\mathbf{b}+3\mathbf{c})=0$. 
\newline
\textbf{(i)} The module $M$: all six curves share the circled corner $(0,2)$, $H$ is repeated, and the death curve $D_0$ (black) runs through the same cells as $H$. 
\newline
\textbf{(ii), (iii)} Two perturbations $\widetilde M_3$, which differ only in the order of the generators. In (ii) the matching graph has the shape of that of $\partial_RM$. In (iii), the generator $\mathbf{c}$ of the narrower rectangle comes last; two death curves reconnect, and two of the three bands of (ii) are replaced by one band with two death curves and $\mu=-1$. In all three graphs, $\Delta=\prod_O(-1)^{t_O-1}\mu_O=1$ (Subsection~\ref{ssec:delta}).}
\label{fig:glued}
\end{figure}

\begin{example}[the obstruction proper; choice dependence]\label{ex:glued}
Let $M$ have generators $\mathbf{a},\mathbf{b},\mathbf{c}$ in degree $(0,0)$ and relations
\[ x^3\mathbf{a}=y^3\mathbf{a}=x^3\mathbf{b}=y^3\mathbf{b}=x^2\mathbf{c}=y^3\mathbf{c}=0,\qquad \text{and} \qquad xy(\mathbf{a}+2\mathbf{b}+3\mathbf{c})=0.
\]
Then $B=k_H^{\,2}\oplus k_{H'}$ and $D=k_{D_0}\oplus k_{D_1}\oplus k_{D_2}$, where the death curve $D_0=(0,2)\to(0,0)\to(2,0)$ has the shape of $H$. All six curves share the corner $(0,2)$, and $H$ is repeated, so neither Theorem~\ref{thm:matrix} nor Theorem~\ref{thm:bruhat} applies. Replace $\mathbf{a}$ by $\mathbf{a}+2\mathbf{b}+3\mathbf{c}$. The bounding relations of the wider rectangle already annihilate $\mathbf{b},\mathbf{c}$; hence this splits off the spread $H$, leaving one copy of each rectangle. By additivity,
\[
 \partial_RM\cong M(w_{D_0,H},1)\oplus M(w_{D_1,H},1)\oplus M(w_{D_2,H'},1).
\]
Use the original presentation with $n=m=3$. We have a total of six orders of $\mathbf{a},\mathbf{b},\mathbf{c}$. For all of these six orders, and for all $N\ge3$, the $N$-generic companion module $\widetilde M_N$ has simple corners and its boundary is computed by Corollary~\ref{cor:simple}. 
In four of the six orders, the result is three rank-one bands with $\mu=1$, with the same unlabelled matching graph as $\partial_RM$. 
In the other two orders in which $\mathbf{c}$, the generator of the narrower rectangle, comes last, the result is a band with one death curve and $\mu=1$, together with a band with two death curves and $\mu=-1$: the death curves reconnect. 

Rescale the three generators so the mixed coefficients are $1$. We consider two cases. 
(1) When \(\mathbf{c}\) is not last, replace the last generator by the sum of all three translated to its degree. Its bounding relations annihilate the earlier translates; the mixed relation now cuts this last rectangle by $(xy)^N$. This gives three spreads. 
As the other case, (2) when \(\mathbf{c}\) is last, combine the two wide generators at degree $(1,1)$ in the same way, splitting off the earlier rectangle. The two remaining rectangles have lower corners $(1,1),(2,2)$ and upper corners $(3N,3N),(2N+1,3N+1)$. After one sign change their generators are equated at $(N+2,N+2)$. As in Example~\ref{ex:instability}, the first death curve follows the upper row of the wide rectangle and the right column of the narrow one, meeting at $(2N+1,3N)$; the other follows the difference along column and row $N+1$, exchanging the remaining endpoints with a minus sign. Thus the two boundary types of Figure~\ref{fig:glued} occur within the same bound $2/N$.
\end{example}

\begin{figure}[!htp]
\centering

\caption{Example~\ref{ex:jordan} for $A=J_2(5)$, drawn as in Figure~\ref{fig:sum}; black squares mark the degrees of the generators, two at each square in \textbf{(a)}.
\newline
\textbf{(a)} The module $M_A$ of Figure~\ref{fig:holonomy} with planes in place of lines: the curves $B_1,B_2,D_1,D_2$ have multiplicity two (doubled lines and nodes), and $\partial_RM_A$ is the sum of two rank-two bands with matrices $(1-A)^{-1}$ and $1-A$, labelled in the graph. 
\newline
\textbf{(b)} Standard bases at each degree: each matrix is replaced by its eigenvalues $(1-5)^{-1}=-\frac14$ and $1-5=-4$, on four rank-one bands. 
\newline
\textbf{(c)} The bases of Example~\ref{ex:jordan}(b) with $u=2$, enlarged: the curves reconnect into bands with $6$, $2$ and $2$ death curves; the last two scalars depend on the choice, with $\lambda=12$ and hence $16/\lambda=4/3$ for this choice. The support reaches both truncation edges at coordinate $14$, but not $(14,14)$. In all of the three graphs, we have $\Delta=\prod_O(-1)^{(t_O-1)\operatorname{rank}T_O}\det T_O=1$ (Subsection~\ref{ssec:delta}).}
\label{fig:jordan}
\end{figure}

\begin{example}[Jordan blocks are lost]\label{ex:jordan}
Let \(A\) be a \(2\times2\) matrix with \(I-A\) invertible. We do not require \(A\) itself to be invertible; compare the case \(\alpha=0\) in Example~\ref{ex:holonomy}.

In Example~\ref{ex:holonomy} replace $L_1=L_5$ by {$\mathbf{e}_1\otimes k^2$}, $L_2$ by $\mathbf{e}_2\otimes k^2$, $L_3$ by $\{\mathbf{e}_1\otimes \mathbf{v}+\mathbf{e}_2\otimes A\mathbf{v}:\mathbf{v}\in k^2\}$, and $L_4$ by $(\mathbf{e}_1+\mathbf{e}_2)\otimes k^2$; put $k^4$ above the staircase. The computation of Example~\ref{ex:holonomy}, with Theorem~\ref{thm:matrix} in place of Corollary~\ref{cor:simple}, gives
\[
 \partial_RM_A\cong M\big(w_{D_1,B_1},(1-A)^{-1}\big)\oplus M\big(w_{D_2,B_2},1-A\big),
\]
where $1$ denotes $I$. We consider $A=J_2(5)$, $5I$ and $\operatorname{diag}(5,7)$. For $A=J_2(\alpha)$ with $\alpha\ne1$, both summands are indecomposable of rank two, so Proposition~\ref{prop:rank} applies. For the computations below take $n=7$ and $m=2$; write $\widetilde M_{A,N}$ for the perturbation of $M_A$. Precisely, let $P_i:k^2\to k^4$ be the five displayed parametrizations, in the chosen column bases. Take two generators in degree $(i,6-i)$, in column order. Then, kill each of the first two pairs at height $6$ and each of the last two pairs at first coordinate $6$. For $i=1,2,3$ put the two column relations of $\ker[\,P_i\ P_{i+1}\ P_{i+2}\,]$ in degree $(i+2,6-i)$, using the basis with last block $I$. 

Any two consecutive planes are complementary, so the last block uniquely determines the relation. The intersection of the third and fourth planes is parametrized by \(\ker(I-A)=0\), whereas the other three consecutive intersections vanish directly. For all the computations below, we take \(J_2(\alpha)\) with the off-diagonal \(1\) above the diagonal. At any grade the active indices form an interval, and these relations reduce it to its first two indices, or equally to its last two. This gives the prescribed spaces and kills them beyond the bounding edges. We keep these particular relations when taking offsets.
\begin{enumerate}
\item[(a)] For the three matrices listed above, take the standard column bases and $N=2$. Then $\partial_R\widetilde M_{A,N}$ has four rank-one bands, each with one death curve, whose scalars are the eigenvalues of $(1-A)^{-1}$ and $1-A$. In increasing order of the first coordinate, the birth and death starts are $(2,11),(3,12),(4,11),(5,12)$, with the same terminal pairing. For diagonal entries $d_1$ and $d_2$, the four scalar ratios are $(1-d_1)^{-1},(1-d_2)^{-1},1-d_1,1-d_2$. Hence, the labels give the eigenvalues with multiplicity; the words themselves have changed.
\item[(b)] For reproducible choices, change the five column bases by right multiplication by $\left(\begin{smallmatrix}1&1\\z&z+1\end{smallmatrix}\right)$, for $z=1,2,3,4u,5u$ in order. For \(N=2\), \(u\in\{2,3\}\) and each of the three matrices listed above, the preceding linear equations give cycle lengths \(6,2,2\). For $A=J_2(5)$ the scalars are $(-1/16,12,4/3)$ at $u=2$ and $(-1/16,10,8/5)$ at $u=3$. For $A=\operatorname{diag}(5,7)$ they are $(-1/24,18/5,20/3)$ and $(-1/24,15/4,32/5)$, respectively. The last two entries have product $\det(I-A)$ in each case. For $A=5I$, both choices give $(-1/16,4,4)$.

For instance, in Figure~\ref{fig:jordan}(c), index the starts by their first coordinates. The cycles of $a^{-1}b$ are $(2,11,6,3,10,7),(4,9),(5,8)$. For clarity, compute $A_i\cap \mathcal K_j$ as the first-block images of the free-variable basis of $\ker[\,A_i\ {-\mathcal K}_j\,]$, where the two symbols in the matrix denote bases formed from the active coordinate columns and the active relation columns in presentation order, dropping dependent columns from left to right. Take free variables in increasing order. At each corner keep the first vector independent modulo the incoming image. Comparing the two terminal classes gives the products $(-9)(-1/58)(-2)(1/9)(29/8)(1/2)$, and $(-6)(-2)$, and $(1/6)(8)$. The first product is $-1/16$. 

Note that the restriction on \(u\) matters. For example, for \(A=J_2(5)\) and \(u=1\), the same calculation, with the same conventions for choosing representatives, gives the cycles
\[
(2,11,6,3,10,7),\qquad (4,5,8).
\]
In the indicated order, the products of the terminal ratios are
\[
(-4)(-1/23)(-2)(1/4)(23/16)(1/2)=-1/16,\qquad 4(1/2)8=16.
\]
Thus, changing the column bases can also change the number of band summands, even for a fixed matrix \(A\) and a fixed refinement. Nevertheless, the signed product of their scalars is \((-1)^5(-1/16)(-1)^2(16)=1\), in agreement with Theorem~\ref{thm:delta}.
\end{enumerate}

The mesh argument following Proposition~\ref{prop:rank} extends the cycle lengths and scalars to all $N\ge2$. For the visualization of the above perturbation and the boundaries, see Figure~\ref{fig:jordan}.
\end{example}

\begin{example}[reconnection without obstruction]\label{ex:reconnect}
Let $M$ have two generators $\mathbf{a}$ and $\mathbf{b}$ in degree $(2,1)$, and one generator $\mathbf{c}$ in degree $(1,2)$, with relations
\[y^4\mathbf{a}=x^4\mathbf{a}=0,\qquad y^5\mathbf{b}=x^3\mathbf{b}=0,\qquad y^3\mathbf{c}=x^3\mathbf{c}=0,\qquad 2y\mathbf{a}+y\mathbf{b}+x\mathbf{c}=0.
\]
The corners of $M$ are simple. The birth curves are $(1,4)\to(1,2)\to(2,2)\to(2,1)\to(5,1)$ and $(2,4)\to(2,1)\to(4,1)$. Moreover, the death curves are $(1,4)\to(3,4)\to(3,1)\to(5,1)$ and $(2,4)\to(4,4)\to(4,1)$. We also note that $\partial_RM$ consists of two bands with $\mu=1$. 

Following the same notation introduced in the definition of the $N$-generic companion of $M$ (see the paragraph preceding Theorem \ref{thm:generic}), here we take $m=2$; and use $n=6$. 
In fact, for $N\ge2$:
\begin{itemize}
\item with the order $\mathbf{a},\mathbf{c},\mathbf{b}$, the module $\widetilde M_N$ has three birth curves and three death curves, and its boundary consists of a band with one death curve and $\mu=1$ and a band with two death curves and $\mu=-1$;
\item with the order $\mathbf{b},\mathbf{c},\mathbf{a}$, the boundary of $\widetilde M_N$ consists of three bands with $\mu=1$.
\end{itemize}
At $N=2$ the top-left corners in the first order are $(2,9),(4,9),(5,4)$. The bottom-right matches interchange the last two starts, with terminal ratios $-1/2$ and $2$ in compatible bases. In the second order the starts are $(2,9),(4,11),(5,4)$ and all three ratios are $1$. The mesh argument following Proposition~\ref{prop:rank} applies. In contrast, Proposition~\ref{prop:refined boundary} preserves the two original bands with scalar $1$ under refinement alone. The bound $1/N$ is attained, since a zero interleaving would give an isomorphism, contrary to the different curve counts; see Figure~\ref{fig:reconnect}.
\end{example}
\begin{figure}[!htbp]
\centering
\begin{tikzpicture}[fig=1]
\begin{scope}[shift={(0cm,0cm)},x=0.68cm,y=0.68cm]
\fill[gray!8] (0.5,1.5) rectangle (1.5,2.5);
\node[font=\tiny,text=gray!70!black,anchor=south east,inner sep=0.6pt] at (1.5,1.5) {1};
\fill[gray!8] (0.5,2.5) rectangle (1.5,3.5);
\node[font=\tiny,text=gray!70!black,anchor=south east,inner sep=0.6pt] at (1.5,2.5) {1};
\fill[gray!8] (0.5,3.5) rectangle (1.5,4.5);
\node[font=\tiny,text=gray!70!black,anchor=south east,inner sep=0.6pt] at (1.5,3.5) {1};
\fill[gray!19] (1.5,0.5) rectangle (2.5,1.5);
\node[font=\tiny,text=gray!70!black,anchor=south east,inner sep=0.6pt] at (2.5,0.5) {2};
\fill[gray!19] (1.5,1.5) rectangle (2.5,2.5);
\node[font=\tiny,text=gray!70!black,anchor=south east,inner sep=0.6pt] at (2.5,1.5) {2};
\fill[gray!19] (1.5,2.5) rectangle (2.5,3.5);
\node[font=\tiny,text=gray!70!black,anchor=south east,inner sep=0.6pt] at (2.5,2.5) {2};
\fill[gray!19] (1.5,3.5) rectangle (2.5,4.5);
\node[font=\tiny,text=gray!70!black,anchor=south east,inner sep=0.6pt] at (2.5,3.5) {2};
\fill[gray!19] (2.5,0.5) rectangle (3.5,1.5);
\node[font=\tiny,text=gray!70!black,anchor=south east,inner sep=0.6pt] at (3.5,0.5) {2};
\fill[gray!19] (2.5,1.5) rectangle (3.5,2.5);
\node[font=\tiny,text=gray!70!black,anchor=south east,inner sep=0.6pt] at (3.5,1.5) {2};
\fill[gray!19] (2.5,2.5) rectangle (3.5,3.5);
\node[font=\tiny,text=gray!70!black,anchor=south east,inner sep=0.6pt] at (3.5,2.5) {2};
\fill[gray!19] (2.5,3.5) rectangle (3.5,4.5);
\node[font=\tiny,text=gray!70!black,anchor=south east,inner sep=0.6pt] at (3.5,3.5) {2};
\fill[gray!19] (3.5,0.5) rectangle (4.5,1.5);
\node[font=\tiny,text=gray!70!black,anchor=south east,inner sep=0.6pt] at (4.5,0.5) {2};
\fill[gray!8] (3.5,1.5) rectangle (4.5,2.5);
\node[font=\tiny,text=gray!70!black,anchor=south east,inner sep=0.6pt] at (4.5,1.5) {1};
\fill[gray!8] (3.5,2.5) rectangle (4.5,3.5);
\node[font=\tiny,text=gray!70!black,anchor=south east,inner sep=0.6pt] at (4.5,2.5) {1};
\fill[gray!8] (3.5,3.5) rectangle (4.5,4.5);
\node[font=\tiny,text=gray!70!black,anchor=south east,inner sep=0.6pt] at (4.5,3.5) {1};
\fill[gray!8] (4.5,0.5) rectangle (5.5,1.5);
\node[font=\tiny,text=gray!70!black,anchor=south east,inner sep=0.6pt] at (5.5,0.5) {1};
\draw[gray!50,line width=0.25pt,step=1,shift={(0.5,0.5)}] (0,0) grid (5,4);
\node[draw,rectangle,rotate=45,line width=0.5pt,inner sep=1.2pt,fill=white] at (2,2) {};
\draw[black,line width=1.3pt,line join=round] (0.88,3.88)--(0.88,1.88)--(1.88,1.88)--(1.88,0.88)--(4.88,0.88);
\draw[BandG,line width=1.3pt,line join=round] (1.75,3.75)--(1.75,0.75)--(3.75,0.75);
\draw[black,line width=1.3pt,densely dashed,line join=round] (1.12,4.12)--(3.12,4.12)--(3.12,1.12)--(5.12,1.12);
\draw[BandG,line width=1.3pt,densely dashed,line join=round] (2.25,4.25)--(4.25,4.25)--(4.25,1.25);
\fill[black] (0.88,3.88) circle (1.8pt);
\fill[black] (4.88,0.88) circle (1.8pt);
\fill[BandG] (1.75,3.75) circle (1.8pt);
\fill[BandG] (3.75,0.75) circle (1.8pt);
\draw[black,fill=white,line width=0.6pt] (1.12,4.12) circle (1.8pt);
\draw[black,fill=white,line width=0.6pt] (5.12,1.12) circle (1.8pt);
\draw[BandG,fill=white,line width=0.6pt] (2.25,4.25) circle (1.8pt);
\draw[BandG,fill=white,line width=0.6pt] (4.25,1.25) circle (1.8pt);
\node[font=\scriptsize,inner sep=0.2pt,fill=white,fill opacity=0.85,text opacity=1] at (2.27,1.28) {$\mathbf{a},\mathbf{b}$};
\node[font=\scriptsize,inner sep=0.2pt,fill=white,fill opacity=0.85,text opacity=1] at (1.27,2.28) {$\mathbf{c}$};
\node[font=\small,anchor=south] at (3,5.882) {(a) $M$};
\end{scope}
\begin{scope}[shift={(4.6cm,-0.6cm)},x=0.4cm,y=0.4cm]
\fill[gray!8] (1.5,3.5) rectangle (2.5,4.5);
\fill[gray!8] (1.5,4.5) rectangle (2.5,5.5);
\fill[gray!8] (1.5,5.5) rectangle (2.5,6.5);
\fill[gray!8] (1.5,6.5) rectangle (2.5,7.5);
\fill[gray!8] (1.5,7.5) rectangle (2.5,8.5);
\fill[gray!8] (1.5,8.5) rectangle (2.5,9.5);
\fill[gray!8] (2.5,3.5) rectangle (3.5,4.5);
\fill[gray!8] (2.5,4.5) rectangle (3.5,5.5);
\fill[gray!8] (2.5,5.5) rectangle (3.5,6.5);
\fill[gray!8] (2.5,6.5) rectangle (3.5,7.5);
\fill[gray!8] (2.5,7.5) rectangle (3.5,8.5);
\fill[gray!8] (2.5,8.5) rectangle (3.5,9.5);
\fill[gray!8] (3.5,1.5) rectangle (4.5,2.5);
\fill[gray!8] (3.5,2.5) rectangle (4.5,3.5);
\fill[gray!19] (3.5,3.5) rectangle (4.5,4.5);
\fill[gray!19] (3.5,4.5) rectangle (4.5,5.5);
\fill[gray!19] (3.5,5.5) rectangle (4.5,6.5);
\fill[gray!19] (3.5,6.5) rectangle (4.5,7.5);
\fill[gray!19] (3.5,7.5) rectangle (4.5,8.5);
\fill[gray!19] (3.5,8.5) rectangle (4.5,9.5);
\fill[gray!8] (4.5,1.5) rectangle (5.5,2.5);
\fill[gray!19] (4.5,2.5) rectangle (5.5,3.5);
\fill[gray!30] (4.5,3.5) rectangle (5.5,4.5);
\fill[gray!19] (4.5,4.5) rectangle (5.5,5.5);
\fill[gray!19] (4.5,5.5) rectangle (5.5,6.5);
\fill[gray!19] (4.5,6.5) rectangle (5.5,7.5);
\fill[gray!19] (4.5,7.5) rectangle (5.5,8.5);
\fill[gray!19] (4.5,8.5) rectangle (5.5,9.5);
\fill[gray!8] (5.5,1.5) rectangle (6.5,2.5);
\fill[gray!19] (5.5,2.5) rectangle (6.5,3.5);
\fill[gray!30] (5.5,3.5) rectangle (6.5,4.5);
\fill[gray!19] (5.5,4.5) rectangle (6.5,5.5);
\fill[gray!19] (5.5,5.5) rectangle (6.5,6.5);
\fill[gray!19] (5.5,6.5) rectangle (6.5,7.5);
\fill[gray!19] (5.5,7.5) rectangle (6.5,8.5);
\fill[gray!19] (5.5,8.5) rectangle (6.5,9.5);
\fill[gray!8] (6.5,1.5) rectangle (7.5,2.5);
\fill[gray!19] (6.5,2.5) rectangle (7.5,3.5);
\fill[gray!30] (6.5,3.5) rectangle (7.5,4.5);
\fill[gray!19] (6.5,4.5) rectangle (7.5,5.5);
\fill[gray!19] (6.5,5.5) rectangle (7.5,6.5);
\fill[gray!19] (6.5,6.5) rectangle (7.5,7.5);
\fill[gray!19] (6.5,7.5) rectangle (7.5,8.5);
\fill[gray!19] (6.5,8.5) rectangle (7.5,9.5);
\fill[gray!8] (7.5,1.5) rectangle (8.5,2.5);
\fill[gray!19] (7.5,2.5) rectangle (8.5,3.5);
\fill[gray!19] (7.5,3.5) rectangle (8.5,4.5);
\fill[gray!8] (7.5,4.5) rectangle (8.5,5.5);
\fill[gray!8] (7.5,5.5) rectangle (8.5,6.5);
\fill[gray!8] (7.5,6.5) rectangle (8.5,7.5);
\fill[gray!8] (7.5,7.5) rectangle (8.5,8.5);
\fill[gray!8] (7.5,8.5) rectangle (8.5,9.5);
\fill[gray!8] (8.5,1.5) rectangle (9.5,2.5);
\fill[gray!19] (8.5,2.5) rectangle (9.5,3.5);
\fill[gray!19] (8.5,3.5) rectangle (9.5,4.5);
\fill[gray!8] (8.5,4.5) rectangle (9.5,5.5);
\fill[gray!8] (8.5,5.5) rectangle (9.5,6.5);
\fill[gray!8] (8.5,6.5) rectangle (9.5,7.5);
\fill[gray!8] (8.5,7.5) rectangle (9.5,8.5);
\fill[gray!8] (8.5,8.5) rectangle (9.5,9.5);
\fill[gray!8] (9.5,1.5) rectangle (10.5,2.5);
\fill[gray!19] (9.5,2.5) rectangle (10.5,3.5);
\fill[gray!19] (9.5,3.5) rectangle (10.5,4.5);
\fill[gray!8] (9.5,4.5) rectangle (10.5,5.5);
\fill[gray!8] (9.5,5.5) rectangle (10.5,6.5);
\fill[gray!8] (9.5,6.5) rectangle (10.5,7.5);
\fill[gray!8] (9.5,7.5) rectangle (10.5,8.5);
\fill[gray!8] (9.5,8.5) rectangle (10.5,9.5);
\fill[gray!8] (10.5,1.5) rectangle (11.5,2.5);
\fill[gray!8] (10.5,2.5) rectangle (11.5,3.5);
\fill[gray!8] (10.5,3.5) rectangle (11.5,4.5);
\draw[gray!50,line width=0.25pt,step=1,shift={(0.5,0.5)}] (1,1) grid (12,11);
\draw[gray!70!black,line width=0.6pt] (1.5,1.5)--(1.5,11.5);
\draw[gray!70!black,line width=0.6pt] (3.5,1.5)--(3.5,11.5);
\draw[gray!70!black,line width=0.6pt] (5.5,1.5)--(5.5,11.5);
\draw[gray!70!black,line width=0.6pt] (7.5,1.5)--(7.5,11.5);
\draw[gray!70!black,line width=0.6pt] (9.5,1.5)--(9.5,11.5);
\draw[gray!70!black,line width=0.6pt] (11.5,1.5)--(11.5,11.5);
\draw[gray!70!black,line width=0.6pt] (1.5,1.5)--(12.5,1.5);
\draw[gray!70!black,line width=0.6pt] (1.5,3.5)--(12.5,3.5);
\draw[gray!70!black,line width=0.6pt] (1.5,5.5)--(12.5,5.5);
\draw[gray!70!black,line width=0.6pt] (1.5,7.5)--(12.5,7.5);
\draw[gray!70!black,line width=0.6pt] (1.5,9.5)--(12.5,9.5);
\draw[gray!70!black,line width=0.6pt] (1.5,11.5)--(12.5,11.5);
\node[draw,rectangle,rotate=45,line width=0.5pt,inner sep=1.2pt,fill=white] at (5,5) {};
\draw[black,line width=1pt,line join=round] (1.84,8.84)--(1.84,3.84)--(6.84,3.84);
\draw[BandM,line width=1pt,line join=round] (3.84,8.84)--(3.84,1.84)--(10.84,1.84);
\draw[BandM,line width=1pt,line join=round] (4.84,3.84)--(4.84,2.84)--(9.84,2.84);
\draw[black,line width=1pt,densely dashed,line join=round] (2.16,9.16)--(7.16,9.16)--(7.16,4.16);
\draw[BandM,line width=1pt,densely dashed,line join=round] (4.31,9.31)--(10.31,9.31)--(10.31,3.31);
\draw[BandM,line width=1pt,densely dashed,line join=round] (5.16,4.16)--(11.16,4.16)--(11.16,2.16);
\fill[black] (1.84,8.84) circle (1.5pt);
\fill[black] (6.84,3.84) circle (1.5pt);
\fill[BandM] (3.84,8.84) circle (1.5pt);
\fill[BandM] (10.84,1.84) circle (1.5pt);
\fill[BandM] (4.84,3.84) circle (1.5pt);
\fill[BandM] (9.84,2.84) circle (1.5pt);
\draw[black,fill=white,line width=0.6pt] (2.16,9.16) circle (1.5pt);
\draw[black,fill=white,line width=0.6pt] (7.16,4.16) circle (1.5pt);
\draw[BandM,fill=white,line width=0.6pt] (4.31,9.31) circle (1.5pt);
\draw[BandM,fill=white,line width=0.6pt] (10.31,3.31) circle (1.5pt);
\draw[BandM,fill=white,line width=0.6pt] (5.16,4.16) circle (1.5pt);
\draw[BandM,fill=white,line width=0.6pt] (11.16,2.16) circle (1.5pt);
\node[font=\tiny,inner sep=0.2pt,fill=white,fill opacity=0.85,text opacity=1] at (4.27,2.28) {$\mathbf{a}$};
\node[font=\tiny,inner sep=0.2pt,fill=white,fill opacity=0.85,text opacity=1] at (2.27,4.28) {$\mathbf{c}$};
\node[font=\tiny,inner sep=0.2pt,fill=white,fill opacity=0.85,text opacity=1] at (5.27,3.28) {$\mathbf{b}$};
\node[font=\small,anchor=south] at (7,11.5) {(b) $\widetilde M_2$, order $\mathbf{a},\mathbf{c},\mathbf{b}$};
\end{scope}
\begin{scope}[shift={(9.9cm,-0.6cm)},x=0.4cm,y=0.4cm]
\fill[gray!8] (1.5,3.5) rectangle (2.5,4.5);
\fill[gray!8] (1.5,4.5) rectangle (2.5,5.5);
\fill[gray!8] (1.5,5.5) rectangle (2.5,6.5);
\fill[gray!8] (1.5,6.5) rectangle (2.5,7.5);
\fill[gray!8] (1.5,7.5) rectangle (2.5,8.5);
\fill[gray!8] (1.5,8.5) rectangle (2.5,9.5);
\fill[gray!8] (2.5,3.5) rectangle (3.5,4.5);
\fill[gray!8] (2.5,4.5) rectangle (3.5,5.5);
\fill[gray!8] (2.5,5.5) rectangle (3.5,6.5);
\fill[gray!8] (2.5,6.5) rectangle (3.5,7.5);
\fill[gray!8] (2.5,7.5) rectangle (3.5,8.5);
\fill[gray!8] (2.5,8.5) rectangle (3.5,9.5);
\fill[gray!8] (3.5,1.5) rectangle (4.5,2.5);
\fill[gray!8] (3.5,2.5) rectangle (4.5,3.5);
\fill[gray!19] (3.5,3.5) rectangle (4.5,4.5);
\fill[gray!19] (3.5,4.5) rectangle (4.5,5.5);
\fill[gray!19] (3.5,5.5) rectangle (4.5,6.5);
\fill[gray!19] (3.5,6.5) rectangle (4.5,7.5);
\fill[gray!19] (3.5,7.5) rectangle (4.5,8.5);
\fill[gray!19] (3.5,8.5) rectangle (4.5,9.5);
\fill[gray!8] (3.5,9.5) rectangle (4.5,10.5);
\fill[gray!8] (3.5,10.5) rectangle (4.5,11.5);
\fill[gray!8] (4.5,1.5) rectangle (5.5,2.5);
\fill[gray!19] (4.5,2.5) rectangle (5.5,3.5);
\fill[gray!30] (4.5,3.5) rectangle (5.5,4.5);
\fill[gray!19] (4.5,4.5) rectangle (5.5,5.5);
\fill[gray!19] (4.5,5.5) rectangle (5.5,6.5);
\fill[gray!19] (4.5,6.5) rectangle (5.5,7.5);
\fill[gray!19] (4.5,7.5) rectangle (5.5,8.5);
\fill[gray!19] (4.5,8.5) rectangle (5.5,9.5);
\fill[gray!8] (4.5,9.5) rectangle (5.5,10.5);
\fill[gray!8] (5.5,1.5) rectangle (6.5,2.5);
\fill[gray!19] (5.5,2.5) rectangle (6.5,3.5);
\fill[gray!30] (5.5,3.5) rectangle (6.5,4.5);
\fill[gray!19] (5.5,4.5) rectangle (6.5,5.5);
\fill[gray!19] (5.5,5.5) rectangle (6.5,6.5);
\fill[gray!19] (5.5,6.5) rectangle (6.5,7.5);
\fill[gray!19] (5.5,7.5) rectangle (6.5,8.5);
\fill[gray!19] (5.5,8.5) rectangle (6.5,9.5);
\fill[gray!8] (5.5,9.5) rectangle (6.5,10.5);
\fill[gray!8] (6.5,1.5) rectangle (7.5,2.5);
\fill[gray!19] (6.5,2.5) rectangle (7.5,3.5);
\fill[gray!30] (6.5,3.5) rectangle (7.5,4.5);
\fill[gray!19] (6.5,4.5) rectangle (7.5,5.5);
\fill[gray!19] (6.5,5.5) rectangle (7.5,6.5);
\fill[gray!19] (6.5,6.5) rectangle (7.5,7.5);
\fill[gray!19] (6.5,7.5) rectangle (7.5,8.5);
\fill[gray!19] (6.5,8.5) rectangle (7.5,9.5);
\fill[gray!8] (6.5,9.5) rectangle (7.5,10.5);
\fill[gray!8] (7.5,1.5) rectangle (8.5,2.5);
\fill[gray!19] (7.5,2.5) rectangle (8.5,3.5);
\fill[gray!19] (7.5,3.5) rectangle (8.5,4.5);
\fill[gray!8] (7.5,4.5) rectangle (8.5,5.5);
\fill[gray!8] (7.5,5.5) rectangle (8.5,6.5);
\fill[gray!8] (7.5,6.5) rectangle (8.5,7.5);
\fill[gray!8] (7.5,7.5) rectangle (8.5,8.5);
\fill[gray!8] (7.5,8.5) rectangle (8.5,9.5);
\fill[gray!8] (7.5,9.5) rectangle (8.5,10.5);
\fill[gray!8] (8.5,1.5) rectangle (9.5,2.5);
\fill[gray!19] (8.5,2.5) rectangle (9.5,3.5);
\fill[gray!19] (8.5,3.5) rectangle (9.5,4.5);
\fill[gray!8] (8.5,4.5) rectangle (9.5,5.5);
\fill[gray!8] (8.5,5.5) rectangle (9.5,6.5);
\fill[gray!8] (8.5,6.5) rectangle (9.5,7.5);
\fill[gray!8] (8.5,7.5) rectangle (9.5,8.5);
\fill[gray!8] (8.5,8.5) rectangle (9.5,9.5);
\fill[gray!8] (8.5,9.5) rectangle (9.5,10.5);
\fill[gray!8] (9.5,2.5) rectangle (10.5,3.5);
\fill[gray!8] (9.5,3.5) rectangle (10.5,4.5);
\fill[gray!8] (10.5,2.5) rectangle (11.5,3.5);
\fill[gray!8] (10.5,3.5) rectangle (11.5,4.5);
\fill[gray!8] (11.5,2.5) rectangle (12.5,3.5);
\fill[gray!8] (11.5,3.5) rectangle (12.5,4.5);
\draw[gray!50,line width=0.25pt,step=1,shift={(0.5,0.5)}] (1,1) grid (12,11);
\draw[gray!70!black,line width=0.6pt] (1.5,1.5)--(1.5,11.5);
\draw[gray!70!black,line width=0.6pt] (3.5,1.5)--(3.5,11.5);
\draw[gray!70!black,line width=0.6pt] (5.5,1.5)--(5.5,11.5);
\draw[gray!70!black,line width=0.6pt] (7.5,1.5)--(7.5,11.5);
\draw[gray!70!black,line width=0.6pt] (9.5,1.5)--(9.5,11.5);
\draw[gray!70!black,line width=0.6pt] (11.5,1.5)--(11.5,11.5);
\draw[gray!70!black,line width=0.6pt] (1.5,1.5)--(12.5,1.5);
\draw[gray!70!black,line width=0.6pt] (1.5,3.5)--(12.5,3.5);
\draw[gray!70!black,line width=0.6pt] (1.5,5.5)--(12.5,5.5);
\draw[gray!70!black,line width=0.6pt] (1.5,7.5)--(12.5,7.5);
\draw[gray!70!black,line width=0.6pt] (1.5,9.5)--(12.5,9.5);
\draw[gray!70!black,line width=0.6pt] (1.5,11.5)--(12.5,11.5);
\node[draw,rectangle,rotate=45,line width=0.5pt,inner sep=1.2pt,fill=white] at (5,5) {};
\draw[black,line width=1pt,line join=round] (1.84,8.84)--(1.84,3.84)--(6.84,3.84);
\draw[BandG,line width=1pt,line join=round] (3.84,10.84)--(3.84,1.84)--(8.84,1.84);
\draw[BandO,line width=1pt,line join=round] (4.84,3.84)--(4.84,2.84)--(11.84,2.84);
\draw[black,line width=1pt,densely dashed,line join=round] (2.16,9.16)--(7.16,9.16)--(7.16,4.16);
\draw[BandG,line width=1pt,densely dashed,line join=round] (4.16,11.16)--(4.16,10.16)--(9.16,10.16)--(9.16,2.16);
\draw[BandO,line width=1pt,densely dashed,line join=round] (5.16,4.16)--(12.16,4.16)--(12.16,3.16);
\fill[black] (1.84,8.84) circle (1.5pt);
\fill[black] (6.84,3.84) circle (1.5pt);
\fill[BandG] (3.84,10.84) circle (1.5pt);
\fill[BandG] (8.84,1.84) circle (1.5pt);
\fill[BandO] (4.84,3.84) circle (1.5pt);
\fill[BandO] (11.84,2.84) circle (1.5pt);
\draw[black,fill=white,line width=0.6pt] (2.16,9.16) circle (1.5pt);
\draw[black,fill=white,line width=0.6pt] (7.16,4.16) circle (1.5pt);
\draw[BandG,fill=white,line width=0.6pt] (4.16,11.16) circle (1.5pt);
\draw[BandG,fill=white,line width=0.6pt] (9.16,2.16) circle (1.5pt);
\draw[BandO,fill=white,line width=0.6pt] (5.16,4.16) circle (1.5pt);
\draw[BandO,fill=white,line width=0.6pt] (12.16,3.16) circle (1.5pt);
\node[font=\tiny,inner sep=0.2pt,fill=white,fill opacity=0.85,text opacity=1] at (4.27,2.28) {$\mathbf{b}$};
\node[font=\tiny,inner sep=0.2pt,fill=white,fill opacity=0.85,text opacity=1] at (2.27,4.28) {$\mathbf{c}$};
\node[font=\tiny,inner sep=0.2pt,fill=white,fill opacity=0.85,text opacity=1] at (5.27,3.28) {$\mathbf{a}$};
\node[font=\small,anchor=south] at (7,11.5) {(c) $\widetilde M_2$, order $\mathbf{b},\mathbf{c},\mathbf{a}$};
\end{scope}
\begin{scope}[shift={(1cm,-1.9cm)}]
\draw[Rb,line width=0.9pt] (0,0.95) to[bend right=35] (0,0);
\draw[Rr,line width=0.9pt] (0,0) to[bend right=35] (0,0.95);
\draw[black,fill=white,line width=0.8pt] (0,0.95) circle (2.2pt);
\fill[black] (0,0) circle (2.2pt);
\node[font=\scriptsize,anchor=north] at (0,-0.33) {$\mu=1$};
\draw[Rb,line width=0.9pt] (1.085,0.95) to[bend right=35] (1.085,0);
\draw[Rr,line width=0.9pt] (1.085,0) to[bend right=35] (1.085,0.95);
\draw[BandG,fill=white,line width=0.8pt] (1.085,0.95) circle (2.2pt);
\fill[BandG] (1.085,0) circle (2.2pt);
\node[font=\scriptsize,anchor=north] at (1.085,-0.33) {$\mu=1$};

\end{scope}
\begin{scope}[shift={(6.2cm,-1.9cm)}]
\draw[Rb,line width=0.9pt] (0,0.95) to[bend right=35] (0,0);
\draw[Rr,line width=0.9pt] (0,0) to[bend right=35] (0,0.95);
\draw[black,fill=white,line width=0.8pt] (0,0.95) circle (2.2pt);
\fill[black] (0,0) circle (2.2pt);
\node[font=\scriptsize,anchor=north] at (0,-0.33) {$\mu=1$};
\draw[Rb,line width=0.9pt] (1.085,0.95)--(1.085,0);
\draw[Rr,line width=0.9pt] (1.085,0)--(1.705,0.95);
\draw[Rb,line width=0.9pt] (1.705,0.95)--(1.705,0);
\draw[Rr,line width=0.9pt] (1.705,0)--(1.085,0.95);
\draw[BandM,fill=white,line width=0.8pt] (1.085,0.95) circle (2.2pt);
\fill[BandM] (1.085,0) circle (2.2pt);
\draw[BandM,fill=white,line width=0.8pt] (1.705,0.95) circle (2.2pt);
\fill[BandM] (1.705,0) circle (2.2pt);
\node[font=\scriptsize,anchor=north] at (1.395,-0.33) {$\mu=-1$};

\end{scope}
\begin{scope}[shift={(11.2cm,-1.9cm)}]
\draw[Rb,line width=0.9pt] (0,0.95) to[bend right=35] (0,0);
\draw[Rr,line width=0.9pt] (0,0) to[bend right=35] (0,0.95);
\draw[black,fill=white,line width=0.8pt] (0,0.95) circle (2.2pt);
\fill[black] (0,0) circle (2.2pt);
\node[font=\scriptsize,anchor=north] at (0,-0.33) {$\mu=1$};
\draw[Rb,line width=0.9pt] (1.085,0.95) to[bend right=35] (1.085,0);
\draw[Rr,line width=0.9pt] (1.085,0) to[bend right=35] (1.085,0.95);
\draw[BandG,fill=white,line width=0.8pt] (1.085,0.95) circle (2.2pt);
\fill[BandG] (1.085,0) circle (2.2pt);
\node[font=\scriptsize,anchor=north] at (1.085,-0.33) {$\mu=1$};
\draw[Rb,line width=0.9pt] (2.17,0.95) to[bend right=35] (2.17,0);
\draw[Rr,line width=0.9pt] (2.17,0) to[bend right=35] (2.17,0.95);
\draw[BandO,fill=white,line width=0.8pt] (2.17,0.95) circle (2.2pt);
\fill[BandO] (2.17,0) circle (2.2pt);
\node[font=\scriptsize,anchor=north] at (2.17,-0.33) {$\mu=1$};

\end{scope}
\end{tikzpicture}
\caption{Example~\ref{ex:reconnect}, drawn as in Figure~\ref{fig:sum}. 
\newline
Here, the diamond marks the degree of the mixed relation, $(2,2)$ in \textbf{(a)} and $(5,5)$ in \textbf{(b), (c)}. In \textbf{(a)} the relation is $2y\mathbf{a}+y\mathbf{b}+x\mathbf{c}=0$.
\newline
\textbf{(a)} The module $M$, whose corners are simple; Corollary~\ref{cor:simple} applies, and $\partial_RM$ has two bands with $\mu=1$. 
\newline
\textbf{(b), (c)} The two perturbations $\widetilde M_2$, at distance $\frac12$ from $M^{(2)}$ in the original units. Both have three birth and three death curves. More specifically, in (b) two death curves reconnect into one band with $\mu=-1$; in (c) there are three bands with $\mu=1$.
\newline
The number of curves increases from (a) to both (b) and (c), but the cycle structure depends on the order of the generators $\mathbf{a}$ and $\mathbf{b}$, which have the same degree.}
\label{fig:reconnect}
\end{figure}
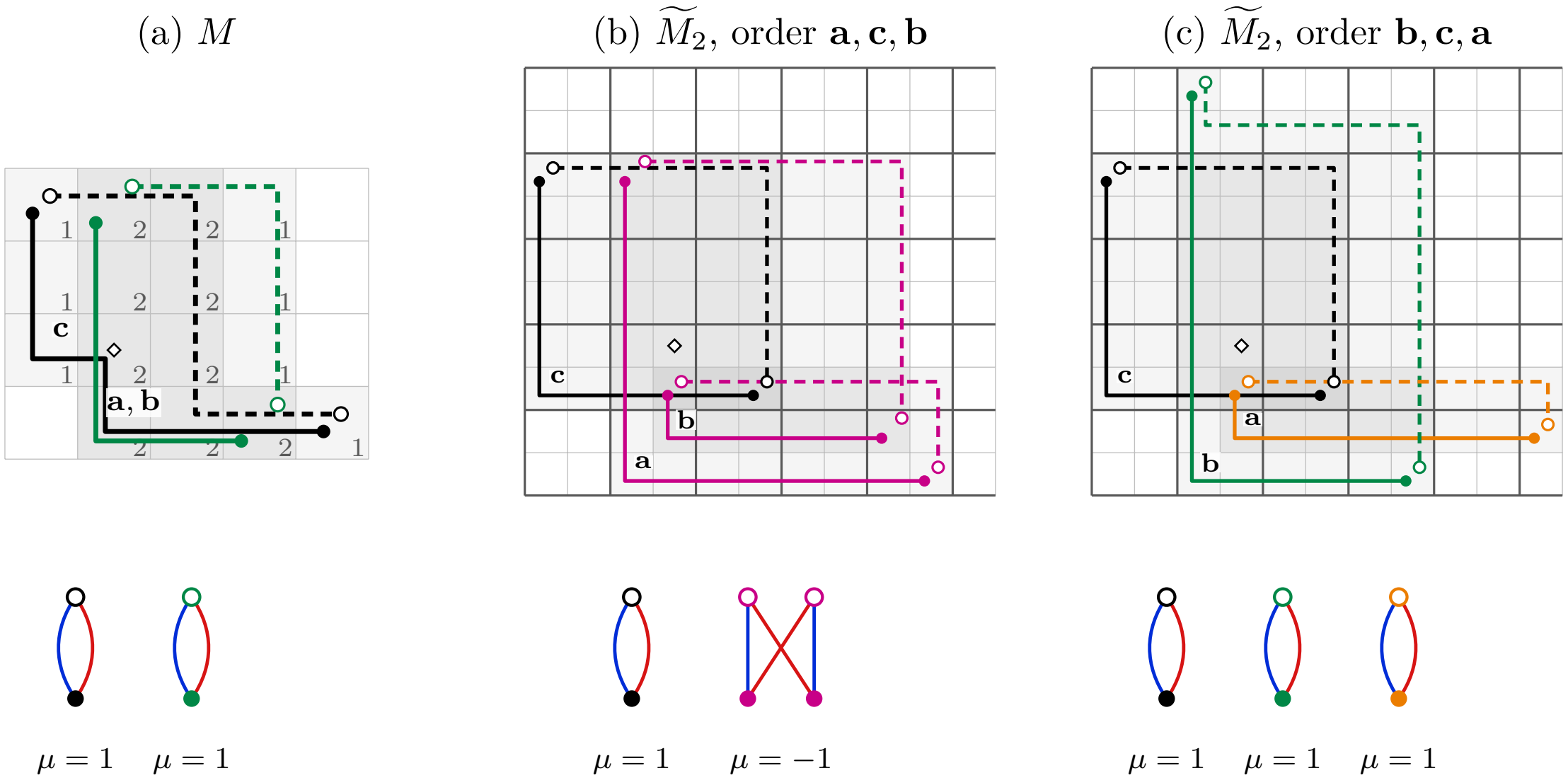

\begin{remark}[Numerical tests]
For fixed input the corner calculation above is deterministic. The examples use explicit coefficients and orders, so their cycle and scalar comparisons can be repeated without a choice of random seed. We draw no frequency estimate from the earlier trials, for which the presentations are not specified.

Therefore, Theorem~\ref{thm:generic} removes the repeated-corner obstruction on the approximating modules. For $M$ with nontrivial Jordan blocks, a generic perturbation cannot preserve the boundary (Proposition~\ref{prop:rank}); more generally, comparison requires control of the choices.
\end{remark}

The above examples and observations reported in the preceding remark suggest that for a persistence module $M$, the Jordan type of $\partial_RM$ does not necessarily survive, and the perturbed combinatorics can depend on choices. This leads to the following question.

\begin{question}\label{q:offsets}
{Can a generating set and its order be chosen so that, after identifying separated curve copies, the cyclic words and scalars of $\partial_R\widetilde M_N$ realize the semisimplification of the band matrices of $\partial_RM$, with eigenvalues counted with algebraic multiplicity? Can the corner orders determine such a choice?}
\end{question}

\FloatBarrier\section{Realizability and obstructions}\label{sec:obs}

The decomposition theorem of \cite[Theorem~F and Proposition~6.15]{BO} describes the boundary of a finite persistence module by discrete closed curves carrying invertible matrices. In this section, we consider the converse question: which collections of such curves and matrices arise as boundaries? By Theorem~\ref{thm:Ext}, the gluing data are given by the intrinsic corner maps, and by Theorem~\ref{thm:bandcriterion}, their invertibility characterizes the band locus in the corresponding extension space. However, as we show in Proposition~\ref{prop:nonreal}, even for a single tile, invertibility does not suffice for realizability. The reciprocal monodromy scalars of Example~\ref{ex:holonomy} and the change of sign accompanying the reconnection in Example~\ref{ex:instability} suggest a constraint on the collection of boundary components as a whole. 

\medskip

To formulate this observation more precisely, we introduce the holonomy determinant and show that it is the product of the monodromy determinants with a sign accounting for the cyclic permutation of the occurrence spaces (Lemma~\ref{lem:delta}). Our main result, Theorem~\ref{thm:delta}, asserts that this signed product is \(1\) for all finite persistence modules, without the hypotheses on corners and multiplicities imposed in Theorems~\ref{thm:matrix} and~\ref{thm:bruhat}. We show that this necessary condition is not sufficient, even for simple corners. Finally, since the perturbations of Section~\ref{sec:perturb} can change the cyclic words and lose nontrivial Jordan blocks, we return to the original corner maps. Using the description of morphisms between band modules in \cite{Kr}, we give a finite procedure for recovering all the indecomposable band summands (Proposition~\ref{prop:recovery}), and distinguish this problem from that of obtaining the words and monodromies by a direct simultaneous reduction of the corner maps. Theorem~\ref{thm:direct} gives such a reduction using the original corner maps.

\subsection{Realizability is an additional condition}
We first consider the smallest nonzero example, where the birth and closed death curves are both supported at a single grade.

\begin{proposition}\label{prop:nonreal}
Let $B=D=k_{\{p\}}$. For every $\mu\in k^*$, the gluing representation with $F_p=1$ and $G_p=\mu$ is a rank-one band. Moreover, this band is isomorphic to $\partial_RM$ for a finite persistence module $M$, if and only if $\mu=1$.
\end{proposition}
\begin{proof}
The band assertion is Corollary~\ref{cor:pair}, and $M=k_{\{p\}}$ realizes $\mu=1$. Conversely, restriction to $L$ and $U$ shows that a realizing $M$ has the two end-modules in the statement. Write $t=xy$, viewed along each diagonal line of grades. The equality $\coker t=k_{\{p\}}$ forces $M$ to vanish off $p+\mathbb Z_{\ge0}(1,1)$: induction from the lower end of each finite-support diagonal uses the surjectivity of $t$ at every grade other than $p$. It also gives $\dim M_p=1$. Since $\ker(t:M_p\to M_{p+(1,1)})=M_p$, this map is zero. The same surjectivity induction then forces all higher diagonal spaces to vanish. Therefore, $M=k_{\{p\}}$, and both auxiliary maps are identities. Note that the ratio $G_p/F_p$ is invariant under endpoint automorphisms, hence, $\mu=1$.
\end{proof}

With regard to the preceding proposition, we note that every $\mu\in k^*$ occurs as the scalar of a summand of an actual boundary; for example, take $\alpha=1-\mu^{-1}$ in Example~\ref{ex:holonomy}.

\subsection{The holonomy determinant}\label{ssec:delta}
The determinant of the return map, with a sign for the cyclic permutation of the occurrence spaces, gives a necessary condition for realizability. We first check that it is intrinsic.

\begin{definition}\label{def:holdet}
Let all corner maps of $E=E(B,D;F,G)$ be isomorphisms. Choose decompositions \(B\cong\bigoplus_I k_I\otimes V_I\) and \(D\cong\bigoplus_J k_J\otimes W_J\) indexed by distinct curve types. Summing over all occupied corners of the indicated type, these decompositions give the following isomorphisms:
\begin{equation}
\iota_B:\bigoplus_pS_p(B)\to\bigoplus_qS'_q(B),\quad \text{given by} \quad \mathbf{s}_I\otimes \mathbf{v}\mapsto \mathbf{s}'_I\otimes \mathbf{v},\;
\end{equation}
\begin{equation}
\iota_D:\bigoplus_pT_p(D)\to\bigoplus_qT'_q(D),\quad \text{given by} \quad \mathbf{t}_J\otimes \mathbf{w}\mapsto \mathbf{t}'_J\otimes \mathbf{w}.
\end{equation}
Write \(F=\bigoplus_p F_p\) and \(G=\bigoplus_q G_q\), and put $\operatorname{Hol}=\iota_D\,F^{-1}\iota_B^{-1}G\in\GL\big(\bigoplus_qT'_q(D)\big)$. 
Then, we define the \textbf{\emph{holonomy determinant}} of $E$ as
$\Delta(E):=\det\operatorname{Hol}$.
\end{definition}

We note that the holonomy determinant of $E$ belongs to $k^*$. Below, we show that this value is independent of the chosen curve decompositions and is preserved under the action \eqref{eq:action} of \(\Aut(B)\times\Aut(D)\), by cancellation of the determinant factors at the two ends of each side. We emphasize that this is an invariance statement for the determinant, rather than for the similarity class of the holonomy operator.

\begin{lemma}\label{lem:delta}
$\Delta(E)$ does not depend on the decompositions and is invariant under the action \eqref{eq:action}. In the normal form of Theorem~\ref{thm:bruhat},
\[
 \Delta(E)=\sgn(a^{-1}b)\prod_O\mu_O=\prod_O(-1)^{t_O-1}\mu_O.
\]
In the situation of Theorem~\ref{thm:matrix} we have $\Delta(E)=\prod_O(-1)^{(t_O-1)m_O}\det T_O$, where $m_O=\dim W_{D_1}$ for $D_1\in O$ and $t_O$ counts the death curves in $O$. 
More generally, for \emph{any} band decomposition into words of the orientation \eqref{eq:cycleword}, this last product holds with $m_O$ the size of the corresponding matrix and $t_O$ the number of death occurrences, including repetitions.
\end{lemma}
\begin{proof}
Two decompositions of $B$ differ by some $h\in\Aut(B)$, and $\iota_B$ changes to $S'_\bullet(h)\,\iota_B\,S_\bullet(h)^{-1}$, where $S_\bullet=\bigoplus_pS_p$ and $S'_\bullet=\bigoplus_qS'_q$; similarly for $D$. Computing determinants in curve bases, it therefore suffices to show $\det S_\bullet(h)=\det S'_\bullet(h)$, and similarly for $D$. Since the $k_I$ are pairwise non-isomorphic bricks, $h=h_0u$ with $h_0\in\prod_I\GL(V_I)$ acting diagonally and $u\in1+\rad\End(B)$. Now $\rad\End(B)$ is nilpotent, so $\det S_\bullet(u)=\det S'_\bullet(u)=1$. Moreover $h_0$ acts on both $S_\bullet(B)$ and $S'_\bullet(B)$ as $\bigoplus_I(h_0)_I$, because $S_\bullet(k_I)$ and $S'_\bullet(k_I)$ are one-dimensional. 

We note that in \eqref{eq:action} the determinant factors at the two ends of each side thus cancel. Only the determinant is asserted to be canonical. Now use the decompositions supplied by restricting the band summands as in Lemma~\ref{lem:bandwords}(2). Each band contributes a cyclic permutation of $t_O$ blocks of size $m_O$, with the closing map $T_O$. Its determinant is $(-1)^{(t_O-1)m_O}\det T_O$, since a block transposition has sign $(-1)^{m_O^2}=(-1)^{m_O}$. This proves the general formula and both special cases.
\end{proof}

\begin{remark}[The holonomy operator need not be intrinsic]\label{rem:hol-not-intrinsic}
The distinction between the holonomy operator and its determinant is essential. Let \(I=\{p\}\) and \(I'=\{p,p+\ex\}\), and put \(B=D=k_I\oplus k_{I'}\). Match equal summands by the identity at both ends. In the corresponding curve bases, we have \(\operatorname{Hol}=I_2\). Since \(I'>_pI\), Lemma~\ref{lem:order} gives a birth automorphism \(h\) inducing, in increasing order at the common top-left corner \(p\), the transvection
\[
U=\begin{pmatrix}1&1\\0&1\end{pmatrix},
\]
and inducing the identity at both bottom-right corners. Keeping the chosen curve decompositions fixed, the action of \((h,\mathrm{id}_D)\) in \eqref{eq:action} replaces \(F\) by \(U\) and leaves \(G\) unchanged. Consequently, in the corresponding bases the new holonomy operator is \(U^{-1}\), which is not similar to \(I_2\). Nevertheless, the two gluing representations are isomorphic and the two holonomy determinants are both \(1\), as asserted in Lemma~\ref{lem:delta}.
\end{remark}

For the band of Proposition~\ref{prop:nonreal}, $\Delta=\mu$. That proposition therefore says exactly that $\Delta=1$ is the realizable value there. 
For instance, the two reciprocal labels in Example~\ref{ex:holonomy} have product $1$. We prove below that the equality $\Delta=1$ holds without hypotheses on the multiplicities or the corners.

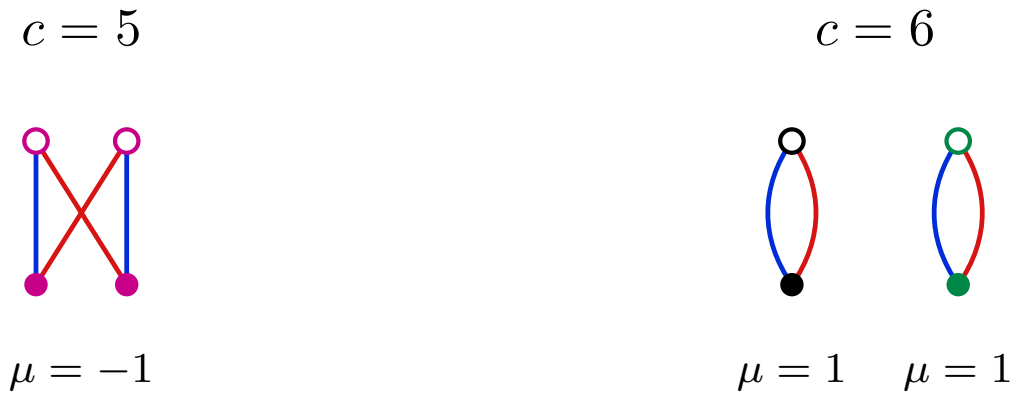
\begin{figure}[ht]
\centering
\begin{tikzpicture}[fig=1]
\node[font=\small,anchor=south] at (0.3,1.45) {$c=5$};
\begin{scope}[shift={(0cm,0cm)}]
\draw[Rb,line width=0.9pt] (0,0.95)--(0,0);
\draw[Rr,line width=0.9pt] (0,0)--(0.6,0.95);
\draw[Rb,line width=0.9pt] (0.6,0.95)--(0.6,0);
\draw[Rr,line width=0.9pt] (0.6,0)--(0,0.95);
\draw[BandM,fill=white,line width=0.8pt] (0,0.95) circle (2.2pt);
\fill[BandM] (0,0) circle (2.2pt);
\draw[BandM,fill=white,line width=0.8pt] (0.6,0.95) circle (2.2pt);
\fill[BandM] (0.6,0) circle (2.2pt);
\node[font=\scriptsize,anchor=north] at (0.3,-0.33) {$\mu=-1$};
\end{scope}
\node[font=\small,anchor=south] at (5.55,1.45) {$c=6$};
\begin{scope}[shift={(5cm,0cm)}]
\draw[Rb,line width=0.9pt] (0,0.95) to[bend right=35] (0,0);
\draw[Rr,line width=0.9pt] (0,0) to[bend right=35] (0,0.95);
\draw[black,fill=white,line width=0.8pt] (0,0.95) circle (2.2pt);
\fill[black] (0,0) circle (2.2pt);
\node[font=\scriptsize,anchor=north] at (0,-0.33) {$\mu=1$};
\draw[Rb,line width=0.9pt] (1.1,0.95) to[bend right=35] (1.1,0);
\draw[Rr,line width=0.9pt] (1.1,0) to[bend right=35] (1.1,0.95);
\draw[BandG,fill=white,line width=0.8pt] (1.1,0.95) circle (2.2pt);
\fill[BandG] (1.1,0) circle (2.2pt);
\node[font=\scriptsize,anchor=north] at (1.1,-0.33) {$\mu=1$};
\end{scope}
\end{tikzpicture}
\caption{The matching graphs, drawn as in Figure~\ref{fig:sum}, of the modules $M_5$ and $M_6$ of Example~\ref{ex:instability} and Figure~\ref{fig:instability}. Moving the relation from $(5,5)$ to $(6,6)$ is a perturbation of size one. The two death curves exchange their bottom-right corners, and the single band with $t_O=2$ and $\mu_O=-1$ splits into two bands with $\mu=1$. Both sides have $\Delta=\prod_O(-1)^{t_O-1}\mu_O=1$.}
\label{fig:delta}
\end{figure}

In the matching graph of Subsection~\ref{ssec:perturb-examples}, the sign $\prod_O(-1)^{t_O-1}$ of the permutation on the displayed death nodes is read off from the lengths of the cycles, so $\Delta$ is visible in Figures~\ref{fig:sum}--\ref{fig:reconnect}. Figure~\ref{fig:delta} shows it on both sides of the instability of Example~\ref{ex:instability}, where a reconnection with $\mu_O=-1$ is compensated by the sign of a $2$-cycle.

We can now state the main result of this section.

\begin{theorem}[holonomy determinant]\label{conj:delta}\label{thm:delta}For each finite persistence module $M$, we have $\Delta(\partial_RM)=1$.\end{theorem}
\begin{proof}Take direct sums over all grades and regard $x,y$ as commuting endomorphisms. All images, kernels and quotients in this proof are taken in the corresponding total spaces. For an ephemeral module \(P\), the inclusion \(xP\subseteq\ker y\) gives a canonical identification \(\ker(P/xP\xrightarrow{y}P)\cong\ker y/xP\), and similarly with the roles of \(x\) and \(y\) interchanged. For an ephemeral module $P$ the total corner spaces on either side identify canonically with $C(P)=\ker y/xP$ and $C'(P)=\ker x/yP$, respectively. Write $\iota_P$ for the identification from the first to the second given by a staircase decomposition. Use ordered lists of columns throughout; brackets denote their determinant in any one fixed basis of the ambient space. For two ordered bases \(L,L'\) of the same space, we denote by \(\det_L(L')\) the determinant of the columns of \(L'\) in the basis \(L\). In the notation \(\det_{s,s'}(\iota_P)\), the source and target bases are represented by \(s\) and \(s'\), respectively. 
\par\emph{The staircase calculation.} Let $X,Y$ be bases of $xP,yP$, respectively, and let $s,s'$ represent bases of $C(P),C'(P)$ in the corresponding kernels. Write $\widehat X,\widehat Y$ for arbitrary lifts under $x,y$, respectively. Set
\begin{equation}\label{eq:detcomparison} r_P:=\frac{[X,s,\widehat Y]_P}{[\widehat X,s',Y]_P}=(-1)^{\dim xP+\dim yP}\det_{s,s'}(\iota_P).\end{equation}
The two lists are bases by the kernel and image sequences. Changing a lift adds a column combination from the corresponding kernel; changes of $X,Y$ cancel. It therefore suffices to use the standard staircase bases with the same ordering of the summands at both ends. Index $X$ by east steps and $Y$ by south steps, using their arrow images. The numerator records for each step the vertex reached in staircase order, and for each summand its first vertex. In the same slots the denominator records the vertex left and the last vertex, respectively. Thus on a staircase of length $d$ the two lists differ by a cycle of length $d+1$. Multiplying the signs proves \eqref{eq:detcomparison}, since the sum of the lengths is $\dim xP+\dim yP$. Arbitrary corner bases multiply both sides by the same determinant ratio.
\par\emph{Comparison of the two end-modules.} Put $V=\bigoplus_i M_i$, $D=\ker(xy)$ and $B=V/xyV$ in this proof. Choose lists $s\subseteq\ker y$, $s'\subseteq\ker x$ representing bases of the corners of $D$. By Proposition~\ref{prop:actual} their images give the corresponding bases for $B$, so $F,G$ are identities in these bases. Choose a basis $Z$ of $xyV$, and $H$ with $xyH=Z$. For bases $A$ of $xD$ and $C$ of $yD$, write
\[
 X=(A,xH),\quad Y=(C,yH),\qquad X'=(Z,U),\quad Y'=(Z,W),
\]
where $X'$ and $Y'$ extend $Z$ to bases of $xV$ and $yV$. The unprimed lists are also bases of these images, since $y:xV\to xyV$ has kernel $xD$, and similarly for $x:yV\to xyV$. Put $a=|A|$, $b=|C|$, $c=|Z|$, $d=|s|=|s'|$ and $\eta=\det_Y(Y')/\det_X(X')$, using column coordinates. In particular $\dim xB=a$ and $\dim yB=b$. Note that \(xB=xV/xyV\) and \(yB=yV/xyV\), so the dimensions follow from \(\dim xV=a+c\) and \(\dim yV=b+c\). Choose lists \(\widehat A,\widehat C\) in \(D\) with \(x\widehat A=A\) and \(y\widehat C=C\), and lists \(\widehat U,\widehat W\) in \(V\) with \(x\widehat U=U\) and \(y\widehat W=W\). The images of the latter lists in \(B\) are the lifts used below. Moreover, since \(xy\) maps the span of \(H\) isomorphically onto \(xyV\), we have \(V=D\oplus\langle H\rangle\).
\par Extend both lists in $r_D$ by $H$ at the end to compute in $V$. In the denominator move $H$ immediately after $\widehat A$, giving the sign $(-1)^{c(b+d)}$. The lifted lists are now $\widehat Y=(\widehat C,H)$ and $\widehat X=(\widehat A,H)$. Replace them by lifts of $Y',X'$, respectively, using $xH$ and $yH$ to lift $Z$ under $y$ and $x$. This multiplies the ratio by $\eta$: changes of lifts lie in $\ker y=\langle A,s\rangle$ or $\ker x=\langle s',C\rangle$. Thus
\[
 (-1)^{c(b+d)}\eta\,r_D=\frac{[A,s,xH,\widehat W]_V}{[yH,\widehat U,s',C]_V}.
\]
For $r_B$, use the images of $U,W$ as bases of $xB,yB$ and prepend $Z$ to both lifted lists. Moving $Z$ past $\widehat U,s'$ in the denominator gives $(-1)^{c(a+d)}$. 

Replacing \(X',Y'\) by \(X,Y\), respectively, multiplies this ratio by
\(\det_{X'}(X)/\det_{Y'}(Y)=\eta\), since the two changes of basis are inverse to those in the definition of \(\eta\). Hence
\[
 (-1)^{c(a+d)}\eta\,r_B=\frac{[A,xH,s,\widehat W]_V}{[\widehat U,s',C,yH]_V}.
\]
The two right-hand sides differ by $(-1)^{cd+c(a+d+b)}=(-1)^{c(a+b)}$, exactly the relative sign on the left. 
On the right one moves \(xH\) across \(s\) in the numerator, and \(yH\) across \(\widehat U,s',C\) in the denominator. On the left the common factor \(\eta\) cancels, and the difference of the exponents is \(c(b+d)-c(a+d)=c(b-a)\equiv c(a+b)\pmod 2\). Thus $r_D=r_B$. The signs in \eqref{eq:detcomparison} agree, so $\det\iota_D=\det\iota_B$ in the matched bases. 

Since \(F,G\) are identities in the matched bases, Definition~\ref{def:holdet} gives
\[
\Delta(\partial_RM)=\frac{\det\iota_D}{\det\iota_B}=1,
\]
as required.\end{proof}

We note that Theorem~\ref{thm:delta} gives the following consequences:
\begin{enumerate}
\item[(i)] a necessary condition for a point of the band locus to be a boundary, extending Proposition~\ref{prop:nonreal} and bearing on the second obstruction in Subsection~\ref{ssec:obstructions};
\item[(ii)] a quantity that is unchanged by perturbations, since both boundaries have determinant $1$;
\item[(iii)] if exactly one rank-one summand has two death occurrences and all other summands have rank one, one death occurrence and scalar $1$, that exceptional scalar must be $-1$.
\end{enumerate}
Observe that the converse fails even with simple corners. Take $p=(0,1)$ and $q=(1,0)$, with $B=D=k_{\{p\}}\oplus k_{\{q\}}$, both top-left maps equal to $1$, and bottom-right scalars $\lambda,\lambda^{-1}$ with $\lambda\in k^*\setminus\{1\}$. The determinant is $1$. 
Put \(\mathbf{d}=\ex+\ey\) and \(r_i=\operatorname{rank}(xy:M_i\to M_{i+\mathbf{d}})\). By \eqref{eq:BD}, we have
\[
\dim_k B_i-\dim_k D_i=r_i-r_{i-\mathbf{d}}.
\]
In particular, whenever the dimension functions of the birth and closed death modules agree, the ranks of \(xy\) are constant along each diagonal. By finite support, all these ranks must be zero. Consequently, \(M\) is ephemeral and \(M\cong B\cong D\). In the present example, the two grades $p$ and $q$ are incomparable. In particular, the only possible module is the sum of the two point modules, whose two scalars are both $1$.

\medskip

The preceding argument gives the following additional necessary condition.
\begin{corollary}\label{cor:equal-dim}
Let $M$ be a finite persistence module with end-modules $B$ and $D$ as in \eqref{eq:BD}. If $\dim_kB_i=\dim_kD_i$ for all $i\in\Z^2$, then $M$ is ephemeral, $M\cong B\cong D$, and for a staircase decomposition $M\cong\bigoplus_Ik_I^{\oplus m_I}$ we have $\partial_RM\cong\bigoplus_IM(w_{I,I},1)^{\oplus m_I}$. In particular, a gluing representation $E(B,D;F,G)$ in the band locus, whose end-modules have equal dimension vectors, is not a boundary unless all its band summands are of this form.
\end{corollary}
\begin{proof}
By the rank computation above, $xy$ acts by zero on $M$, so $B=M=D$ by \eqref{eq:BD}, and $M$ decomposes into staircase modules by \cite[Theorem 3.4]{BO}. Each $k_I$ is a spread module whose birth curve and closed death curve are both $I$; hence, Corollary~\ref{cor:simple} and additivity give the assertion. The last statement follows from uniqueness of the band decomposition.
\end{proof}

\subsection{Obstructions and future studies}\label{ssec:obstructions}
Let us clearly distinguish two problems concerning a gluing representation \(E=E(B,D;F,G)\) in the band locus, particularly when repeated curves share corners: 
\begin{enumerate}
    \item [(i)] The first problem is to recover, from the prescribed end-modules and corner maps, the complete list of indecomposable band summands of \(E\), including their words, eigenvalues, Jordan block sizes and multiplicities.

    \item [(ii)] The second problem is to obtain these data by a simultaneous change of end-curve coordinates under \eqref{eq:action}, without first enumerating the possible cyclic words. 
\end{enumerate}
 
The following proposition gives an answer to the first problem formulated in (i). Its proof uses the description of morphisms between band modules in \cite{Kr}, in the form proved for arbitrary ranks in Proposition~\ref{prop:hom}(2).

\begin{proposition}[finite recovery of the band summands]\label{prop:recovery}
Let $B$ and $D$ be finite ephemeral modules, let all corner maps of \(E=E(B,D;F,G)\) be isomorphisms, and fix a primitive word \(w\) in the orientation \eqref{eq:cycleword}. For \(r\ge1\) and \(z,\lambda\in k^*\), put
\[
h_r(z):=\dim_k\Hom_R\bigl(M(w,J_r(z)),E\bigr),\qquad \text{and} \qquad d_r(\lambda):=h_r(\lambda)-\min_{z\in k^*}h_r(z), \quad \text{with} \quad d_0(\lambda):=0.
\]

If \(n_r(\lambda)\) denotes the multiplicity of \(M(w,J_r(\lambda))\) as an indecomposable direct summand of \(E\), then
\[
d_r(\lambda)=\sum_{m\ge1}n_m(\lambda)\min(r,m).
\]
Consequently, we have 
\begin{enumerate}
    \item $n_r(\lambda)=2d_r(\lambda)-d_{r-1}(\lambda)-d_{r+1}(\lambda)$, for every \(r\ge1\).

    \item All primitive words, eigenvalues and Jordan block multiplicities occurring in \(E\) can be recovered by a finite search, using linear algebra and extraction of roots of univariate polynomials over \(k\).
\end{enumerate}

\end{proposition}

\begin{proof}
By Theorem~\ref{thm:bandcriterion} and the string and band classification, \(E\) is a finite direct sum of indecomposable band modules. Hence, by additivity of \(\Hom\), it suffices to determine the contribution of each summand \(M(v,J_m(\nu))\) to \(h_r(z)\). As before, we work in a finite rectangle containing the supports of the two band representations.

\emph{The contributions of the overlaps.} By \cite[p.~191, and p.~193]{Kr}, together with the description of the spaces associated with admissible triples on p.~190 of that paper, each noncyclic admissible overlap contributes a copy of \(\Hom_k(k^r,k^m)\). In particular, its contribution to the dimension is \(rm\), independently of \(z\) and \(\nu\). For $w=w_O$ and $v=w_{O'}$, the total contribution of these overlaps is $rm\bigl(h_0(O,O')+p(O,O')\bigr)$ by Proposition~\ref{prop:hom}(2). A cyclic identification exists precisely when the two underlying cyclic windings are isomorphic, and is then unique. In the orientation \eqref{eq:cycleword}, this means that \(v\) and \(w\) agree up to cyclic rotation. Note that inversion would replace the \(f^{-1}\)-letters by direct \(f\)-letters, and primitivity excludes a second rotational identification.

In the cyclic case, there is an additional contribution given by the dimension of the space of matrices \(Z\) satisfying
\[
ZJ_r(z)=J_m(\nu)Z.
\]
This dimension is zero if \(z\ne\nu\). If \(z=\nu\), subtracting the common scalar part identifies this space with
\[
\Hom_{k[t]}\bigl(k[t]/(t^r),k[t]/(t^m)\bigr),
\]
of dimension \(\min(r,m)\), since the image of \(1\) can be any element of \(k[t]/(t^m)\) annihilated by \(t^r\).

\emph{Recovery of the block multiplicities.} Summing the preceding contributions, there is a nonnegative integer \(c_w(E)\), independent of \(r\) and \(z\), such that
\[
h_r(z)=r\,c_w(E)+\sum_{m\ge1}n_m(z)\min(r,m).
\]
Here \(c_w(E)\) accounts for the noncyclic admissible overlaps, weighted by the ranks of the corresponding target bands. Since \(k\) is algebraically closed, it is infinite. Thus one can choose \(z\in k^*\) outside the finite set of eigenvalues occurring on \(w\), and consequently \(\min_{z\in k^*}h_r(z)=r\,c_w(E)\). Subtracting this minimum proves the first formula. Furthermore,
\[
d_r(\lambda)-d_{r-1}(\lambda)=\sum_{m\ge r}n_m(\lambda).
\]
Taking the difference of this equality and the corresponding equality for \(r+1\) gives
\[
n_r(\lambda)=2d_r(\lambda)-d_{r-1}(\lambda)-d_{r+1}(\lambda),
\]
as required in (1).

We now argue the \emph{finiteness of the search} asserted in (2).
By Lemma~\ref{lem:bandwords}(2), a band summand of \(E\) can use each birth-curve type and each death-curve type at most as often as it occurs in the corresponding end-module. Hence it suffices to enumerate the compatible primitive cyclic lists of Lemma~\ref{lem:bandwords}, up to rotation and subject to these multiplicity bounds. Since both end-modules have only finitely many curve occurrences, this gives a finite set of candidate words.

For a fixed candidate \(w\), let \(L_w\) be the largest positive integer such that \(L_w\) copies of the list of \(w\) still satisfy the preceding multiplicity bounds. Again by Lemma~\ref{lem:bandwords}(2), any indecomposable band summand on \(w\) has rank at most \(L_w\). Thus only the block sizes \(1,\ldots,L_w\) need to be considered, and \(d_{L_w+1}(\lambda)=d_{L_w}(\lambda)\).

It remains to explain how the relevant eigenvalues can be found without searching through \(k^*\). Place \(J_r(z)\) on a direct \(g\)-occurrence of \(w\). The equations for a morphism from \(M(w,J_r(z))\) to \(E\) form a homogeneous linear system with a coefficient matrix \(P_r(z)\) over \(k[z]\), and \(h_r(z)\) is its nullity. The rank of \(P_r(z)\) over \(k(z)\) gives its generic rank, and hence the minimum of \(h_r(z)\) over \(k^*\).

In particular, put \(\rho:=\operatorname{rank}_{k(z)}P_1(z)\). The values of \(\lambda\in k^*\) for which \(d_1(\lambda)>0\) are precisely those at which all the minors of size \(\rho\) of \(P_1(z)\) vanish. Thus they are the nonzero roots of the greatest common divisor of these minors, with the divisor taken to be \(1\) if \(\rho=0\). Since \(d_1(\lambda)=\sum_mn_m(\lambda)\), these values are exactly the eigenvalues of the indecomposable summands on \(w\). For each of them, the preceding linear systems and the second-difference formula determine all the block multiplicities. Repeating the procedure over the finite set of candidate words completes the proof.
\end{proof}

\begin{example}[distinguishing Jordan blocks by the recovery formula]\label{ex:recover-jordan}
Consider the two modules \(M_A\) of Example~\ref{ex:jordan} corresponding to \(A=J_2(5)\) and \(A=5I\), over the field fixed in Subsection~\ref{ssec:perturb-examples}. On the word \(w=w_{D_2,B_2}\), the two monodromy matrices \(I-A\) have the same eigenvalue \(-4\), with algebraic multiplicity two. In the first case, \(I-A\) is similar to \(J_2(-4)\), whereas in the second case it is the scalar matrix \(-4I\). Accordingly, Proposition~\ref{prop:recovery} gives
\[
\begin{array}{c|ccc|cc}
&d_1(-4)&d_2(-4)&d_3(-4)&n_1(-4)&n_2(-4)\\ \hline
A=J_2(5)&1&2&2&0&1\\
A=5I&2&2&2&2&0
\end{array}
\]
Thus the first boundary has one indecomposable band summand of rank two on \(w\), whereas the second has two isomorphic summands of rank one on \(w\). In contrast, the perturbations with the standard column bases in Example~\ref{ex:jordan}(a) have the same scalar labels with the same multiplicities. This illustrates why recovering the Jordan blocks from the original corner maps is a different problem from recovering their eigenvalues after a perturbation.
\end{example}

\begin{remark}[finite recovery versus direct reduction]\label{rem:finite-vs-direct}
Proposition~\ref{prop:recovery} makes no assumption on the multiplicities of the end-curves or on their shared corners. Its input consists of the two ephemeral modules and the corner maps, which determine the representation \(E\) by Theorem~\ref{thm:Ext}. Its output determines the isomorphism class of \(E\) by the band classification. In particular, repeated curves sharing corners do not obstruct finite recovery of the complete band data.

On the other hand, this procedure first enumerates the compatible primitive cyclic lists and then detects which of them occur. It does not construct a simultaneous change of end-curve coordinates exhibiting the summands. In Theorems~\ref{thm:matrix} and~\ref{thm:bruhat}, the words are obtained directly from the corner matchings, and the monodromies are read off from the resulting maps. Extending this latter procedure to arbitrary multiplicities, without first enumerating the possible words, is the direct reduction problem solved by the next theorem.
\end{remark}

\begin{theorem}[Direct simultaneous reduction]\label{thm:direct}
Let $B=\bigoplus_I k_I\otimes V_I$ and $D=\bigoplus_J k_J\otimes W_J$ be fixed decompositions of finite ephemeral modules, indexed by distinct curve types on each side. Suppose all corner maps of $E=E(B,D;F,G)$ are isomorphisms.
\begin{enumerate}
    \item The birth and death flags at each corner admit finite refinements with two matchings of their successive quotients by the isomorphisms induced by intersections of flag steps as in the proof: one between the two sides at each corner and one between the two ends of each curve. The resulting cycles correspond bijectively to the distinct primitive cyclic lists $O$ occurring in $E$, up to rotation.
    \item Let $T_O$ be the return matrix of the cycle of $O$ in the orientation of \eqref{eq:cycleword}. Then
    \[
     E\cong\bigoplus_O M(w_O,T_O).
    \]
    The similarity class of $T_O$ is independent of the starting point, the bases and the chosen curve decompositions. Its Jordan blocks give the indecomposable summands on $w_O$, with their multiplicities.
    \item A single pair $(h_B,h_D)\in\Aut(B)\times\Aut(D)$ simultaneously reduces all corner maps under \eqref{eq:action}. Each multiplicity space splits into one summand per occurrence of its curve in the lists of \textup{(1)}. The matched blocks are identities except for one direct $g$-block carrying $T_O$ per cycle. All unmatched blocks are zero.
\end{enumerate}
The lists, the matrices $T_O$ and the pair $(h_B,h_D)$ can be constructed by linear algebra over $k$, without enumerating candidate words.
\end{theorem}

\begin{proof}
\emph{(1) Refining the flags and recovering the lists.} Compare the functorial filtrations in \cite[Sections~6--8]{CBF}. At a top-left corner $c=p$ put $(H_c,K_c)=(S_p(B),F_p)$, and at a bottom-right corner $c=q$ put $(H_c,K_c)=(S'_q(B),G_q)$. We distinguish the two types even when $p=q$.

As in Remark~\ref{rem:corner-flags}, take successive sums of the multiplicity spaces in increasing corner order on each side, transporting the death flag to $H_c$ by $K_c$. For a curve $I$ of either kind write $U_I$ for its multiplicity space, $V_I$ or $W_I$. At each end $c$ the step $A_{c,I}^-\subset A_{c,I}$ adding this summand gives $A_{c,I}/A_{c,I}^-\cong U_I$, linking the two ends of $I$.

These flags and links are preserved under \eqref{eq:action}. Indeed, Lemma~\ref{lem:order}(1),(2) applied to individual copies gives block upper triangular matrices in increasing order, with the same diagonal block at both ends of $I$ since $\End(k_I)=k$. Equation~\eqref{eq:action} transports this assertion to the death flags in $H_c$.

To refine the step for $I$ at $c$, let $d$ be its other end. Each step $L$ of the current flag of the \emph{opposite} side at $d$ induces
\[
 \frac{(L\cap A_{d,I})+A_{d,I}^-}{A_{d,I}^-}
 \ \subseteq\ A_{d,I}/A_{d,I}^-\cong U_I.
\]
Transfer these subspaces through $U_I$ to $A_{c,I}/A_{c,I}^-$ and insert their inverse images between $A_{c,I}^-$ and $A_{c,I}$. Update all ends simultaneously and omit repetitions. The first round refines the initial flags, and the rule preserves refinement, so each round refines the preceding one. The total number of nonzero steps increases in each strict round and is bounded by $2\sum_c\dim_k H_c$. Thus the flags stabilize, and their construction commutes with isomorphisms.

Compare the stable birth and death flags on each $H_c$. On each $U_I$, compare the flags induced by the stable flags of its own side on the two quotients $A_{c,I}/A_{c,I}^-$. In either comparison, write the flags as $(A_i),(C_j)$, starting at zero. Match $A_i/A_{i-1}$ with $C_j/C_{j-1}$ whenever
\[
 Q_{ij}:=\frac{A_i\cap C_j}{(A_{i-1}\cap C_j)+(A_i\cap C_{j-1})}\ne0.
\]
We claim that each quotient has exactly one partner in each comparison and that the projections from $A_i\cap C_j$ induce isomorphisms from $Q_{ij}$ onto both matched quotients.

For the verification only, we may work in a band decomposition by Theorem~\ref{thm:bandcriterion}, Lemma~\ref{lem:bandwords} and the preceding invariance. Group equal primitive lists up to rotation, placing the direct sum of their matrices on the same $g$-letter. Each auxiliary letter of a grouped word gives a \emph{visit} to its corner $c$ and contributes one summand to $H_c$.

Starting at a visit and leaving along a specified side, read the successive curve types indefinitely. After $n$ rounds the flag on that side groups the visits by their first $n+1$ types in lexicographic order. Indeed, the initial flag records the first type $I$. At its other end $d$, projecting $L\cap A_{d,I}$ onto its image in $U_I$ retains just the continuations of $I$ recorded by $L$. Transferring these steps back adds $I$ to the beginning of each continuation, since the link transports the entire occurrence space even at the letter carrying the monodromy. This proves the assertion by induction.

The corner type and chosen side fix the direction of traversal. Equal infinite sequences agree in both directions by periodicity, hence give the same primitive list up to rotation. Two different visits of that list cannot give the same sequence, since this would yield a proper period. There are finitely many visits, so the stable flag separates them.

In either comparison the two flags are therefore partial sums of the same spaces in possibly different orders: the visits at $c$ on $H_c$, and the occurrences of $I$ on $U_I$. Thus $Q_{ij}\ne0$ exactly when both steps add the same summand. Then
\[
 A_{i-1}\cap C_j=A_i\cap C_{j-1}=A_{i-1}\cap C_{j-1},
\]
so both projections identify $Q_{ij}$ with that summand. Explicitly, if $\pi_A,\pi_C$ are these two isomorphisms with source $Q_{ij}$, the matching from $A_i/A_{i-1}$ to $C_j/C_{j-1}$ is $\pi_C\pi_A^{-1}$. This proves the claim. Alternating the two matchings traces precisely the grouped words.

\emph{(2) Transport and monodromy.} Write $O=(D_1,B_1,\ldots,D_t,B_t)$ with cyclic indices. Identify the two quotients of each occurrence by its curve matching and denote the resulting spaces by $W_s^O$ for $D_s$ and $V_s^O$ for $B_s$. The corner matchings give isomorphisms $G_s^O:W_s^O\to V_s^O$ and $F_{s+1}^O:W_{s+1}^O\to V_s^O$. These act on matched quotients. Starting along $D_1$ from its top-left corner, we traverse $g$ directly and $f$ inversely, so, as in \eqref{eq:matrix},
\[
 H_s^O:=(F_{s+1}^O)^{-1}G_s^O,\qquad T_O:=H_t^O\cdots H_1^O.
\]
In the grouped decomposition, the death flag was transported by $K_c$, so in the occurrence bases the matching from death to birth acts by the corresponding block of $K_c$. All these blocks are identities except the chosen $g$-block on each cycle. Thus $T_O$ is similar to the direct sum of the monodromy matrices on $w_O$, proving the decomposition. Changing the starting point or basis conjugates the return map, and \textup{(1)} gives invariance under changes of curve decompositions. The Jordan block assertion follows from Subsection~\ref{ssec:strings}.

\emph{(3) A simultaneous change of coordinates.} On each cycle choose a basis of $W_1^O$ and transport it along the path obtained by omitting the edge for $G_t^O$. All identifications on this path become identities, so $G_t^O$ has matrix $T_O$. Split each $U_I$ into coordinate subspaces of the dimensions of its matched occurrences; these dimensions sum to $\dim_k U_I$ by the flag on $U_I$. This specifies target maps $(F^*,G^*)$ and a family $\gamma$ of isomorphisms from the stable quotients to the target quotients respecting both matchings.

Solve the following equations for $(h_B,h_D)\in\End(B)\times\End(D)$:
\[
 S_p(h_B)F_p=F_p^*T_p(h_D),\qquad S'_q(h_B)G_q=G_q^*T'_q(h_D).
\]
Require the induced maps to send each stable flag step into its target step and to induce $\gamma$ on the quotients. These are linear conditions: in bases adapted to each flag the blocks below the diagonal vanish and the diagonal blocks are prescribed.

To see that the system is consistent, take an isomorphism $u$ to the target, which exists by \textup{(2)} and \eqref{eq:action}. Its induced maps $\bar u$ respect both matchings. Hence $\gamma\bar u^{-1}$ acts by a single matrix $C_O$ along the identity edges of each target cycle, and the remaining edge gives $C_OT_O=T_OC_O$. Applying $C_O$ at both ends of every occurrence on that cycle therefore lifts $\gamma\bar u^{-1}$ to a target automorphism. Composing $u$ with this lift gives a solution.

Each solution is invertible on the successive quotients of the stable flags, then on the original quotients $U_I$. So, all diagonal blocks on the multiplicity spaces are invertible; $h_B,h_D$ are automorphisms by the radical argument in Lemma~\ref{lem:delta}. Using linear algebra, we get the required pair.
\end{proof}

\subsubsection*{Future Studies} Below we record some obstructions and questions that can be studied in the future.

\begin{enumerate}
\item \textbf{Repeated curves sharing corners.} Theorems~\ref{thm:matrix} and~\ref{thm:bruhat} do not cover a curve of multiplicity at least two which shares a corner with another curve. On the birth side, ordering the distinct curve types at a corner as in Lemma~\ref{lem:order} gives a block triangular action of \(\Aut(B)\). Note that one tensors the endpoint graph maps with arbitrary maps of the corresponding multiplicity spaces. The Levi subgroup of the resulting parabolic subgroup is the product of the \(\GL(V_I)\) over the incident curve types, and each factor acts by the same matrix at the two ends of its curve. The analogous statement holds on the death side. 

The two ends allow independent block unitriangular operations as in Theorem~\ref{thm:bruhat}, but require the same diagonal blocks, and the blocks of a corner isomorphism between multiplicity spaces may be rectangular or singular, so there is no product of inverses as in \eqref{eq:matrix}. Moreover, a curve may occur several times in one word $w_O$, so the sequences $O$ are no longer cycles of a permutation of the curves. Theorem~\ref{thm:bandcriterion} and Lemma~\ref{lem:bandwords} still give the form of the answer; Proposition~\ref{prop:recovery} gives a finite recovery procedure in this generality. Theorem~\ref{thm:direct} instead refines the linked flags before choosing bases.

Theorem~\ref{thm:generic} removes the obstruction on a nearby module. Its boundary can depend on choices and can lose Jordan blocks (Proposition~\ref{prop:rank}). The procedure of Proposition~\ref{prop:recovery} avoids this loss of information by working with the original gluing representation, rather than with the boundary of a generic companion. There is a general test for a \emph{specified} indecomposable band $X$. In particular, its multiplicity in $E$ is the rank of the pairing $\Hom(E,X)\times\Hom(X,E)\to\End(X)/\rad\End(X)\cong k$ given by composition. Observe that a composite through a nonisomorphic indecomposable cannot be a unit, since otherwise $X$ would split off that summand. The copies of $X$ give the standard pairing after reduction modulo the radical. Here the residue division algebra is $k$ because $k$ is algebraically closed. The preceding pairing tests the multiplicity of a specified indecomposable summand. Proposition~\ref{prop:recovery} additionally determines which words, eigenvalues and block sizes have to be tested, using only finitely many computations.

\medskip

\item \textbf{Realizable classes.} The determinant condition of Theorem~\ref{thm:delta} is necessary but it is not sufficient, even with simple corners. The example following the theorem shows that cancellations between unrelated parts of the support can conceal a failure of realizability. What further relations between the corner maps characterize actual boundaries?

\medskip

\item \textbf{Stability.} Remark~\ref{rem:generic} describes how a single transposition changes the number of summands. 
For fixed corner spaces the ranks defining $\pi_p$ are lower semicontinuous, whereas at a corner collision the spaces themselves change. Reconnection can change the band decomposition (Example~\ref{ex:instability}); a quantitative stability statement requires a specified comparison of boundary data, not a claim that such a statement is impossible. Section~\ref{sec:perturb} shows, moreover, that the boundary of a generic perturbation can depend on the order of the generators.

\medskip

\item \textbf{A geometric brick criterion.} For a fixed surface model of $A_\Omega$, how does the off-diagonal count in Proposition~\ref{prop:hom} for $O=O'$ compare with the minimum self-intersection number of a representative of the band? A repeated grade of $\Gamma(w_O^{-1})$ alone does not specify a crossing on the surface.

\medskip

\item \textbf{Direct simultaneous reduction of the corner maps.} In Proposition~\ref{prop:kisses}, the surviving kisses index the coordinate extensions. For several curves, however, the isomorphism class of the middle term is determined by the orbit of the corner data under \eqref{eq:action}. By Proposition~\ref{prop:recovery}, this isomorphism class can be recovered by a finite search, even when repeated curves share corners. Theorem~\ref{thm:direct} answers the following question: can one construct, directly from the corner maps in fixed curve decompositions, a single pair of automorphisms of \(B\) and \(D\) exhibiting the cyclic lists and their monodromy matrices, without first enumerating the possible words? In particular, how can one refine the filtrations at the two ends of a repeated curve compatibly with the common action on its multiplicity space, so that the resulting reduction retains the full Jordan type? Compare Remark~\ref{rem:finite-vs-direct}.
\end{enumerate}

\bigskip

\section{Declaration of AI use and Acknowledgment}\label{Sec: declaration of AI use and Acknoledgment}

As an attempt to promote a transparent use of AI and more explicit statements on how and what AI was used for in our research, we provide a more elaborate statement on this matter, as well as on the acknowledgment of many human interactions and impetus received during this project.

\medskip 

\noindent
\textbf{Decleration of AI use}\label{ssec: declaration}
ChatGPT (OpenAI) assisted with proofreading, the literature search, the review of the authors' earlier draft and improvements to the \LaTeX{} source. It also contributed to the mathematics and helped produce all the figures, check all the computations and develop more illuminating examples consistent with the rest of the text.

More specifically, between November 2025 and November 2026, the authors produced the main results of Sections~\ref{sec:intro}--\ref{sec:bricks}. We then used GPT-6 to improve the exposition and fill in some gaps. In some cases,  notably for Theorem~\ref{thm:bruhat}, GPT-6.3 Astra formulated a stronger version of our original result and also provided a cleaner proof; the edited version is included in the current manuscript. 

In contrast to the earlier sections, for the remaining results, the authors proposed some explicit ideas and questions to GPT-6.3 Astra, which in turn generated the initial versions of Sections \ref{sec:perturb} and \ref{sec:obs}. We then thoroughly revised both drafts and, in some places, improved the exposition for clarity. 

The authors are responsible for independently checking and approving the mathematical content of the manuscript. Notably, in some cases the AI proposed what it claimed were stronger versions of the results in Sections~\ref{sec:perturb} and~\ref{sec:obs}, but the proposed arguments were convoluted and not very illuminating. Thus, we only include the verifiable arguments, congruent with our original results.

\bigskip

\noindent
\textbf{Acknowledgments}\label{ssec: acknowledgment}
This project began while the authors were attending the thematic program TDA PARTI: \emph{{\small{Topological Data Analysis, Persistence And Representation Theory Intertwined}}}, hosted by the Theoretical Sciences Visiting Program (TSVP) at the Okinawa Institute of Science and Technology (OIST). We thank the TSVP for creating such a remarkable opportunity for interdisciplinary research.
This work was then developed while KM visited TB during the fall and winter of 2025--26. The visit was supported by a Tomlinson Fellowship (Visiting Scholar Funding Allocation) at Bishop's University. 
KM is grateful to TB and Bishop’s University, Sherbrooke, for their hospitality,  as well as to the Laboratoire d'Algèbre, de Combinatoire et d’Informatique Mathématique (LACIM), Montréal, for providing a suitable work environment in the winter of 2026.

During this project, we have had discussions with various colleagues. In alphabetical order, KM would like to thank Wojciech Chach\'olski, Eero Hyry, Steffen Oppermann, Steve Oudot, Charles Paquette, Théo Prosper, Luis Scoccola, and Hugh Thomas for many stimulating discussions. KM also thanks the organizers of \emph{{\small{Computable Invariants of Quiver Representations}}}, held at the Lorentz Center in Leiden on July~6--10, 2026, providing a valuable opportunity for some of these interactions.

TB was supported by Bishop's University and Universit\'e de Sherbrooke.
TB was also supported by NSERC Discovery Grant RGPIN/2025-05047.
KM was supported in part by JSPS KAKENHI JP24K16908 (Grant-in-Aid for Early-Career Scientists).

\end{document}